\documentclass{article}
\usepackage[margin=1in]{geometry}
\usepackage{amsmath, amssymb}
\usepackage{amsthm}
\usepackage{graphicx}
\usepackage{hyperref}
\usepackage{physics}
\usepackage{authblk}
\usepackage{tikz}
\usepackage{changepage}
\usepackage{tikz-cd}
\usepackage{float}
\usepackage{dsfont}
\usepackage{bm}
\usepackage{verbatim}
\usepackage{enumitem}
\usepackage{wrapfig}
\usepackage{subcaption}
\numberwithin{equation}{section}
\theoremstyle{plain} 
\newtheorem{theorem}{Theorem}[section]
\newtheorem{lemma}[theorem]{Lemma}     
\newtheorem{proposition}[theorem]{Proposition}

\newtheorem{corollary}[theorem]{Corollary}
 
\theoremstyle{definition} 
\newtheorem{definition}[theorem]{Definition}
\newtheorem{assumption}[theorem]{Assumption}

\theoremstyle{remark} 

\def\E{\mathbb{E}}
\def\P{\mathbb{P}}
\def\N{\mathbb{N}}

\def\R{\mathbb{R}}
\def\C{\mathbb{C}}

\def\d{\mathrm{d}}

\def\eps{\epsilon}
\let\Im\undefined
\newcommand{\Im}{\mathfrak{I}}

\let\Re\undefined
\newcommand{\Re}{\mathfrak{R}}

\title{Eigenstate Thermalization Hypothesis for Sample Covariance Matrices with General Covariance}
\author{Andrii Nykyforchyn\thanks{\texttt{an544@cornell.edu}
}}
\affil{\textit{Department of Mathematics, Cornell University}}
\date{\today}

\begin{document}
\maketitle
\begin{abstract}
We consider complex data matrices $Y=\Sigma^{1/2}X$, where $X$ has independent entries and $\Sigma$ is a deterministic population covariance matrix. We prove the Eigenstate Thermalization Hypothesis (ETH) in the bulk for its linearization with optimal Hilbert-Schmidt norm dependence, obtaining overlap estimates for both left and right singular vectors of $Y$ and, in particular, for eigenvectors of the associated sample covariance matrix $YY^*$.  We establish a complex analogue of the bulk estimates of Lin and Pan~\cite{Lin2026Eigenvector}, improving the operator norm dependence to optimal Hilbert–Schmidt dependence. Along the way, we prove averaged one- and two-resolvent local laws for both general and regular observables using the dynamic zig-zag strategy.
\end{abstract}

\setcounter{tocdepth}{1}
\tableofcontents

\section{Introduction}
In physics, the \emph{Eigenstate Thermalization Hypothesis (ETH)} asserts that eigenfunctions of a sufficiently chaotic quantum system are uniformly distributed in the phase space. Its quantitative
form predicts the scale of fluctuations around the average and the
size of off-diagonal matrix elements. These quantities were already studied by Feingold and Peres~\cite{PhysRevA.34.591}, while the term ETH was coined by
Srednicki~\cite{PhysRevE.50.888}, following earlier ideas of
Deutsch~\cite{PhysRevA.43.2046}. The hypothesis provides a mechanism for
thermalization in isolated quantum systems. We refer
to~\cite{D'Alessio03052016,Deutsch_2018} for the physical motivation
and further references.

In the mathematical literature, the same phenomenon is known as
\emph{Quantum Unique Ergodicity (QUE)}. The quantum ergodicity theorem
of Shnirelman, Colin de Verdi\`ere, and
Zelditch~\cite{Shnirelman1974,ColinDeVerdiere1985,Zelditch1987}
establishes equidistribution for a density-one subsequence of Laplace
eigenfunctions on compact manifolds with ergodic geodesic flow.
Rudnick and Sarnak~\cite{RudnickSarnak1994} conjectured that, on compact
negatively curved manifolds, equidistribution holds for all
eigenfunctions in the high-energy limit. The key point is to control all eigenfunctions; a similar result for most eigenfunctions (called \emph{Quantum Ergodicity}) is much simpler and was established earlier by Shnirelman~\cite{Shnirelman1974}. We remark that it is a purely limiting statement without optimizing the speed of convergence.

While the original question concerns realistic quantum systems, in random matrix theory, the analogue of ETH for Wigner matrices was first conjectured by Deutsch~\cite{PhysRevA.43.2046}.  It asserts that the matrix elements
of a deterministic observable $A$ in an orthonormal eigenbasis
$\{\bm{\psi}_i\}_{i=1}^N$ of a standard Wigner matrix concentrate
around their statistical averages. More precisely, we have
\begin{equation}
\label{eqn:ETH_wigner}
    \max_{i,j}
    \left|
        \langle\bm{\psi}_i,A\bm{\psi}_j\rangle
        -\delta_{ij}\langle A\rangle
    \right|
    \prec N^{-1/2}\|A\|,
\end{equation}
 where
$\langle A\rangle:=N^{-1}\operatorname{Tr}A$ and $\prec$ denotes stochastic domination (see Section~\ref{subsec:notation} for definition).

Probabilistic forms of local QUE were first established by Bourgade, Yau, and Yin, using the
eigenvector moment flow
in~\cite{Bourgade2017The,BourgadeYauYin2020}, while
Cipolloni, Erd\H{o}s, and Schr\"oder~\cite{Cipolloni2021Eigenstate}
proved ETH in the form above for arbitrary deterministic observables.
Sharp estimates for projection observables were proved
in~\cite{BenigniLopatto2022Fluctuations,BenigniEtAl2025EdgeFluctuations}.
For general observables, the optimal Hilbert-Schmidt dependence was
obtained in the bulk~\cite{CipolloniErdosSchroder2022RankUniform}
and then extended throughout the
spectrum~\cite{CipolloniErdosHenheik2023Edge}.

For more general ensembles, the statistical average usually depends on the energy and is described by
the solution matrix Dyson equation. ETH was proved
for deformed Wigner matrices~\cite{CipolloniEtAl2023Equipartition}
and for bulk singular vectors of deterministic matrices perturbed
by i.i.d. noise~\cite{CipolloniEtAl2024LowerBound}.
Erd\H{o}s and Riabov~\cite{Erds2024Eigenstate} proved the corresponding
bulk estimates for Wigner-type matrices with optimal Hilbert-Schmidt
dependence. Further results concern eigenvectors belonging to
different deformations~\cite{CipolloniEtAl2026Decorrelation}, random band
matrices~\cite{erdős2025zigzagstrategyrandomband}, and
Rosenzweig-Porter-type
model~\cite{cipolloni2026rosenzweigportertypemodel}. Optimal Hilbert-Schmidt ETH for general correlated Hermitian mean-field matrices,
including at edges and cusps, was established
in~\cite{erdős2026anomalousrateeigenstatethermalisation}.

\paragraph{Main result.} In this paper, we consider complex data matrices
\begin{equation}
    Y=\Sigma^{1/2}X\in\C^{P\times N},\quad P\sim N,
\end{equation}
where $X$ has independent centered entries of variance $1/N$, satisfying
$\E X^2_{i\mu}=0$ and having uniformly bounded moments of all orders
after rescaling by $\sqrt{N}$. The population covariance matrix
$\Sigma\in\C^{P\times P}$ is deterministic and uniformly elliptic, i.e. there exist $N$-independent positive constants $c_{\operatorname{cov}},C_{\operatorname{cov}}$ such that $c_{\operatorname{cov}}\leq \Sigma \leq C_{\operatorname{cov}}$.
To treat both left and right singular vectors of $Y$ at the same time,
we introduce the Hermitian linearization
\begin{equation}
    H:=\begin{pmatrix}
        0 & Y \\
        Y^* & 0
    \end{pmatrix},
    \qquad
    \bm{\psi}_i^{\pm}
    =\frac{1}{\sqrt{2}}\begin{pmatrix}
        \bm{u}_i \\
        \pm\bm{v}_i
    \end{pmatrix},
\end{equation}
where $\bm{u}_i$ and $\bm{v}_i$ are normalized left and right singular
vectors corresponding to a singular value $\sigma_i$, with
$\sigma_1\geq\sigma_2\geq\dots\geq\sigma_{N\land P}\geq0$.
Then $H\bm{\psi}_i^\pm=\pm\sigma_i\bm{\psi}_i^\pm$, so both families
of singular vectors are encoded in the eigenvectors of $H$.

As is the case for many mean-field random matrices, the resolvent
$G(z):=(H-z)^{-1}$, $z\in\C\setminus\R$, concentrates around a
deterministic matrix $M(z)$, which solves the corresponding
\emph{matrix Dyson equation}~\eqref{eqn:MDE_definition}.
Unlike in the Wigner case, the matrix $M$ is generally anisotropic,
i.e. not proportional to the identity, and in the block decomposition
takes the form
\begin{equation}
    M(z)=\begin{pmatrix}
        \Gamma(z) & 0 \\
        0 & m(z)I_N
    \end{pmatrix},
\end{equation}
where $m(z)$ is the Stieltjes transform of the limiting spectral distribution $\rho$ defined in~\ref{eqn:lsd_stieltjes}. As in the Wigner-type case~\cite{Erds2024Eigenstate}, the anisotropy
forces the normalized trace $\langle A\rangle$
in~\eqref{eqn:ETH_wigner} to be replaced by a more complicated
energy-dependent quantity, which in our case gives
\begin{equation}
    \langle\bm{\psi}_i^+,A\bm{\psi}_j^+\rangle
    \approx
    \delta_{ij}
    \frac{\langle\Im M(\gamma_i)A\rangle}{2\Im m(\gamma_i)}.
\end{equation}
Here $\gamma_i$ denotes the classical location of $\sigma_i$, and
$M(\gamma_i)$ and $m(\gamma_i)$ denote boundary values from the
upper half-plane.

We prove ETH (Theorem~\ref{thm:ETH}) in the bulk for $H$, with optimal
Hilbert--Schmidt dependence on deterministic observables; the error
in our overlap estimates for an observable
$A\in\C^{(P+N)\times(P+N)}$ is stochastically dominated by
\begin{equation}
    \frac{\langle|A|^2\rangle^{1/2}}{\sqrt N},
    \qquad
    \langle|A|^2\rangle:=\frac1N\operatorname{Tr}(A^*A).
\end{equation}
The estimates hold uniformly in indices $i,j$ whose classical
locations lie in the positive bulk, away from the origin and where
the self-consistent density is bounded below.
This gives the same Hilbert--Schmidt fluctuation scale as established
for Wigner and Wigner-type and general correlated
Hermitian matrices
in~\cite{CipolloniErdosSchroder2022RankUniform,Erds2024Eigenstate,erdős2026anomalousrateeigenstatethermalisation}.
By choosing observables supported on the corresponding blocks,
we obtain estimates for left, right, and mixed singular vector
overlaps (Corollary~\ref{cor:singular_vector_overlaps}). In particular, these give ETH for the nonzero bulk
eigenvectors of the sample covariance matrix $YY^*$.

Our result extends the bulk overlap estimates of Lin and
Pan~\cite{Lin2026Eigenvector} to the complex setting under uniform
ellipticity, and improves their operator norm dependence to the
optimal Hilbert-Schmidt dependence, meaning we improve the error bound from $\|A\|/\sqrt{N}$ to $\langle|A|^2\rangle^{1/2}/\sqrt{N}$. The improvement is particularly
significant for observables of low rank. Indeed, if $A$ has rank $r$,
then
\begin{equation}
    \frac{\langle|A|^2\rangle^{1/2}}{\sqrt N}
    \leq \frac{\sqrt r}{N}\|A\|.
\end{equation}
Our estimates thus recover
the $N^{-1/2}$ scale at macroscopic rank and improve to the $N^{-1}$
scale at bounded rank.
\paragraph{Proof strategy.} The main input in our proof of ETH is the averaged two-resolvent local law~\eqref{eqn:two_resolvent_two_regular}for regular
observables, stated in Theorem~\ref{thm:local_laws_regular}.  This approach was developed for Wigner
matrices~\cite{Cipolloni2021Eigenstate,CipolloniErdosSchroder2022RankUniform,cipolloni2022optimal}
and later used for sample covariance matrices by Lin and Pan~\cite{Lin2026Eigenvector} with operator norm dependence. Indeed, the spectral decomposition of the two-resolvent chain 
\begin{equation}
    \langle \Im G(\gamma_1)A\Im G(\gamma_2)A^*\rangle
\end{equation}
contains the squared eigenvector overlaps. The regularization~\eqref{eqn:regularization} subtracts the components of $A$ associated with the unstable directions of the
two-resolvent stability operator, giving a regular observable for which both the
deterministic approximation and the fluctuation bounds
improve. We establish these bounds with Hilbert-Schmidt dependence on the observables,
which yields the optimal scale in our overlap estimates of Theorem~\ref{thm:ETH}.

Lin and Pan~\cite{Lin2026Eigenvector} used the static approach
developed in~\cite{Cipolloni2021Eigenstate,CipolloniErdosSchroder2022RankUniform,cipolloni2022optimal}. In contrast, we prove the averaged one- and two-resolvent local
laws using the more recent dynamic zig-zag
strategy~\cite{CipolloniErdosHenheik2023Edge,cipolloni2023universality}.
We first establish the global laws of Proposition~\ref{prop:global}. In the zig
step, we evolve the data matrix along the Ornstein-Uhlenbeck-type
flow~\eqref{eqn:zig_flow}, while the spectral parameters follow the characteristic
flow~\eqref{eqn:characteristic_flow} towards smaller imaginary parts. This allows
us to propagate the estimates (see Proposition~\ref{prop:zig}), at the
cost of adding a Gaussian component. The zag step (Proposition~\ref{prop:zag}) transfers the estimates back
along another (covariance-preserving) Ornstein-Uhlenbeck-type flow~\eqref{eqn:zag_flow}, using a Green function
comparison argument as in~\cite{Erds2025Cusp,CipolloniEtAl2026Decorrelation}.
We combine the two steps in Section~\ref{sec:local_laws_ETH_proof}.

The zig flow changes the population covariance, and the characteristic flow
generally produces different spectral parameters on the two diagonal blocks.
We therefore consider generalized resolvents
$$
    G(\Lambda):=(H-\Lambda)^{-1},
    \qquad
    \Lambda=
    \begin{pmatrix}
        zI_P & 0\\
        0 & wI_N
    \end{pmatrix},
    \qquad
    \eta(\Lambda):=\min\{|\Im z|,|\Im w|\},
$$
where $z$ and $w$ lie in the same half-plane. We note that, to our knowledge, this is the second time after~\cite{Erds2024Eigenstate} that vector-valued spectral parameters
appear in the zig-zag literature. The generalized resolvent is generally
nonnormal, so the usual Ward and integral identities have to be replaced by (usually non-exact)
estimates for the two spectral parameters. The main difficulty is to control
the terms in the evolution equations while keeping the Hilbert-Schmidt
dependence on the observables.

We split the evolution equations for the one- and two-resolvent errors into
linear (dominant), forcing, and martingale terms. For the observables
$I_\pm=\operatorname{diag}(I_P,\pm I_N)$, the linear terms form closed systems.
We compute their propagators in Lemma~\ref{lem:Ipm_propagators}, together with
the mixed and regular versions in Lemma~\ref{lem:reg_propagators}. All nontrivial
propagators can be written in terms of the $2\times2$ matrix
in~\eqref{eqn:pt_definition}, which satisfies an explicit Riccati equation along the
characteristic flow. This gives the bounds of Corollary~\ref{cor:propagator_bounds}
in terms of ratios of the imaginary parts. We then use these bounds to integrate
the forcing and martingale terms.

To estimate these terms, we prove an integral bound for the matrix absolute
value $|G|$, inspired by~\cite[Appendix~A.2]{cipolloni2023universality}.
For a curve $(\Lambda_u)_{u\in[0,1]}$ in the upper-half-plane bulk domain with
uniformly bounded derivatives, Lemma~\ref{integral_estimate} gives
$$
    |G(\Lambda_0)|
    \lesssim
    \int_0^1\frac{\Im G(\Lambda_u)}{\eta(\Lambda_u)}\,\mathrm du
$$
in the operator sense, with very high probability. We use the singular value
decomposition of $Y$ to reduce the proof to an estimate for $2\times2$ resolvents.
In particular, the bound applies to the curves parametrized by the terminal
spectral parameters.

Together with the reduction inequalities of
Lemmas~\ref{lem:HS_reduction_inequality} and~\ref{trace_reduction_inequality},
this allows us to bound the longer resolvent chains in the forcing terms and
martingale quadratic variations by averaged two-resolvent chains containing
imaginary parts of the resolvents. The argument gives only logarithmic
losses and keeps the Hilbert-Schmidt norm of each observable. These estimates
are sufficient to close the zig propagation argument.

We first propagate the local laws for $I_\pm$ and then those for regular
observables, including the mixed two-resolvent laws. Since regularity is
preserved along the characteristic flow (Lemma~\ref{lem:regularity_time_independence}),
we can keep the observables fixed during the zig step. Finally, decomposing
arbitrary observables into their regular and $I_\pm$ parts gives the general
local laws, by Lemma~\ref{lem:Ipm_regular_is_enough}. The isotropic estimates
of Corollary~\ref{cor:isotropic_local_laws} follow by applying the averaged laws
to rank-one observables.

\subsection{Notations}
\label{subsec:notation}
Throughout the paper, $N$ is the asymptotic parameter, and $P$, $Y$, and all other quantities implicitly depend on it, unless specified otherwise. We denote the complex upper and lower half-planes by $\mathbb H$ and $\mathbb H^*$, respectively. For $d\in\mathbb N$, we adopt $[d]:=\{1,\ldots,d\}$. Given non-negative quantities $a(N),b(N)$, we say that $a$ is bounded by $b$ up to a constant and write $a\lesssim b$ if there exists an $N$-independent constant $C>0$ such that $a(N)\leq Cb(N)$. If $a\lesssim b$ and $b\lesssim a$, we say that $a$ and $b$ are comparable and write $a\sim b$. The same notation extends, in an obvious way, to positive semidefinite matrices.

We denote vectors in $\C^d$ using boldface letters, e.g. $\bm u$, and use the standard scalar product convention
\[
    \langle\bm u,\bm v\rangle
    :=\sum_{i\in[d]}\overline{u_i}v_i,
\]
with the induced Euclidean norm denoted by $\|\cdot\|$. Matrices of arbitrary size are usually denoted by capital letters, e.g. $B\in\C^{k\times d}$, and we denote their operator and infinity norms by 
\[
    \|B\|:=\sup_{\bm u\in\C^d,\ \|\bm u\|=1}\|B\bm u\|,\qquad \|B\|_{\infty}:= \max_{i\in [k],j\in [d]}|B_{ij}|.
\]
We denote the Hermitian conjugate of $B$ by $B^*$ and define its absolute value by $|B|:=\sqrt{B^*B}$. If $B$ is square, we denote its real and imaginary parts by
\[
    \Re B:=\frac{B+B^*}{2},
    \qquad
    \Im B:=\frac{B-B^*}{2i},
\]
and define its normalized trace to be $\langle B\rangle:=N^{-1}\operatorname{Tr}B$. We emphasize that, unlike the usual convention, the normalization is determined by index $N$ rather than the dimension of $B$. 

Let $\Omega:=\{\Omega^{(N)}(u):N\in \N, u\in \mathcal{U}^{(N)}\}$ be an $N$-dependent family of events that possibly depends on a parameter $u$ varying over some parameter set $\mathcal{U}^{(N)}$. We say $\Omega$ holds \emph{with very high probability} uniformly in $u\in \mathcal{U}^{(N)}$ if, for any $D>0$
\begin{equation}
    \sup_{u\in\mathcal{U}^{(N)}} \P[\Omega^{(N)}(u)]\geq 1-N^{-D},
\end{equation}
for $N\geq N_0(D)$ sufficiently large. We often discard the explicit dependence on $N$ and refer to $\Omega$ as a very-high-probability event.

Finally, we also introduce the notion of \emph{stochastic domination} (e.g. see~\cite{Erds2013The}). For two families
\begin{equation}
    X=\bigl(X^{(N)}(u): N\in\mathbb N,\ u\in U^{(N)}\bigr),
    \qquad
    Y=\bigl(Y^{(N)}(u): N\in\mathbb N,\ u\in U^{(N)}\bigr)
\end{equation}
of non-negative random variables indexed by $N$ and a possibly $N$-dependent parameter $u$, we say that $X$ is \emph{stochastically dominated} by $Y$, uniformly in $u$, if for every $\xi,D>0$ we have
\[
    \sup_{u\in U^{(N)}}
    \mathbb P\left(X^{(N)}(u)>N^\xi Y^{(N)}(u)\right)
    \leq N^{-D}
\]
for all sufficiently large $N\geq N_0(\xi,D)$. In this case, we write $X\prec Y$.
\paragraph{Acknowledgement.} The majority of the work was carried out during my research internship at the Institute of Science and Technology Austria (ISTA) in the research group of L\'aszl\'o Erd\H{o}s. I am very grateful to ISTA for its hospitality and to L\'aszl\'o Erd\H{o}s for suggesting the problem and supervising this project. I also thank Oleksii Kolupaiev, Volodymyr Riabov and Jaehun Lee for many helpful discussions.
\section{Setup and Main Results}
We work in a setting similar to~\cite{Lin2026Eigenvector}, with the main difference being that we consider the complex case. Specifically, we consider a data matrix of the form
\begin{equation}
\label{eqn:matrix_model}
    Y=\Sigma^{1/2}X\in\C^{P\times N},
\end{equation}
where $\Sigma\in\C^{P\times P}$ is deterministic and positive
semidefinite, and
$X=\{x_{i\mu}\}_{i\in[P],\,\mu\in[N]}$ is random matrix of independent entries satisfying 
\begin{equation}
    \E x_{i\mu}=0,\qquad
    \E x_{i\mu}^2=0,\qquad
    \E|x_{i\mu}|^2=\frac1N.
\end{equation}
The matrix $\Sigma$ is the population covariance matrix, corresponding to the covariance of each column of $\sqrt NY$; the sample covariance matrix $\widehat\Sigma=YY^*$ thus satisfies $\mathbb E\widehat\Sigma=\Sigma$. We impose the following assumptions on our model.
\begin{assumption}[High-dimensional regime]
\label{ass:one}
$P\sim N$ uniformly in $N$.
\end{assumption}

\begin{assumption}[$\Sigma$ uniformly elliptic]
\label{ass:two}
There exist $N-$independent positive constants $c_{\textnormal{cov}}, C_{\textnormal{cov}}$ such that 
\begin{equation}
    c_{\textnormal{cov}} \leq \Sigma \leq C_{\textnormal{cov}}
\end{equation}
uniformly in $N$.    
\end{assumption}
\begin{assumption}[Bounded moments]
\label{ass:three}
For all $p\in \N$, there exist $N-$independent $C_p>0$ such that 
\[
\E|x_{i\mu}|^p \leq \frac{C_p}{N^{p/2}}
\]
uniformly in $N,$ $i\in [P]$ and $\mu \in [N]$.    
\end{assumption}

We study the sample covariance
matrix $\widehat\Sigma:=YY^*$ through the Hermitian \emph{linearization} $H$ as in~\cite{Lin2026Eigenvector} 
\begin{equation}
H: = \begin{pmatrix}
    0 & Y \\
    Y^* & 0
\end{pmatrix} \in \C^{(P+N)\times (P+N)}.
\end{equation}

This allows us to use Hermitian resolvent methods while treating
the left and right singular vectors of $Y$ in a unified framework. Explicitly, let $\sigma_1\geq \sigma_2\geq \dots \geq \sigma_{N\land P}$ be the singular values, and let $\bm v_k\in \C^{N}$ and $\bm u_i\in \C^{P}$ be the corresponding normalized right and left singular vectors of $Y$. Define an orthonormal basis $\{\bm{\xi}_i\}_{i\in [P+N]}$ for $\C^{P+N}$ as 
\begin{equation}
    \bm \xi_{2k} := \begin{pmatrix}
        0 \\
        \bm v_k
    \end{pmatrix}, \qquad \bm \xi_{2k-1} := \begin{pmatrix}
        \bm u_k \\
        0
    \end{pmatrix} \quad \textnormal{for } k\in [P\land N],
\end{equation}
and
\begin{equation}
    \bm \xi_{P\land N + k} := \begin{pmatrix}
        \mathbf{1}_{\{P>N\}} \bm u_{k} \\
        \mathbf{1}_{\{P<N\}} \bm v_{k} 
    \end{pmatrix},\quad \textnormal{for } k\in [P\lor N, P\land N].
\end{equation}
In this basis, the matrix $H$ is represented by
\begin{equation}
    \left[\bigoplus_{i=1}^{P\land N} \begin{pmatrix}
     0 & \sigma_i \\
     \sigma_i & 0
 \end{pmatrix}\right] \oplus (0)_{P\lor N-P\land N},
\end{equation}
therefore the eigenvalues of $H$ are the pairs $\pm\sigma_i$ for
$i\in [P\land N]$, together with $|P-N|$ additional zero eigenvalues. The corresponding eigenvectors are then
\begin{equation}
    \bm \psi_{i}^{\pm}: = \frac{1}{\sqrt{2}}(\bm \xi_{2i-1}\pm \bm \xi_{2i}),
\end{equation}
together with the remaining basis vectors $\bm \xi_{k}$ for $k\in [2P\land N, P+N]$.

Following the block structure above, for any matrix $R\in\C^{(P+N)\times(P+N)}$, we use the
block decomposition 
\begin{equation}
    R=\begin{pmatrix}
        R_{11}&R_{12}\\
        R_{21}&R_{22}
    \end{pmatrix},
\end{equation}
where $R_{11}\in\C^{P\times P}$ and $R_{22}\in\C^{N\times N}$. Conversely, for $A\in\C^{P\times P}$, we use the same symbol for its embedding
\begin{equation}
\label{eqn:P_embedding}
    \begin{pmatrix}
        A&0\\
        0&0
    \end{pmatrix}
    \in\C^{(P+N)\times(P+N)},
\end{equation}
and denote
\begin{equation}
\label{eqn:pm_extension}
    A_\pm:=\begin{pmatrix}
        A&0\\
        0&\pm I_N
    \end{pmatrix}.
\end{equation}
In particular, we write $I_\pm:=(I_P)_\pm$.
\subsection{Generalized Resolvent and Matrix Dyson Equation}
\label{subsec:generalized_resolvent}
The structure of our methods forces us to make use of resolvents with a vector-valued spectral parameter, which were first considered in~\cite{Erds2024Eigenstate}. We define the (generalized) resolvent 
\begin{equation}
\label{eqn:generalized_resolvent}
    G(\Lambda): = (H-\Lambda)^{-1},
\end{equation}
where the spectral parameter $\Lambda$ takes the form 
\begin{equation}
    \label{two_scalar_structure}
    \Lambda = \begin{pmatrix}
    z I_M & 0 \\
    0 & wI_N
\end{pmatrix}
\end{equation}
for $z,w \in \C$ in the same half-plane. We identify the matrix $\Lambda$ with the pair $(z,w)\in\mathbb C^2$ and write $\Lambda \equiv (z,w)$. In the case $w$ and $z$ are equal, we recover the standard resolvent that satisfies a number of well-known properties, most notably the Ward identity and trivial bound. In our case, they still hold, though in modified form; we present the details in Appendix~\ref{appendix:two_scalar_resolvent}. 

As usual, we will be mostly interested in spectral parameters with the small value of imaginary part, thus we introduce 
\begin{equation}
    \eta^z(\Lambda):= |\Im z|, \quad \eta^w(\Lambda):= |\Im w|, \quad \eta(\Lambda): = \min (\eta^z,\eta^w). 
\end{equation}
We omit the argument $\Lambda$ when it is clear from the context. Most of the estimates in the paper will be given in terms of $\eta$.

We next introduce the deterministic approximation $M\equiv M(\Lambda)$ to $G(\Lambda)$, defined as the unique solution to the matrix Dyson equation (MDE):
\begin{equation}
\label{eqn:MDE_definition}
-M^{-1}=\Lambda+\mathcal S[M],\qquad \operatorname{sgn}(\Im \Lambda)(\Im M)\ge0,
\end{equation}
where $\mathcal{S}$ is the \emph{self-energy operator} that acts on $\C^{(P+N)\times(P+N)}$ by $\mathcal{S}[B]:=\E HBH$. In our model, the self-energy operator is given by
\begin{equation}
\label{eqn:self-energy_operator}
    \mathcal{S}[R]  = \begin{pmatrix}
  \langle R_{22}\rangle\Sigma & 0 \\
    0 & \langle \Sigma R_{11}\rangle I_N
\end{pmatrix},
\end{equation}
therefore the straightforward computation shows that the solution has a block structure 
\begin{equation}
M=\begin{pmatrix}
    \Gamma & 0 \\
    0 & m I_N
\end{pmatrix},
\end{equation}
with $\Gamma$ and $m$ given by a system of equations 
\begin{equation}
    \label{eqn:MDE_block_decomposition}
    \begin{cases}
        -\Gamma^{-1} = z+m\Sigma \\
        -m^{-1} = w + \langle \Sigma\Gamma\rangle
    \end{cases} 
\end{equation}
together with $\operatorname{sgn}(\Lambda)(\Im \Gamma),\operatorname{sgn}(\Lambda)(\Im m)>0$. Note that since $\Sigma$ is Hermitian, \eqref{eqn:MDE_block_decomposition} shows that $\Gamma$ commutes with $\Sigma$.

We note that~\eqref{eqn:self-energy_operator} can alternatively be written as 
\begin{equation}
    \mathcal{S}[R] = \frac{1}{2}\langle R\Sigma_+ \rangle\Sigma_+ - \frac{1}{2}\langle R\Sigma_-\rangle \Sigma_-, 
\end{equation}
for $\Sigma_{\pm}$ as in~\eqref{eqn:pm_extension}. More generally, for an arbitrary positive semidefinite matrix $D\in\mathbb C^{P\times P}$, we use the notation
\begin{equation}
\mathcal S_D[R]
:=\frac12\langle RD_+\rangle D_+
-\frac12\langle RD_-\rangle D_-
=
\begin{pmatrix}
\langle R_{22}\rangle D & 0\\
0 & \langle DR_{11}\rangle I_N
\end{pmatrix},
\end{equation}
which has an interpretation as the self-energy operator of a linearization of a data matrix with population covariance $D$. In particular, $\mathcal S=\mathcal S_\Sigma$. We also note that the representation above shows the following trace-symmetry property of $\mathcal{S}_D$ 
\begin{equation}
\label{eqn:trace_symmetry}
\langle\mathcal{S}_{D}[R]Q\rangle = \langle\mathcal{S}_{D}[Q]R\rangle, \qquad R,Q\in\C^{(P+N)\times(P+N)}
\end{equation}

In the paper, we will also consider two-resolvent chains $G_1 AG_2$
where $A\in \C^{(P+N)\times (P+N)}$ and $G_i\equiv G(\Lambda_i)$ are resolvents at potentially different spectral parameters. We denote the corresponding deterministic approximations by $M_{12}^{A}\equiv M^{A}(\Lambda_1,\Lambda_2)$ and define them through the
\emph{two-body stability operator}
\begin{equation}
    \mathcal B_{12}[R]:=R-M_1\mathcal S[R]M_2,
    \qquad M_j:=M(\Lambda_j),
\end{equation}
acting on $\mathbb C^{(P+N)\times(P+N)}$. Specifically, the deterministic
approximation to $G_1AG_2$ is given by
\begin{equation}
\label{eqn:two_deterministic_definition}
    M_{12}^{A}:=\mathcal B_{12}^{-1}[M_1AM_2].
\end{equation}
The existence and uniqueness of $M$ is proved in~\cite{10.1093/imrn/rnm086} and existence and uniqueness of $M_{12}^A$ follows from the calculation in Proposition~\ref{prop:two_resolvent_explicit} and the bound in Lemma~\ref{lem:denum_bound}.

For spectral parameters we consider, the operator norm $\|M\|$ stays of order $1$ (Proposition~\ref{prop:bulk}). For the two-resolvent approximation, however, $\|M_{12}^A\|$ can be of order $1/\min(\eta_1,\eta_2)$, even when the $A$ satisfies $\|A\|\lesssim 1.$ This motivates the definition of regular observables, for which the potentially singular part is subtracted. A more general definition can be found in \cite{Lin2026Eigenvector}; however, for the proof of ETH the following one suffices:
\begin{definition}[Regular Observables]
\label{def:regular_observables}
    Let $A\in \C^{(P+N)\times (P+N)}$ be a deterministic matrix. For $\Lambda\equiv (z,w)\in \mathbb{H}^2 \cup (\mathbb{H}^*)^2$ we define the $\Lambda$-regularization\footnote{This is called one-point regularization in \cite{Lin2026Eigenvector}.} of $A$ by 
    \begin{equation}
    \label{eqn:regularization}
        (A)_{\Lambda}^\circ :=A-\frac{\langle \Im \Gamma(\Lambda) A_{11}\rangle}{\langle \Im \Gamma(\Lambda)\rangle}I_P - \langle A_{22}\rangle I_N,
    \end{equation}
    where $I_P$ and $I_N$ denote the identity matrices on the first and
    second diagonal blocks, respectively, extended by zero to the other blocks. We say that $A$ is $\Lambda$-regular if $A=(A)_{\Lambda}^\circ$.
\end{definition}

We immediately see that if a matrix $A$ is $ \Lambda$-regular, then it is also $ \Lambda^*$-regular and so is $A^*$. 

We show that $\|M_{12}^A\|$ stays $O(\|A\|)$ for regular matrices and discuss properties of deterministic approximations for both arbitrary and regular matrices in detail in section~\ref{section:deterministic}. For a more detailed overview of the Matrix Dyson Equation, see~\cite{erdos2019matrixdysonequationapplications}.
\subsection{Zig-Zag Strategy and Spectral Domains}
\label{subsec:zigzag-domains}
As in~\cite{CipolloniErdosSchroder2022RankUniform} and~\cite {Lin2026Eigenvector}, we deduce the ETH from concentration estimates (local laws) for resolvent chains of length two. We prove these local laws using the zig-zag strategy developed by Erd\H{o}s and collaborators. The argument consists of three steps. We first establish a \emph{global law}, which gives the required estimates for the spectral parameters with a macroscopic imaginary part. In the \emph{zig step}, we evolve the data matrix along an Ornstein-Uhlenbeck-type flow, while the spectral parameters follow a coupled deterministic characteristic flow. This allows us to propagate the estimates to smaller imaginary parts, at the cost of adding a flat Gaussian component to the matrix.
In the \emph{zag step}, we use a second Ornstein–Uhlenbeck-type flow that preserves the covariance. By performing a cumulant expansion along this flow, we transfer the estimates to the target ensemble. Repeating the zig-zag steps, we obtain the local laws down to the desired spectral scale. For a great overview of the zig-zag strategy for a broad class of matrix ensembles, see~\cite{erdős2025zigzagstrategyrandomband}.

We now introduce the flows and define the spectral domains on which the local laws will be stated.

\paragraph{Zig flow.} Let $B_t \in \mathbb{C}^{P\times N}$ be a matrix of iid. complex standard Brownian motions. We consider the flow 
\begin{equation}
\label{eqn:zig_flow}
    \mathrm{d} Y_t = -\frac{1}{2} Y_t\mathrm{d}t+\frac{1}{\sqrt{N}}\d B_t, \quad Y_{t=t_{0}} = Y_{t_0},
\end{equation}
and denote the corresponding stochastic semigroup by $\mathfrak F_{\mathrm{zig}}^t$. For simplicity, considering $t_0=0$, a simple computation shows that for $t\geq 0$ we have 
\begin{equation}
\label{eqn:zig_ensemble_formula}
Y_t
=
\mathfrak F_{\mathrm{zig}}^{t}[Y_0]
\stackrel{\mathrm d}{=}
e^{-t/2}Y_{0}
+\sqrt{1-e^{-t}}W,
\end{equation}
where $W$ is an independent of $Y_0$ matrix of iid. complex normals of variance $1/N$. Unlike in the Wigner case~\cite{Cipolloni2021Eigenstate}, the covariance matrix $\Sigma_t$ for $Y_t$ is not kept constant. From the equation above, it satisfies
\begin{equation}
    \Sigma_t = e^{-t}\Sigma_{0} + (1-e^{-t})I_P,
\end{equation}
and the corresponding self-energy operator is then
\begin{equation}
\label{eqn:self-energy_evolution}
\mathcal S_{\Sigma_t}
=e^{-t}\mathcal S_{\Sigma_{t_0}}
+\bigl(1-e^{-t}\bigr)\mathcal S_{I_P}.
\end{equation}
As before, we write $H_t$ for the linearization of $Y_t$ and $G_t(\Lambda) = (H_t-\Lambda)^{-1}$. Analogously, by $M_t(\Lambda)=\operatorname{diag}(\Gamma_t(\Lambda),m_t(\Lambda)I_N)$ we denote the solution to the MDE with self-energy operator $\mathcal S_{\Sigma_t}$. We use the same time subscript for the two-resolvent approximation $M_{12,t}^A$.

Together with the matrix flow, we evolve the spectral parameter $\Lambda_t\equiv(z_t,w_t)$ along the deterministic \emph{characteristic flow} associated with~\eqref{eqn:zig_flow} by 
\begin{equation}
\label{eqn:characteristic_flow}
    \dot{\Lambda}_t = - \frac{1}{2}\Lambda_t - \mathcal{S}_{I_P} [M_t(\Lambda_t)], \quad \Lambda_{t=0} = \Lambda_{0},
\end{equation}
which corresponds to 
\begin{equation}
\label{eqn:spectral_parameter_component_derivative}
    \begin{cases}
        \dot{z}_t = -\frac{1}{2}z_t - m_t, \\
        \dot w_t = - \frac{1}{2}w_t - \langle \Gamma_t \rangle
    \end{cases}
\end{equation}
in components. We denote the corresponding flow map by $\Theta_{s,t}$, so that $\Theta_{s,t}(\Lambda_s)=\Lambda_t$, with the dependence on the covariance trajectory suppressed. This flow preserves the two-scalar form of $\Lambda_t$, but in general the two components evolve differently. Thus, the generalized resolvents of form~\eqref{eqn:generalized_resolvent} arise naturally even when the final spectral parameter is scalar.
\paragraph{Zag flow.} Unlike in the zig step, where we add flat Gaussian component and generally change the covariance moment of $Y$, the zag step is chosen such that the covariance remains fixed. More precisely, for an initial ensemble $Y_0$ with covariance $\Sigma_0$, we consider 
\begin{equation}
\label{eqn:zag_flow}
    \mathrm dY_s
=-\frac{1}{2} Y_s\mathrm ds
+\frac{1}{\sqrt N}\Sigma_{0}^{1/2}\mathrm dB_s,
\quad
 Y_{s=0}=Y_0,
\end{equation}
where $B_s$ is again a matrix of iid. complex standard Brownian motions. The semigroup $\mathfrak{F}_{\mathrm{zag}}^s$ corresponding to the flow then satisfies
\begin{equation}
\label{eqn:zag_ensemble_formula}
Y_s
=
\mathfrak F_{\mathrm{zag}}^{s}[Y_0]
\stackrel{\mathrm d}{=}
e^{-s/2}Y_{0}
+\sqrt{1-e^{-s}}\Sigma_{0}^{1/2}W,
\end{equation}
where $Y_s$ clearly has the same covariance matrix as $Y_0$. Consequently, the self-energy operator remains equal to $\mathcal S_{\Sigma_{t_0}}$. We keep the spectral parameters fixed during this step, so the one- and two-resolvent approximations remain unchanged.

\paragraph{Spectral domains.} Since the ETH is deduced from the local laws with scalar spectral parameters, we first define the scalar bulk at terminal time and then transport it backwards along the characteristic flow~\eqref{eqn:characteristic_flow}. Fix the total zig time $0<T(N)\lesssim 1$ to be specified later.  Set $\Sigma_T=\Sigma$  and consider the characteristic flow on $[0,T]$.  We prescribe the covariance trajectory by the terminal condition $\Sigma_T=\Sigma$, so that
\begin{equation}
\Sigma_t=e^{T-t}\Sigma-(e^{T-t}-1)I_P,
\qquad t\in[0,T].
\end{equation}
We assume throughout that $T$ is small enough so that $\Sigma_t$ satisfies $\Sigma_t\sim I_P$ uniformly on $[0,T]$. In the sequel, we always assume that the parameter $t$ falls inside $[0,T]$.

For a scalar spectral parameter
$z\in \C\setminus\R$, let $m_{T}(z)$ denote the
scalar component of the solution to the MDE at time $T$ at parameter $zI_{P+N}$. It is the Stieltjes transform of a deterministic probability measure $\rho$ on $\R$, i.e.,
\begin{equation}
\label{eqn:lsd_stieltjes}
    m_{T}(z)
    =\int_{\R}\frac{\rho(\mathrm{d}E)}{E-z}.
\end{equation}
Following~\cite{Lin2026Eigenvector}, we refer to $\rho$ as the
limiting spectral distribution (LSD). The support of $\rho$ consists of finitely many
bounded intervals, possibly together with an atom at the origin.
Away from the origin, $\rho$ admits a continuous density,
denoted by the same symbol, which is real analytic wherever
it is strictly positive. By the Stieltjes inversion formula,
\begin{equation}
    \rho(E)
    = \frac{1}{\pi}\lim_{\eta\to 0^+}
    \Im m_T(E+i\eta)
\end{equation}
almost surely. We define the (positive) scalar bulk $\mathbb{D}_{\mathrm{sc}}\equiv \mathbb{D}_{\mathrm{sc}}(\kappa,T)$ by 
\begin{equation}
\label{eqn:bulk_scalar}
    \mathbb{D}_{\mathrm{sc}}:=\{z\in \mathbb{C}\setminus \R:  \Re z \in [\kappa,\kappa^{-1}], \rho(\Re z)\geq \kappa  \textnormal{ and } 0<|\Im z|\leq \kappa^{-1} \},
\end{equation}
and denote by $\mathbb{D}_{\mathrm{real}}:=\R\cap \overline{\mathbb{D}}_{\mathrm{sc}}$ the positive bulk on the real axis. Recall that $\Theta_{s,t}$ denotes the characteristic flow map
associated with \eqref{eqn:characteristic_flow}, so that $\Lambda_t=\Theta_{s,t}(\Lambda_s)$. For every $t\in[0,T]$, we define the
time-dependent bulk domain by
\begin{equation}
    \mathbb D_t :=
    (\Theta_{t,T})^{-1}
    \left(
        \left\{(z,z):z\in\mathbb D_{\mathrm{sc}}\right\}
    \right).
\end{equation}
 In particular, $\mathbb D_T$ consists of scalar spectral parameters, while for $t<T$ the domain $\mathbb D_t$ generally contains two-component parameters $\Lambda\equiv (z,w)$
with $z\neq w$. In Section~\ref{section:deterministic}, we show that the transported domains above are well-defined. Finally, for $\gamma>0$, we define the truncated bulk domains
\begin{equation}
    \mathbb D_{t,\gamma}
    :=\left\{
        \Lambda\in\mathbb D_t:
        \eta(\Lambda)\geq N^{-1+\gamma}
    \right\},
\end{equation}
Our goal will be to extend the estimates to $\mathbb D_{t,\gamma}$ for $\gamma$ arbitrarily small.
\subsection{Local Laws}
\label{subsec:local_laws}
We now state the local laws on the spectral domains introduced above. Note that even if we start with the matrix ensemble of the form~\ref{eqn:matrix_model}, the zig step generally introduces ensembles that no longer belong to this class. To encompass all the matrix ensembles that we will encounter along the zig and zag trajectories, we introduce a notion of \emph{admissible ensembles}. Recall that at terminal time $T$ we have $\Sigma_T = \Sigma$.
\begin{definition}[Admissible ensemble] 
\label{def:t-admissible_ensemble}
We say a random matrix ensemble $\tilde{Y}\in \C^{P\times N}$ is $t(N)-$admissible if it's distribution satisfies 
\begin{equation}
    \tilde{Y} \stackrel{\mathrm{d}}{=} \sqrt{\theta}\Sigma^{1/2}\tilde{X}+(\Sigma_t - \theta \Sigma)^{1/2} W
\end{equation}
for some scalar $\theta(N)\in [0,1]$ satisfying 
\begin{equation}
    \Sigma_t - \theta \Sigma \geq 0,
\end{equation}
where $\Sigma$ is the covariance matrix of the initial ensemble $Y$, $\tilde{X}$ satisfies the Assumptions~\ref{ass:one}-\ref{ass:three} and $W$ a matrix of iid. complex normals of variance $1/N$ independent of $\tilde{X}$.
\end{definition}
Note that, by the definition above, the original ensemble is $T-$admissible. It is easy to see that every $t-$admissible ensemble has covariance $\Sigma_t$ independent of $\theta$. In particular, its self-energy operator and  the deterministic approximations are given with respect to $\Sigma_t.$

All results below are stated for a $t-$admissible ensemble with $t\in (0,T]$. We drop index $t$ in the notation for the resolvent, deterministic approximations, and regularization, retaining it only in the spectral domain $\mathbb D_t$. 
\begin{theorem}[Averaged local laws for general observables]
\label{thm:local_laws_general}
    Fix (small) $\gamma \in (0,1)$. For deterministic $B\in \C^{(P+N)\times (P+N)}$ and $\Lambda\in\mathbb{D}_{t,\gamma}$ we have the \textbf{averaged one-resolvent local law}:
    \begin{equation}
    \label{eqn:general_one_local_law}
        |\langle (G(\Lambda) - M(\Lambda))B\rangle| \prec \frac{\langle |B|^2\rangle^{1/2}}{N\eta},  
    \end{equation}
     Similarly, for any deterministic $B_1,B_2\in \C^{(P+N)\times (P+N)}$ and $\Lambda_1,\Lambda_2 \in \mathbb{D}_{t,\gamma}$, we have the \textbf{averaged two-resolvent local law}
    \begin{equation}
\label{eqn:general_two_local_law}
        |\langle (G(\Lambda_1)B_1G(\Lambda_2) - M_{12}^{B_1})B_2\rangle| \prec \langle|B_1|^2\rangle^{1/2}\langle |B_2|^2\rangle^{1/2}\left(\frac{1}{N\eta_1\eta_2}+\frac{1}{\sqrt{N\eta_1\eta_2}}\right),
    \end{equation}
    with the $1/\sqrt{N\eta_1\eta_2}$ term on the right-hand side absent if both observables belong to $\{I_+,I_-\}$. The stochastic domination estimates are uniform in deterministic matrices and spectral parameters.
\end{theorem}
If the observables are regular, as in the Wigner case, the estimates improve by roughly a factor of $\sqrt{\eta}$ per regular observable.
\begin{theorem}[Averaged local laws for regular observables]
\label{thm:local_laws_regular}
Fix (small) $\gamma \in (0,1)$. For deterministic $\Lambda\in\mathbb{D}_{t,\gamma}$ and $\Lambda-$regular $A\in \C^{(P+N)\times (P+N)}$  we have 
    \begin{equation}
        |\langle (G(\Lambda) - M(\Lambda))A\rangle| \prec \frac{\langle |A|^2\rangle^{1/2}}{N\sqrt{\eta}},  
    \end{equation}
     Similarly, let $\Lambda_1,\Lambda_2\in\mathbb D_{t,\gamma}$
and let $A,B\in\C^{(P+N)\times(P+N)}$ be
deterministic matrices. If $A$ is $\Lambda_1$-
or $\Lambda_2$-regular, while $B$ is arbitrary,
then
\begin{equation}
\label{eqn:regular_local_law_mixed}
\left|\left\langle
\left(G(\Lambda_1)AG(\Lambda_2)-M_{12}^A\right)B
\right\rangle\right|
\prec
\frac{
\langle|A|^2\rangle^{1/2}
\langle|B|^2\rangle^{1/2}
}{
\sqrt{N\eta_1\eta_2}
}.
\end{equation}
If, in addition, $B$ is $\Lambda_1$- or
$\Lambda_2$-regular (not necessarily with
respect to the same spectral parameter as $A$),
then the estimate improves to
\begin{equation}
\label{eqn:two_resolvent_two_regular}
\left|\left\langle
\left(G(\Lambda_1)AG(\Lambda_2)-M_{12}^A\right)B
\right\rangle\right|
\prec
\frac{
\langle|A|^2\rangle^{1/2}
\langle|B|^2\rangle^{1/2}
}{
\sqrt{N\eta_{\mathrm{min}}}
},
\end{equation}
where $\eta_{\mathrm{min}}: = \min(\eta_1,\eta_2)$. As before, all stochastic domination estimates are uniform in deterministic matrices and spectral parameters.
\end{theorem}
As a corollary of Theorems~\ref{thm:local_laws_general} and~\ref{thm:local_laws_regular}, we obtain the isotropic versions of local laws.
\begin{corollary}[Isotropic one- and two-resolvent local laws]
\label{cor:isotropic_local_laws}
Fix (small) $\gamma\in(0,1)$ and let
$u,v\in\C^{P+N}$ be deterministic vectors.
For $\Lambda\in\mathbb{D}_{t,\gamma}$, we have
the \textbf{isotropic one-resolvent local law}
\begin{equation}
    |\langle v,(G(\Lambda)-M(\Lambda))u\rangle|
    \prec \frac{\|u\|\|v\|}{\sqrt{N\eta}}.
\end{equation}
Similarly, for any deterministic
$A\in\C^{(P+N)\times(P+N)}$ and
$\Lambda_1,\Lambda_2\in\mathbb{D}_{t,\gamma}$,
we have the \textbf{isotropic two-resolvent local law}
\begin{equation}
    \left|
    \left\langle v,
    \left(G(\Lambda_1)AG(\Lambda_2)-M_{12}^A\right)u
    \right\rangle
    \right|
    \prec
    \frac{\langle|A|^2\rangle^{1/2}\|u\|\|v\|}
    {\sqrt{\eta_1\eta_2}}.
\end{equation}
If $A$ is $\Lambda_1$- or $\Lambda_2$-regular,
the latter estimate improves to
\begin{equation}
    \left|
    \left\langle v,
    \left(G(\Lambda_1)AG(\Lambda_2)-M_{12}^A\right)u
    \right\rangle
    \right|
    \prec
    \frac{\langle|A|^2\rangle^{1/2}\|u\|\|v\|}
    {\sqrt{\eta_{\min}}}.
\end{equation}
All estimates are uniform in deterministic vectors,
matrices, and spectral parameters.
\end{corollary}
The proof of Corollary~\ref{cor:isotropic_local_laws} follows by decomposing the rank-one observable $\bm{u}\bm{v}^*$ into its regular and $I_{\pm}$ parts and applying Theorems~\ref{thm:local_laws_general} and~\ref{thm:local_laws_regular} to the resulting resolvent chains, using the deterministic bounds of Propositions~\ref{prop:bulk} and~\ref{prop:two_approximation_bound}. The argument is similar to the proof of Lemma~\ref{lem:Ipm_regular_is_enough}.

Finally, note that the identity
\begin{equation}
\label{eqn:deterministic_imaginary_approximation}
    \Im G(\Lambda) = \frac{G(\Lambda) - G^*(\Lambda)}{2i} = \frac{G(\Lambda) - G(\Lambda^*)}{2i}
\end{equation}
implies, by linearity, that the preceding local laws hold when any of the resolvents are replaced by their imaginary parts. The corresponding deterministic approximations are then given by applying the corresponding linear combinations to the original approximations. In particular, for the one-resolvent case, the approximation to $\Im G(\Lambda)$ is given by $\Im M(\Lambda)$ and for $\Im G_1 A\Im G_2$ it is
\begin{equation}
   \widehat{M}_{12}^A:=\frac{1}{4}\left(M_{1^*2}^A + M_{12^*}^A -M_{12}^A-M_{1^*2^*}^A \right),
\end{equation}
where a starred index means that the corresponding spectral parameter is replaced by the Hermitian conjugate. 

\subsection{Eigenstate Thermalization Hypothesis}
We finally state and prove the main theorem of this paper, the Eigenstate Thermalization Hypothesis using the estimates of Theorem~\ref{thm:local_laws_regular}. Before doing so, we introduce the classical locations of singular values. Recall that $\sigma_1\geq\cdots\geq\sigma_{P\wedge N}$
are the singular values of $Y$. Using the same notation as~\cite{Lin2026Eigenvector}, we define their
classical locations $\gamma_1\geq \dots \geq \gamma_{P\land N}$ by
\begin{equation}
    \rho([\gamma_i,\infty)) = \frac{i - 1/2}{2N}, \qquad \text{for } i\in [P\land N],
\end{equation}
then we have.
\begin{theorem}[Eigenstate Thermalization Hypothesis] Let $Y$ satisfy the Assumptions~\ref{ass:one}-\ref{ass:three}. For any deterministic $B\in\C^{(P+N)\times(P+N)}$ we have
\label{thm:ETH}
\begin{equation}
\label{eqn:ETH}
       \left|\langle \bm \psi_i^+,B\bm \psi_j^+\rangle-\delta_{ij}\frac{\langle\Im M(\gamma_i) B\rangle}{2\Im m(\gamma_i)}\right| \prec \frac{\langle |B|^2\rangle^{1/2}}{\sqrt{N}}
\end{equation}
uniformly in deterministic matrices and bulk indices $i,j\in [P\land N]$ with $\gamma_i,\gamma_j \in \mathbb{D}_{\mathrm{real}}$.
\end{theorem}
Here $M(E)$ (similarly $m(E)$) for $E>0$ denotes the boundary extension of $M$ at $E$ from the upper half-plane,
given by
\begin{equation}
M(E):=\lim_{\eta\to 0^+}M(E+i\eta),
\end{equation}
that exists by~\cite{Knowles2017Anisotropic}.

Recall that $\bm\psi_i^+$ is given by 
\begin{equation}
    \bm\psi_i^+ = \frac{1}{\sqrt{2}}\begin{pmatrix}
        \bm u_i \\
        \bm v_i
    \end{pmatrix},
\end{equation}
where $\bm v_i$ and $\bm u_i$ are right and left singular vectors of $Y$ corresponding to $\sigma_i$. We thus have an immediate corollary, which is the main conceptual result of the paper. We also remark that $\bm{u}_i$ are precisely the eigenvectors of the associated sample-covariance matrix $\hat{\Sigma} = YY^*$ with the corresponding eigenvalues $\sigma_i^2$.
\begin{corollary}[Singular vector overlap]
\label{cor:singular_vector_overlaps}Under the same assumptions as above, let $A\in \C^{P\times P}, B \in \C^{N\times N},$ and $C\in \C^{P\times N}$ be deterministic matrices, then 
\begin{align}
    \left|\langle \bm u_i,A\bm u_j\rangle-\delta_{ij}\frac{\langle\Im \Gamma(\gamma_i) A\rangle}{\Im m(\gamma_i)}\right| &\prec \frac{\langle |A|^2\rangle^{1/2}}{\sqrt{N}},\\
    \left|\langle \bm v_i,B\bm v_j\rangle-\delta_{ij}\langle B\rangle\right| &\prec \frac{\langle |B|^2\rangle^{1/2}}{\sqrt{N}}, \\
    \left|\langle \bm u_i,C\bm v_j\rangle\right| &\prec \frac{\langle |C|^2\rangle^{1/2}}{\sqrt{N}},
\end{align}
    uniformly in deterministic matrices and indices $i,j\in[P\wedge N]$ with $\gamma_i,\gamma_j\in\mathbb D_{\mathrm{real}}$.
\end{corollary} 

As in~\cite{Lin2026Eigenvector} and much of the ETH literature, the main ingredient in the proof of Theorem~\ref{thm:ETH} is the two-resolvent regular local law~\eqref{eqn:two_resolvent_two_regular}, applied to the resolvent chain 
\begin{equation}
\label{eqn:ETH_resolvent_chain}
    \langle\Im G(\gamma_i+i\eta) (B)^\circ_{\gamma_i+i\eta} \Im G(\gamma_j+i\eta) (B^*)^\circ_{\gamma_i+i\eta}\rangle,
.\end{equation}
together with a standard result on the fluctuations of singular values proved in~\cite[Theorem~3.12]{Knowles2017Anisotropic}.
\begin{proposition}[Singular value rigidity]
\label{prop:singular_value_rigidity}
    Under Assumptions~\ref{ass:one}-\ref{ass:three}
    \begin{equation}
        |\gamma_i-\sigma_i|\prec \frac{1}{N},
    \end{equation}
    uniformly in indices $i\in [P\land N]$ with $\gamma_i \in \mathbb{D}_{\mathrm{real}}$.
\end{proposition}
Borrowing a few deterministic estimates from Section~\ref{section:deterministic}, we are now ready to prove the ETH.
\begin{proof}[Proof of Theorem~\ref{thm:ETH}] Fix arbitrary indices $i,j\in [P\land N]$ with $\gamma_i,\gamma_j \in \mathbb{D}_{\mathrm{real}}$ and a small exponent $\epsilon>0$. Set $\eta = N^{-1+\epsilon}$, $\mathring{B}:= (B)^\circ_{\gamma_i+i\eta}$ and note that using spectral decomposition the resolvent chain~\eqref{eqn:ETH_resolvent_chain} can be expressed as
\begin{equation}
\label{eqn:ETH_proof_sum}
    \frac{1}{N}\sum_{\bm{\varphi},\bm{\varphi}'}|\langle \bm{\varphi},  \mathring{B}\bm{\varphi}'\rangle|^2\frac{\eta}{|\lambda -\gamma_{i}|^2+\eta^2}\frac{\eta}{|\lambda' -\gamma_{j}|^2+\eta^2},
\end{equation}    
where the sum above runs over all vectors $\bm{\varphi},\bm{\varphi}'$ from a normalized eigenbasis of $H$, with corresponding eigenvalues $\lambda,\lambda'$ respectively. By Proposition~\ref{prop:singular_value_rigidity}
\begin{equation}
    |\sigma_i-\gamma_i|,|\sigma_j-\gamma_j|\leq N^{-1+\epsilon}=\eta 
\end{equation}
with very high probability. Restricting to this event, and retaining only $(\bm{\varphi},\bm{\varphi}')= (\bm{\psi}_{i}^+,\bm{\psi}_{j}^+)$ term in~\ref{eqn:ETH_proof_sum}, we get 
\begin{align}
    \frac{|\langle \bm{\psi}_{i}^+,  \mathring{B}\bm{\psi}_{j}^+\rangle|^2}{4N\eta^2}&\leq \langle\Im G(\gamma_i+i\eta) \mathring{B} \Im G(\gamma_j+i\eta) \mathring{B}^*\rangle \\
    &\leq |\langle(\Im G(\gamma_i+i\eta) \mathring{B} \Im G(\gamma_j+i\eta)-\widehat{M}^{\mathring{B}}(\gamma_i+i\eta,\gamma_j+i\eta)) \mathring{B}^*\rangle| \\
    &+ |\langle \widehat{M}^{\mathring{B}}(\gamma_i+i\eta,\gamma_j+i\eta)\mathring{B}^*\rangle|.
\end{align}
We recall that $\widehat{M}^A$ denotes the deterministic approximation to chains
of the form $\Im G_1 A\Im G_2$, defined in~\eqref{eqn:deterministic_imaginary_approximation}.
By the two-resolvent regular local law~\eqref{eqn:two_resolvent_two_regular}, together with $\langle |\mathring{B}|^2\rangle^{1/2}\lesssim \langle |B|^2\rangle^{1/2}$ (Lemma~\ref{lem:regularization_is_bounded}), the difference above satisfies 
\begin{equation}
     |\langle(\Im G(\gamma_i+i\eta) \mathring{B} \Im G(\gamma_j+i\eta)-\widehat{M}^{\mathring{B}}(\gamma_i+i\eta,\gamma_j+i\eta)) \mathring{B}^*\rangle|  \prec \frac{\langle|B|^2\rangle}{\sqrt{N\eta}} = N^{-\epsilon/2}\langle|B|^2\rangle,
\end{equation}
while, using the estimate of Proposition~\ref{prop:two_approximation_bound} and Cauchy-Schwarz, the deterministic term can be bounded as 
\begin{equation}
    |\langle \widehat M^{\mathring{B}}(\gamma_i+i\eta,\gamma_j+i\eta)\mathring{B}^*\rangle| \lesssim \langle|B|^2\rangle.
\end{equation}
We thus have, with very high probability
\begin{equation}
\label{eqn:almost_ETH}
    |\langle \bm{\psi}_{i}^+,  \mathring{B}\bm{\psi}_{j}^+\rangle| \lesssim \sqrt{N\eta^2}\langle|B|^2\rangle^{1/2} = \frac{N^{\epsilon} \langle|B|^2\rangle^{1/2}}{\sqrt{N}}.
\end{equation}
Finally, considering the block form of the MDE~\eqref{eqn:MDE_block_decomposition} at $\gamma_i +i\eta$, we get
\begin{align}
    \langle\Im \Gamma(\gamma_i)\rangle &= \Im m(\gamma_i)+\left(\frac{P}{N}-1\right)\frac{\eta}{\gamma^2+\eta^2}, 
    \end{align}
together with
    \begin{align}
    \langle\Im M(\gamma_i+i\eta)B\rangle&=\langle\Im\Gamma(\gamma_i+i\eta)B_{11}\rangle
+\Im m(\gamma_i+i\eta)\langle B_{22}\rangle,
\end{align}
which, by the definition of regularization (Definition~\ref{def:regular_observables}) and Lipschitz property of $M$ (Lemma~\ref{lem:endpoint_parametrization}), allows us to rewrite~\eqref{eqn:almost_ETH} as
\begin{equation}
    \left|\langle \bm \psi_i^+,B\bm \psi_j^+\rangle-\delta_{ij}\frac{\langle\Im M(\gamma_i) B\rangle}{2\Im m(\gamma_i)}\right| + O\left(\frac{N^{\epsilon}\langle |B|^2\rangle^{1/2}}{N}\right)\lesssim \frac{N^{\eps}\langle |B|^2\rangle^{1/2}}{\sqrt{N}}.
\end{equation}
Since $\epsilon$ can be chosen arbitrarily small, the proof is done.
\end{proof}
\section{Analysis of Deterministic Approximations}
\label{section:deterministic}
In this section, we establish a number of properties of deterministic approximations defined in Section~\ref{subsec:generalized_resolvent}. We begin with an explicit formula for the two-resolvent approximation and prove a trivial bound on the size of $M$. We then analyze the evolution of spectral parameters and deterministic approximations along the characteristic flow and establish their properties on spectral domains introduced in Section~\ref{subsec:zigzag-domains}. We conclude with the analysis of properties of regular matrices and their deterministic approximations.
\subsection{Basic Properties}
\label{subsec:basic_properties}
Throughout this subsection, we consider an arbitrary $t-$admissible ensemble and suppress the time index in the covariance matrix and deterministic approximations. In particular, we just write $\Sigma$ for $\Sigma_t$, which should not be confused with the covariance of the original matrix ensemble.
\begin{proposition}[Explicit form of two-resolvent approximation]
\label{prop:two_resolvent_explicit}
Let $B\in\mathbb C^{(P+N)\times(P+N)}$ be deterministic and let $\Lambda_1,\Lambda_2\in\mathbb H^2\cup(\mathbb H^*)^2$. Set $M_i:=M(\Lambda_i) = \operatorname{diag}(\Gamma_i,m_i I_N)$ for $i=1,2$. Then the two-resolvent approximation $M_{12}^B$ is given in the block form by
    \begin{equation}
    \label{eqn:two_resolven_explicit_form}
        M_{12}^B  = \begin{pmatrix}
        \Gamma_1 B_{11}\Gamma_2 & m_2 \Gamma_1 B_{12} \\
        m_1 B_{21}\Gamma_2 & m_1m_2(B_{22}- \langle B_{22}\rangle I_N)
        \end{pmatrix}+ c_{12}^B \begin{pmatrix}
            \Gamma_1 \Sigma \Gamma_2 &  0 \\
            0 & I_N
        \end{pmatrix},
    \end{equation}
    where 
    \begin{equation}
        c_{12}^B : = \frac{m_1m_2(\langle B_{22}\rangle+\langle\Gamma_1  \Sigma \Gamma_2 B_{11}\rangle)}{1-m_1m_2\langle \Sigma \Gamma_1\Sigma \Gamma_2\rangle}.
    \end{equation}
\end{proposition}
\begin{proof}
    Recall that $M_{12}^B$ is given by~\eqref{eqn:two_deterministic_definition}. By uniqueness, this is equivalent to the equation
    \begin{equation}
        M_{12}^B - M_{1}\mathcal{S}_\Sigma[M_{12}^B]M_2 = M_1 BM_2.
    \end{equation}
    Write $K= M_{12}^B$, then the equation above shows that the off-diagonal blocks are simply 
    \begin{equation}
        K_{12} = m_2 \Gamma_1 B_{12}, \qquad K_{21} = m_1 B_{21} \Gamma_2, 
    \end{equation}
    while the diagonal blocks are given by the following system: 
    \begin{equation}
    \label{eqn:diagonal_blocks}
        \begin{cases}
            K_{11} = \Gamma_1 B_{11}\Gamma_2 + \langle K_{22}\rangle\Gamma_1\Sigma\Gamma_2, \\
            K_{22} = m_1m_2(B_{22}+\langle \Sigma K_{11}\rangle I_N).
        \end{cases}
    \end{equation}
    Multiplying the first equation above by $\Sigma$, taking the normalized trace, and substituting it into the second yields 
    \begin{equation}
        (1-m_1m_2 \langle \Sigma \Gamma_1\Sigma \Gamma_2\rangle )\langle K_{22}\rangle = m_1m_2(\langle B_{22}\rangle+\langle\Gamma_1  \Sigma \Gamma_2 B_{11}),
    \end{equation}
where we used the fact that $\Gamma_i$ commute with each other and $\Sigma$. We thus get that $\langle K_{22}\rangle = c_{12}^B$, which by~\eqref{eqn:diagonal_blocks} implies
\begin{equation}
    K_{11} =\Gamma_1B_{11}\Gamma_2 + c_{12}^B\Gamma_1\Sigma\Gamma_2,
\end{equation}
and consequently
\begin{equation}
    K_{22} = 
m_1m_2(B_{22}-\langle B_{22}\rangle I_N)
+c_{12}^B I_N.
\end{equation}
\end{proof}
The explicit formula above immediately gives the following trace equality.
\begin{corollary}
\label{cor:MDE_trace_symmetry}
    Let $B_1,B_2\in\mathbb C^{(P+N)\times(P+N)}$ be deterministic matrices and let $\Lambda_1,\Lambda_2\in\mathbb H^2\cup(\mathbb H^*)^2$, then
    \begin{equation}
    \langle M^{B_1}_{12} B_2\rangle = \langle M_{21}^{B_2}B_{1}\rangle
\end{equation}
\begin{proof}
Direct computation using Proposition~\ref{prop:two_resolvent_explicit}.
\end{proof}
\end{corollary}

The equality above is to be expected, as both terms are meant to approximate $\langle G_{1}B_1 G_2 B_2\rangle = \langle G_2 B_2 G_1 B_1\rangle.$ We next show that the trivial bound for the resolvent (Lemma~\ref{lem:trivial_bound}) extends to its deterministic approximation. 
\begin{lemma}[Trivial bound for $M$]
\label{lem:M_trivial_bound}
    Let $\Lambda=(z,w)\in\mathbb H^2\cup(\mathbb H^*)^2$ and recall that $\eta(\Lambda)=\min(|z|,|w|)$. Then $M\equiv M(\Lambda)$ satisfies 
    \begin{equation}
        \|M\| \leq \frac{1}{\eta}
    \end{equation}
\end{lemma}
\begin{proof}
    Recall that $M$ is given by the solution of the MDE
    \begin{equation}
        -M^{-1} = \Lambda + \mathcal{S}_{\Sigma}[M],\qquad  \operatorname{sgn}(\Im \Lambda)(\Im M)\ge 0.
    \end{equation}
    Without loss of generality assume $\operatorname{sgn}(\Im \Lambda)=1$. Taking the imaginary part of the MDE gives 
    \begin{equation}
        \Im M = M^* (\Lambda + \mathcal{S}_{\Sigma}[\Im M])M\geq \eta M^* M.
    \end{equation}
    Taking operator norms, we get
    \begin{equation}
        \|M\|^2 \leq \frac{\|\Im M\|}{\eta }  \leq \frac{\|M\|}{\eta},
    \end{equation}
    which gives the result.
\end{proof}
Later in this section, we obtain much more delicate results for both one- and two-resolvent approximations for spectral parameters in $\mathbb{D}_t$. The estimates above are used only in the proof of the one-resolvent global law to truncate higher powers of resolvent error.

\subsection{Characteristic Flow and Bulk Domains} 
We now restore the time indices and derive the evolution equations for $M_t$ and $M_{12,t}^B$ along the characteristic flow. 

Throughout this subsection, spectral parameters evolve along the characteristic flow, and we suppress their arguments in the deterministic approximations.
\begin{proposition}
\label{prop:MDE_evolution}
    Along the characteristic flow, we have 
    \begin{equation}
    \label{eqn:one-MDE_evolution}
        \dot M_t = \frac{1}{2} M_t,
    \end{equation}
    together with 
    \begin{equation}
    \label{eqn:two-MDE_evolution}
        \dot M_{12,t}^{B} =  M_{12,t}^{B} +  M_{12,t}^{\mathcal{S}_{I_P}[M_{12,t}^{B}]},
    \end{equation}
    for fixed $B\in \C^{(P+N)\times (P+N)}$.
\end{proposition}
\begin{proof}
    By~\eqref{eqn:self-energy_evolution} we know that 
    \begin{equation}
        \label{eqn:self-energy_evolution_derivative}
        \dot{\mathcal{S}}_{\Sigma_t} = -\mathcal{S}_{\Sigma_t}+\mathcal{S}_{I_P},
    \end{equation}
   therefore, by differentiating both sides of the MDE~\eqref{eqn:MDE_definition} with respect to $t$, we get 
    \begin{equation}
    M_t^{-1} \dot M_t M_{t}^{-1} = - \frac{1}{2}\Lambda_t - \mathcal{S}_{\Sigma_t}[M_t]+\mathcal{S}_{\Sigma_t}[\dot M_t].
    \end{equation}
    Note that $\dot{M}_t = \frac{1}{2}M_t$ solves the equation above, thus we have 
    \begin{equation}
        \left( \dot M_t -\frac{1}{2}M\right)-M_t\mathcal{S}_{\Sigma_t}\left[\dot M_t -\frac{1}{2}M\right] M_{t}= 0.
    \end{equation}
    This is the defining two-resolvent equation with zero observable and both spectral parameters equal to $\Lambda_t$. Uniqueness of the solution thus forces $\dot M_t-\frac12M_t=0$, proving~\eqref{eqn:one-MDE_evolution}.
    
    Similarly, the corresponding defining equation for $M_{12}^B$ is given by
    \begin{equation}
    \label{eqn:two-MDE_evolution_inproof}
        M_{12,t}^B - M_{1,t}\mathcal{S}_{\Sigma_t}[M_{12,t}^B]M_{2,t} = M_{1,t} BM_{2,t}.
    \end{equation}
    Differentiating and using \eqref{eqn:self-energy_evolution_derivative} together with \eqref{eqn:one-MDE_evolution}, gives us, after rearranging
    \begin{equation}
    \label{eqn:two-MDE_time_derivative}
        \dot M_{12,t}^B -M_{1,t}\mathcal{S}_{\Sigma_t}[\dot M_{12,t}^B]M_{2,t} = M_{1,t} \left(B+\mathcal{S}_{I_P}[M_{12,t}^B]\right)M_{2,t}.
    \end{equation}
   By definition, $M_{12,t}^{\mathcal{S}_{I_P}[M_{12,t}^{B}]}$ satisfies   
    \begin{equation}
    M_{12,t}^{\mathcal{S}_{I_P}[M_{12,t}^{B}]} - M_{1,t}\mathcal{S}_{\Sigma_t}\!\left[ M_{12,t}^{\mathcal{S}_{I_P}[M_{12,t}^{B}]}\right]M_{2,t} = M_{1,t}\mathcal{S}_{I_P}[M_{12,t}^B]M_{2,t}.
    \end{equation} 
    Adding~\eqref{eqn:two-MDE_evolution_inproof} to the equation above gives
    \begin{align}
\left(M_{12}^B+M_{12,t}^{\mathcal{S}_{I_P}[M_{12,t}^{B}]}\right)-M_{1,t}\mathcal{S}_{\Sigma_t}\left[M_{12}^B+M_{12,t}^{\mathcal{S}_{I_P}[M_{12,t}^{B}]}\right]M_{2,t} \\= M_{1,t} \left(B+\mathcal{S}_{I_P}[M_{12,t}^B]\right)M_{2,t},
    \end{align} 
    which shows that~\eqref{eqn:two-MDE_time_derivative} is solved by~\eqref{eqn:two-MDE_evolution}. Invoking uniqueness as in the one-resolvent case yields the claim.
\end{proof}
Note the particularly simple evolution of the one-resolvent approximation $M_t$, which gives the following exact formulas.
\begin{corollary}
\label{cor:spectral_evolution_formula}
    Along the flow, for $0\leq s\leq t \leq T$
    \begin{equation}
    \label{eqn:spectral_parameter_component_evolution}
        z_t = e^{-(t-s)/2}z_s - 2\sinh\left(\frac{t-s}{2}\right)m_s, \qquad w_t = e^{-(t-s)/2}w_s - 2\sinh\left(\frac{t-s}{2}\right)\langle \Gamma_s\rangle,
    \end{equation}
    together with $M_{t}=e^{(t-s)/2}M_s$.
\end{corollary}
\begin{proof}
    The claim $M_{t}=e^{(t-s)/2}M_s$ is immediate from $\dot M_t = \frac{1}{2}M_t$. By~\eqref{eqn:spectral_parameter_component_derivative}, this gives 
    \begin{equation}
        \dot z_t = -\frac{1}{2}z_s - e^{(t-s)/2}m_s, \qquad \dot w_t = -\frac{1}{2}w_t- e^{(t-s)/2}\langle \Gamma_s\rangle,
    \end{equation}
    whose unique solution is~\eqref{eqn:spectral_parameter_component_evolution}.
\end{proof}
Now, using these explicit formulas, we establish uniform bounds on the spectral parameters and the MDE solution throughout the bulk domains. 
\begin{proposition}[Bulk estimates] 
\label{prop:bulk}
For $T\geq 0$ sufficiently small (independently of $N$), the following estimates hold uniformly in $t\in[0,T]$ and in the indicated spectral parameters and deterministic matrices. 
\begin{enumerate}[label=\textnormal{(\roman*)}, ref=\roman*]
    \item \textbf{Spectral parameters. } 
    \label{prop:bulk:item:spectral}
    For $\Lambda\equiv (z,w)\in \mathbb{D}_t,$
    \begin{equation}
        |z|,|w|,\Re z, \Re w \sim 1,\qquad \eta^z\sim \eta^w,
    \end{equation} 
    together with $\eta(\Lambda)\gtrsim T-t$.
    \item \textbf{Time derivatives.} 
    \label{prop:bulk:item:time}
    Under the characteristic flow, spectral parameter $\Lambda_t=(z_t,w_t) \in \mathbb{D}_t$ satisfies
    \begin{equation}
        |\dot z_t|, |\dot w_t|,(-\dot \eta^z),(-\dot \eta^w)\sim 1.
    \end{equation}
    \item \textbf{One-resolvent approximation}.
    \label{prop:bulk:item:one-resolvent}
    For $\Lambda \in \mathbb{D}_t$ and $M\equiv M(\Lambda)$ 
    \begin{equation}
        |M|,|\Im M|\sim I_{P+N}.
    \end{equation}
    \item \textbf{Two-resolvent approximation.}
    \label{prop:bulk:item:two-resolvent}
    Let $\Lambda_1,\Lambda_2\in\mathbb D_t$ and set $\eta_{\mathrm{max}}:=\max(\eta_1,\eta_2)$. For every deterministic $B\in\mathbb C^{(P+N)\times(P+N)}$,
    \begin{equation}
    \|M_{12,t}^{B}\|
    \lesssim
    \frac{\|B\|}{\eta_{\max}}, \qquad \langle|M_{12,t}^{B}|^2\rangle^{1/2}
    \lesssim
    \frac{\langle|B|^2\rangle^{1/2}}{\eta_{\max}}. 
    \end{equation}
    If $\Im \Lambda_{1}$ and $\Im \Lambda_2$ have the same sign, both estimates hold with the denominator replaced by $1$.
\end{enumerate}
\end{proposition}
We prove the proposition above in a few steps; we first establish the bounds~\eqref{prop:bulk:item:spectral} and~\eqref{prop:bulk:item:one-resolvent} in case $\Lambda \in \mathbb{D}_{\mathrm{sc}}$. Then, by transporting them along the flow and applying to time derivatives, we prove~\eqref{prop:bulk:item:spectral}-\eqref{prop:bulk:item:one-resolvent}  for arbitrary parameters in $\mathbb{D}_t$. Finally, we use the bounds together with the explicit formula provided by Proposition~\ref{prop:two_resolvent_explicit} to establish~\eqref{prop:bulk:item:two-resolvent}.

\begin{lemma}
\label{lem:bulk_at_terminal_time}
    The bounds~\eqref{prop:bulk:item:spectral} and~\eqref{prop:bulk:item:one-resolvent} hold for $t=T$.
\end{lemma}
\begin{proof}
    Recall that $\mathbb{D}_T = \mathbb{D}_{\mathrm{sc}}$ is given by~\eqref{eqn:bulk_scalar}, so the bound~\eqref{prop:bulk:item:spectral} holds automatically. Part~\eqref{prop:bulk:item:one-resolvent} follows by applying the argument of~\cite[Lemma~A.6]{Knowles2017Anisotropic}.
\end{proof}
Having this, we can now `transport' the estimates back to an arbitrary time $t\in [0,T]$.
\begin{proof}[Proof of Proposition~\ref{prop:bulk}, parts~\eqref{prop:bulk:item:spectral}-\eqref{prop:bulk:item:one-resolvent}] Let $\Lambda_t\equiv(z_t,w_t)\in \mathbb{D}_t$ evolve under the characteristic flow for $t\in [0,T]$. By Corollary~\ref{cor:spectral_evolution_formula} 
\begin{equation}
    M_t(\Lambda_t) = e^{(t-T)/2}M_T(\Lambda_T), 
\end{equation}
where $\Lambda_T \in \mathbb{D}_T$. Since $T\lesssim 1$ and by the lemma above $M_T(\Lambda_T)$ satisfies the estimate~\eqref{prop:bulk:item:one-resolvent}, we conclude that so does $M_t(\Lambda_t)$ for all $t\in [0,T]$. Recall that by the same Corollary~\eqref{cor:spectral_evolution_formula}  
\begin{equation}
    z_t = e^{(T-t)/2}z_T + 2\operatorname{sinh}\left(\frac{T-t}{2}\right)m_T,\qquad w_t = e^{(T-t)/2}w_T + 2\operatorname{sinh}\left(\frac{T-t}{2}\right)\langle \Gamma_T\rangle.
\end{equation} 
The remaining estimates in~\eqref{prop:bulk:item:spectral} and~\eqref{prop:bulk:item:time} follow directly from these explicit formulas and Lemma~\ref{lem:bulk_at_terminal_time}, provided $T>0$ is sufficiently small.
\end{proof}
We now use the estimates above to prove part~\eqref{prop:bulk:item:two-resolvent}. To do so, we rely on the estimate on the denominator of $c_{12}^B$, which we write as a standalone lemma.
\begin{lemma}
\label{lem:denum_bound}
    Let $\Lambda_1,\Lambda_2\in \mathbb{D}_t$ and write $\eta_i = \eta(\Lambda_i)$, together with $M_t(\Lambda_i) = \operatorname{diag}(\Gamma_i,m_i I_{N})$. Then 
    \begin{equation}
    \label{eqn:denom_opposite_sides}
        |1-m_1m_2\langle \Sigma \Gamma_1\Sigma \Gamma_2\rangle|\gtrsim \eta_1+\eta_2.
    \end{equation}
    In case $\Im \Lambda_1$ and $\Im \Lambda_2$ have the same sign, the bound improves to
    \begin{equation}
    \label{eqn:denom_same_sides}
        |1-m_1m_2\langle \Sigma \Gamma_1\Sigma \Gamma_2\rangle|\gtrsim 1
    \end{equation}
    Both bounds are uniform in time and spectral domains.
\end{lemma}
\begin{proof}
   Taking imaginary part of the two-block MDE~\eqref{eqn:MDE_block_decomposition} and using that $\Gamma_1,\Gamma_2$ commute with $\Sigma$ gives 
    \begin{equation}
        |\Im \Gamma_i| = (\eta_i^z + |\Im m_i| \Sigma)|\Gamma_i|^2,\qquad  \frac{|\Im m_i|}{|m_i|^2} = (\eta_i^w + \langle \Sigma |\Im \Gamma_i|\rangle
    \end{equation}
    for $i=1,2$. Substituting the first equation into the second gives 
    \begin{equation}
        1-\langle |m_i\Sigma\Gamma_i|^2\rangle =  \frac{|m_i|^2}{|\Im m_i|}(\eta_i^w+ \eta_i^z \langle \Sigma|\Gamma_i|^2\rangle),
    \end{equation}
    where, by Proposition~\ref{prop:bulk}, the right hand side is $\sim \eta_i$. Using Cauchy-Schwarz and Jensen's inequality gives 
    \begin{align}
        |1-m_1m_2\langle \Sigma \Gamma_1\Sigma \Gamma_2\rangle| &\geq 1-\langle |m_1\Sigma\Gamma_1|^2\rangle^{1/2} \langle |m_2\Sigma\Gamma_2|^2\rangle^{1/2}  \\
        &\geq \frac{1}{2}\sum_{i=1}^2(1-\langle |m_i\Sigma\Gamma_i|^2\rangle^{1/2}) \sim \eta_1+\eta_2,
    \end{align}
establishing~\eqref{eqn:denom_opposite_sides}. 

Suppose now that $\Lambda_1$ and $\Lambda_2$ have the same sign. By conjugation, we may assume that the imaginary parts are positive. Consider the exact identity
\begin{align}
   \left\langle|m_1\Sigma\Gamma_1 - (m_2\Sigma \Gamma_2)^*|^2 \right\rangle &= \left\langle ((m_1\Sigma\Gamma_1)^* -m_2\Sigma \Gamma_2)(m_1\Sigma\Gamma_1^* -(m_1\Sigma \Gamma_2)^*)\right\rangle  \\
   & = \sum_{i=1}^2 \langle |m_i \Sigma \Gamma_i|^2\rangle - 2 \Re\left( m_1m_2\langle\Sigma\Gamma_1\Sigma\Gamma_2\rangle\right),
\end{align}
which implies
\begin{align}
   |1- m_1m_2\langle\Sigma\Gamma_1\Sigma\Gamma_2\rangle| &\geq \Re\left(1- m_1m_2\langle\Sigma\Gamma_1\Sigma\Gamma_2\rangle\right)\\ &= \frac{1}{2}\sum_{i=1}^2(1-\langle |m_i \Sigma \Gamma_i|^2\rangle)+\frac{1}{2}\left\langle|m_1\Sigma\Gamma_1 - (m_2\Sigma \Gamma_2)^*|^2 \right\rangle \\
    &\geq \frac{1}{2}\left\langle|m_1\Sigma\Gamma_1 - (m_2\Sigma \Gamma_2)^*|^2 \right\rangle
\end{align}
The block MDE~\eqref{eqn:MDE_block_decomposition} gives
\begin{align}
    \bar{m}_2\Sigma\Gamma_2^*-m_1\Sigma\Gamma_1
    &=
    \Sigma\Gamma_1
    \left[
        \bar{m}_2\Gamma_1^{-1}
        -m_1\left(\Gamma_2^*\right)^{-1}
    \right]\Gamma_2^*\\
    &=
    \Sigma\Gamma_1
    \left[
        -\bar{m}_2\left(z_1I_P+m_1\Sigma\right)
        +m_1\left(\bar{z}_2I_P+\bar{m}_2\Sigma\right)
    \right]\Gamma_2^*\\
    &=
    \left(m_1\bar{z}_2-\bar{m}_2z_1\right)
    \Sigma\Gamma_1\Gamma_2^*,
\end{align}
showing
\begin{align}
    |1- m_1m_2\langle\Sigma\Gamma_1\Sigma\Gamma_2\rangle| &\gtrsim |m_1\bar{z}_2-\bar{m}_2z_1|^2.
\end{align}
Finally, using Proposition~\ref{prop:bulk}, we can bound
\begin{align}
    |m_1\bar{z}_2-\bar{m}_2z_1|&\geq  \Im (m_1\bar{z}_2-\bar{m}_2z_1) \\
    &= \Im m_1\Re z_2 + \Im m_2\Re z_1 - \eta_2^z\Re m_1 - \eta_1^z\Re m_2 \\
    & \geq c-  C(\eta_1+\eta_2),
\end{align}
where $c,C>0$ are constants. In case $\eta_1+\eta_2$ is sufficiently small, it establishes~\eqref{eqn:denom_same_sides}. In the other case, the bound follows directly from~\eqref{eqn:denom_opposite_sides}.
\end{proof}
The proof of the two-resolvent approximation bound is now almost immediate. 
\begin{proof}[Proof of Proposition~\ref{prop:bulk}, part~\eqref{prop:bulk:item:two-resolvent}] Recall that by Proposition~\ref{prop:two_resolvent_explicit} 
\begin{equation}
\label{eqn:MDE_explicit_bulk_proof}
        M_{12}^B  = \begin{pmatrix}
        \Gamma_1 B_{11}\Gamma_2 & m_2 \Gamma_1 B_{12} \\
        m_1 B_{21}\Gamma_2 & m_1m_2(B_{22}- \langle B_{22}\rangle I_N)
        \end{pmatrix}+ c_{12}^B \begin{pmatrix}
            \Gamma_1 \Sigma \Gamma_2 &  0 \\
            0 & I_N
        \end{pmatrix},
    \end{equation}
    where 
    \begin{equation}
        c_{12}^B : = \frac{m_1m_2(\langle B_{22}\rangle+\langle\Gamma_1  \Sigma \Gamma_2 B_{11}\rangle)}{1-m_1m_2\langle \Sigma \Gamma_1\Sigma \Gamma_2\rangle}.
    \end{equation}
    By Proposition~\eqref{prop:bulk}, part~\eqref{prop:bulk:item:one-resolvent} we know $|M_i|\sim I_{P+N}$, it is clear that the first term on the right hand side of~\eqref{eqn:MDE_explicit_bulk_proof} satisfies the bounds of part~\eqref{prop:bulk:item:two-resolvent}. Additionally, the same part and the lemma above 
    \begin{equation}
        |c_{12}^B| \lesssim \frac{\langle |B|^2\rangle^{1/2}}{\eta_{\max}\lor \mathbf{1}_{\{\operatorname{sgn}(\Im \Lambda_1) = \operatorname{sgn}(\Im \Lambda_2)\}}},
    \end{equation}
    which, together with 
    \begin{equation}
        \left\|\begin{pmatrix}
            \Gamma_1 \Sigma \Gamma_2 &  0 \\
            0 & I_N
        \end{pmatrix}\right\| \lesssim 1
    \end{equation}
    finishes the proof.
\end{proof}
We finish this section by observing that for each time $t\in [0,T]$ the spectral domain $D_t$ conveniently admits a scalar parametrization by the terminal spectral parameter. Explicitly, define 
\begin{equation}
\label{eqn:endpoint_parametrization}
    \phi_t: \mathbb{D}_{\mathrm{sc}}\to \mathbb{D}_t,\qquad \phi_t: \zeta\mapsto (\Theta_{t,T})^{-1}(\zeta,\zeta),
\end{equation}
and note that it admits the following estimate.
\begin{lemma}[Endpoint parametrization]
\label{lem:endpoint_parametrization}
    For $T\geq 0$ sufficiently small (independently of $N$), the parametrization $\phi_t=(\phi_t^z,\phi_t^w)$ satisfies 
    \begin{equation}
    \label{eqn:endpoint_param_bound}
        |\partial_{\zeta}\phi_t^z-1|,|\partial_{\zeta}\phi_t^w-1|\leq 1/100,
    \end{equation}
    together with 
    \begin{equation}
        \left\|\partial_\zeta M_t (\phi_t(\zeta))\right\|\lesssim 1
    \end{equation}
    uniformly in $t\in [0,T]$ and $\zeta \in \mathbb{D}_{\mathrm{sc}}$.
\end{lemma}
\begin{proof}
Differentiating the MDE at terminal time $T$ for $M_T\equiv M_T(\zeta,\zeta)= \operatorname{diag}(\Gamma_T,m_T I_N)$ gives
\begin{equation}
   \partial_\zeta M_T -M_T\mathcal{S}[\partial_\zeta M_T] M_T= M^2_T, 
\end{equation}
showing that $\partial_{\zeta} M_T=M^I(\zeta I_{P+N},\zeta I_{P+N})$ as the unique solution to the two-resolvent MDE equation. By the same sign case of Proposition~\ref{prop:bulk} part~\eqref{prop:bulk:item:two-resolvent}, we have $\|\partial_{\zeta} M_T\|\lesssim 1$. Now, by Corollary~\ref{cor:spectral_evolution_formula}, 
\begin{equation}
    M_t(\phi_t(\zeta)) = e^{(t-T)/2} M_T(\zeta,\zeta),
\end{equation}
which trivially implies
\begin{equation}
    \|\partial_\zeta M_t(\phi_t(\zeta))\| = e^{(t-T)/2}\|\partial_\zeta M_T(\zeta,\zeta)\| \lesssim 1.
\end{equation}
To see~\eqref{eqn:endpoint_param_bound}, recall that by the same corollary 
\begin{equation}
    \phi_t^z(\zeta) = e^{(T-t)/2}\zeta + 2\operatorname{sinh}\left(\frac{T-t}{2}\right)m_T,\qquad \phi_t^w(\zeta) = e^{(T-t)/2}\zeta + 2\operatorname{sinh}\left(\frac{T-t}{2}\right)\langle \Gamma_T\rangle,
\end{equation}
hence
\begin{equation}
    \partial_\zeta^z \phi_t(\zeta) =e^{(T-t)/2} + O(T-t) \partial_\zeta m_T, \qquad \partial_\zeta \phi_t^w(\zeta) =e^{(T-t)/2} + O(T-t) \langle \partial_\zeta \Gamma_T\rangle.
\end{equation}
By the bound above $|\partial_\zeta m_T|, |\langle \partial_\zeta \Gamma_T\rangle|\lesssim 1$, so choosing $T$ short enough establishes~\eqref{eqn:endpoint_param_bound}.
\end{proof}
\subsection{Regular Observables}
We first show that regularity is preserved along the characteristic flow (we remark that regularity at time $t$ is defined with respect to the MDE solution with covariance $\Sigma_t$).
\begin{lemma} 
\label{lem:regularity_time_independence}
Let $\Lambda_t\in\mathbb D_t$ evolve under the characteristic flow. Then, for every deterministic $A\in\mathbb C^{(P+N)\times(P+N)}$,
\[
(A)^\circ_{\Lambda_t}=(A)^\circ_{\Lambda_r},
\qquad r,t\in[0,T].
\]
In particular, regularity at one time implies regularity at every time.
\end{lemma}
\begin{proof}
    By Proposition~\eqref{prop:MDE_evolution}, we know that for arbitrary $t\in [0,T]$
    \begin{equation}
        M_t = e^{(t-r)/2}M_r,
    \end{equation}
    therefore 
    \begin{equation}
        \frac{\langle \Im \Gamma_t(\Lambda_t) A_{11}\rangle}{\langle \Im \Gamma_t(\Lambda_t)\rangle} = \frac{\langle \Im \Gamma_r(\Lambda_r) A_{11}\rangle}{\langle \Im \Gamma_r(\Lambda_r)\rangle},
    \end{equation}
    showing that the regularizations at times $r$ and $t$ coincide.
\end{proof}
We next show that the regularization operation is bounded in both the normalized Hilbert–Schmidt and operator senses.
\begin{lemma}
\label{lem:regularization_is_bounded}
    For $\Lambda \in \mathbb{D}_t$ and deterministic $A\in \C^{(P+N)\times (P+N)}$
    \begin{equation}
        \|(A)_{\Lambda}^\circ\|\lesssim \|A\|, \qquad \langle|(A)_{\Lambda}^\circ|^2\rangle^{1/2}\lesssim \langle |A|^2\rangle^{1/2}
    \end{equation}
    uniformly in $t$ and $\Lambda$.
\end{lemma}
\begin{proof}
    Recall that 
    \begin{equation}
        (A)_{\Lambda}^\circ :=A-\frac{\langle \Im \Gamma(\Lambda) A_{11}\rangle}{\langle \Im \Gamma(\Lambda)\rangle}I_P - \langle A_{22}\rangle I_N,
    \end{equation}
    By the bulk estimates~\ref{prop:bulk} and Cauchy–Schwarz,
    \begin{equation}
    \left|
    \frac{\langle\Im\Gamma A_{11}\rangle}
    {\langle\Im\Gamma\rangle}
    \right|
    +|\langle A_{22}\rangle|
    \lesssim \langle|A|^2\rangle^{1/2},
    \end{equation}
    so the result follows immediately from the triangle inequality.
\end{proof}
Finally, we improve the norm bounds for the two-resolvent approximation given by Proposition 3.6(iv) when the matrix is regular. We remove the unbounded factor $\eta_{\max}^{-1}$ when $\Im\Lambda_1$ and $\Im\Lambda_2$ have different signs, giving us uniform control throughout the entire bulk. 
\begin{proposition}
\label{prop:two_approximation_bound}
    Let $t\in[0,T]$ and $\Lambda_1,\Lambda_2\in\mathbb D_t$. If a deterministic matrix $A\in\mathbb C^{(P+N)\times(P+N)}$ is $\Lambda_1$- or $\Lambda_2$-regular, then
    \begin{equation}
    \|M_{12,t}^{A}\|\lesssim\|A\|,
    \qquad
    \left\langle|M_{12,t}^{A}|^2\right\rangle^{1/2}
    \lesssim
    \langle|A|^2\rangle^{1/2},
    \end{equation}
    uniformly in $t$, $\Lambda_1$, $\Lambda_2$ and regular $A$.
\end{proposition}
\begin{proof}
    Note that by Propositions~\ref{prop:two_resolvent_explicit} and~\ref{prop:bulk}, it suffices to show that 
    \begin{equation}
        c_{12}^A = \frac{m_1m_2(\langle A_{22}\rangle+\langle\Gamma_1  \Sigma \Gamma_2 A_{11}\rangle)}{1-m_1m_2\langle \Sigma \Gamma_1\Sigma \Gamma_2\rangle}
    \end{equation}
    stays $O(\langle|A|^2\rangle^{1/2})$. By definition, we know that $\langle A_{22}\rangle =0$, so it is equivalent to showing 
    \begin{equation}
        |\langle\Gamma_1  \Sigma \Gamma_2 A_{11}\rangle| \lesssim |1-m_1m_2\langle \Sigma \Gamma_1\Sigma \Gamma_2\rangle|\langle|A|^2\rangle^{1/2}
    \end{equation}
    Note that if $\Im \Lambda_1$ and $\Im \Lambda_2$ have the same sign, Proposition~\ref{prop:bulk} and Cauchy-Schwarz make the inequality automatic, so assume they have different signs. Interchanging indices and conjugating if necessary, assume $A$ is $\Lambda_1$ regular and $\operatorname{sgn}(\Im \Lambda_1)=1$. Taking imaginary part of the block MDE~\eqref{eqn:MDE_block_decomposition} gives 
    \begin{equation}
        \Sigma \Gamma_1 \Gamma_1^* = \frac{\Im \Gamma_1}{\Im m_1} - \frac{\eta_1^z}{\Im m_1}\Gamma_1 \Gamma_1^*,
    \end{equation}
    which allows us to express
    \begin{align}
        \Sigma\Gamma_1\Gamma_2 =& \Sigma\Gamma_1\Gamma_1^* + \Sigma\Gamma_1(\Gamma_2-\Gamma_1^*) \\
        =& \frac{\Im \Gamma_1}{\Im m_1 } - \frac{\eta_1^z}{\Im m_1}\Gamma_1\Gamma_1^* + \Sigma\Gamma_1(\Gamma_2-\Gamma_1^*).
    \end{align}
    Since $A$ is $\Lambda_1$-regular, we know $\langle \Im \Gamma_1 A_{11}\rangle = 0$, thus we have  
    \begin{equation}
        |\langle\Gamma_1  \Sigma \Gamma_2 A_{11}\rangle| \lesssim (\eta_1 + \|\Gamma_2-\Gamma_1^*\| )\langle|A|^2\rangle^{1/2}
    \end{equation}
    The block MDE~\eqref{eqn:MDE_block_decomposition} implies
\begin{equation}
\begin{aligned}
    &(1-m_1m_2
    \langle\Sigma\Gamma_1\Sigma\Gamma_2\rangle)
    (z_2m_1-z_1m_2)=m_1m_2(z_1w_1-z_2w_2).
\end{aligned}
\end{equation}
Indeed, this follows by tracing
$z_1\Gamma_1-z_2\Gamma_2
=(z_2m_1-z_1m_2)\Sigma\Gamma_1\Gamma_2$
against $\Sigma$ and using the second block equation. By Corollary~\ref{cor:spectral_evolution_formula}, we have
$|z_i-w_i|\lesssim T-t$. Since $\Re z_i\sim1$ by
Proposition~\ref{prop:bulk},
the identity above gives
\begin{align}
    \|\Lambda_1-\Lambda_2\|
    &\lesssim |z_1^2-z_2^2|+(T-t)\\
    &\lesssim |z_1w_1-z_2w_2|+(T-t)\\
    &\lesssim
    \left|1-m_1m_2
    \langle\Sigma\Gamma_1\Sigma\Gamma_2\rangle\right|,
\end{align}
where in the last step we used~\eqref{eqn:denom_opposite_sides}.

Now, subtracting the MDEs~\eqref{eqn:MDE_definition} shows
that $M_2-M_1^*$ solves the two-resolvent equation with spectral
arguments $\Lambda_1^*,\Lambda_2$ and observable
$\Lambda_2-\Lambda_1^*$. Since these spectral arguments have
the same sign, Proposition~\ref{prop:bulk},
part~\eqref{prop:bulk:item:two-resolvent}, implies
\begin{align}
    \|\Gamma_2-\Gamma_1^*\|
    &\leq\|M_2-M_1^*\|
    \lesssim\|\Lambda_2-\Lambda_1^*\|\\
    &\leq\|\Lambda_2-\Lambda_1\|\\
    &\lesssim
    \left|1-m_1m_2
    \langle\Sigma\Gamma_1\Sigma\Gamma_2\rangle\right|.
\end{align}
Combining this with the preceding estimate
and~\eqref{eqn:denom_opposite_sides} finishes the proof.
\end{proof}
We remark that the proof above is inspired by the one in~\cite{Lin2026Eigenvector}. 
\section{Global Laws}
In this section, we state and prove global laws - concentration estimates for resolvents with spectral parameters having macroscopic imaginary parts, which serve as an a priori input to the zig-zag bootstrap proof of the local laws. We first introduce the cumulant expansion and the underline representation. We then use them to prove the one- and two-resolvent global laws.

Throughout this section, we fix a time $t\in[0,T]$ and an arbitrary $t$-admissible ensemble $\tilde Y$ as in Definition 2.5. We consider the resolvent $G$ of its linearization and the corresponding deterministic approximations $M,M_{12}^B$, defined using $\Sigma_t$. We drop the time subscript $t$, except in $\Sigma_t$, to distinguish the covariance of $\tilde Y$ from the covariance $\Sigma$ of the original ensemble $Y$. Additionally, we fix a (small) $N$-independent constant $0<c<1/1000$, and restrict attention to spectral parameters $\Lambda \in \mathbb{D}_t$ with $\eta(\Lambda)\geq c$. All implicit constants in this section may depend on $c$.
\begin{proposition}[Global laws]
\label{prop:global}
    The following estimates hold uniformly for spectral parameters $\Lambda\equiv (z,w)\in \mathbb{D}_t$ satisfying $|\eta(\Lambda)|\geq c$.
    \begin{enumerate}[label=\textnormal{(\roman*)}, ref=\roman*]
    \item \textbf{One-resolvent global law.} For a spectral parameter $\Lambda$ and a deterministic matrix $B\in \C^{(P+N)\times (P+N)}$
    \label{prop:global:one-resolvent}
    \begin{equation}
        |\langle (G(\Lambda) - M(\Lambda))B\rangle|\prec \frac{ \langle |B|^2\rangle^{1/2}}{N}.
    \end{equation}
    \item \textbf{Two-resolvent global law.} 
    \label{prop:global:two-resolvent}
    For spectral parameters $\Lambda_1,\Lambda_2$ and deterministic matrices $B_1,B_2\in \C^{(P+N)\times (P+N)}$, writing $G_i\equiv G(\Lambda_i)$
    \begin{equation}
        |\langle(G_1B_1G_2- M_{12}^{B_1})B_2 \rangle|\prec \frac{ \|B_1\|\langle |B_2|^2\rangle^{1/2}}{N}.
    \end{equation}
\end{enumerate}
\end{proposition}
We remark that the mixed operator/Hilbert-Schmidt estimate above is analogous to the one given in~\cite{Erds2024Eigenstate}. Notice also that since $\eta\sim 1$, there is no distinction between regular and non-regular matrices in the statement above. 
\subsection{Cumulant Expansion and Underline Representation} 
By Assumption~\ref{ass:two} the target covariance $\Sigma$ is invertible, so we can express the $t$-admissible ensemble $\tilde{Y}$ as $\tilde{Y} = \Sigma^{1/2}Z$, where
\begin{equation}
    Z = \Sigma^{-1/2}\tilde{Y} = \{\chi_{i\mu }\}_{i\in [P], \mu \in [N]}.
\end{equation}
Definition~\ref{def:t-admissible_ensemble} implies that $Z$ is a sum of a matrix with independent entries satisfying Assumption~\ref{ass:three} and an independent correlated Gaussian matrix. Its entries satisfy 
\begin{equation}
    \E \chi_{i\mu} = 0, \qquad \E \chi_{i\mu}\chi_{j\nu} = 0, \qquad \E \chi_{i\mu}\bar \chi_{j\nu} = \frac{\delta_{\mu \nu }}{N}(\Sigma^{-1/2} \Sigma_t \Sigma^{-1/2})_{ij}.
\end{equation}
Moreover, all cross-cumulants between the entries of order at least three vanish, unless all entry indices coincide. 

If $H$ is a linearization of $\tilde{Y}$, we can view any function of $H$ as a function of $Z$. For $(i,\mu) \in [P]\times [N]$ we thus define differential operators
\begin{equation}
    \partial_{i
    \mu}:  = \frac{1}{2}\left(\frac{\partial }{\partial(\Re \chi_{i\mu })} - i \frac{\partial }{\partial(\Im \chi_{i\mu })}\right),\qquad \bar\partial_{i
    \mu}:  = \frac{1}{2}\left(\frac{\partial }{\partial(\Re \chi_{i\mu })} + i \frac{\partial }{\partial(\Im \chi_{i\mu })}\right),
\end{equation}
which correspond to $\frac{\partial}{\partial \chi _{i\mu}}$ and $\frac{\partial}{\partial \bar{\chi}_{i\mu}}$ and act on functions of $H$. For our applications, we are primarily interested in the action of $\partial_{i\mu}$ and $\bar\partial_{i\mu}$ on products of resolvents. We thus define 
\begin{equation}
    \Delta_{i\mu} : = \begin{pmatrix}
        0 & \Sigma^{1/2}e_{i}e_\mu^* \\
        0 & 0
    \end{pmatrix},
\end{equation}
where the canonical basis vectors have appropriate dimensions, and note that at a fixed spectral parameter 
\begin{equation}
\label{eqn:resolvent_differentiation}
    \partial_{i\mu} G = -G\Delta_{i\mu } G, \qquad \bar{\partial}_{i\mu} G = -G\Delta_{i\mu}^* G,
\end{equation}
together with 
\begin{equation}
    \partial_{i\mu} G^* = -G^* \Delta_{i\mu}^* G^*,\qquad \bar\partial_{i\mu} G^* = -G^* \Delta_{i\mu} G^*.
\end{equation}
For complex random variables $X_1,\dots, X_n$, we denote their normalized cumulant by
\begin{equation}
    \kappa(X_1,\dots ,X_n) = N^{n/2} \frac{\partial^n\log\E[\exp \sum_{i=1}^n \xi_i X_i]}{\partial\xi_1\partial\xi_2\dots \partial\xi_n} \Big|_{\xi=0},
\end{equation}
and write 
\begin{equation}
    \kappa^{p,q}(X):= \kappa(\underbrace{X,\dots,X}_{p}, \underbrace{\bar X,\dots,\bar X}_{q}).
\end{equation}
Note that Assumption~\ref{ass:three} guarantees that $|\kappa^{p,q}(X)|$ are uniformly bounded by some constant $\tilde{C}_{p+q}$ that depends on $C_p$.
We then obtain the following result, a special case of a general multivariate cumulant expansion in~\cite{Erds2025Cusp} for matrices in which cross-cumulants of order higher than two vanish. 
\begin{lemma}[Cumulant Expansion]
\label{lem:cumulant_expansion}
    For any function $f\in C^{L+1}(\C^{(P+N)\times (P+N)})$ with bounded derivatives and $\alpha \in [P]\times [N]$ 
    \begin{align}
        \E[\chi_\alpha f(H)] &= \sum_{\beta \in [P]\times [N]} \frac{\kappa (\chi_\alpha,\bar \chi_\beta)}{\sqrt{N}} \E[\bar\partial_{\beta} f(H)]\\
        &+\sum_{k=2}^{L}\sum_{p+q =k} \frac{\kappa^{p+1,q}(\chi_{\alpha})}{N^{(k+1)/2}p!q!}\E[\partial_{\alpha}^{p}\bar{\partial}_{\alpha}^q f(H)] + \Omega_{L+1},
    \end{align}
    where the remainder $\Omega_{L+1}\equiv \Omega_{L+1}(f,i\mu)$ satisfies the bound 
    \begin{equation}
        |\Omega_{L+1}| \lesssim \frac{C(L+1)}{N^{(L+1)/2}}\sum_{p+q = L+1} \sup_{\lambda \in [0,1]}\big(\E|(\partial_\alpha^p \bar{\partial}_\alpha^qf)(\lambda X|_{\{\alpha\}} + X|_{[N]\times [M]\setminus\{\alpha\}})|^2\big)^{1/2},
    \end{equation}
    where the notation $H|_{\mathcal{N}}$ for $\mathcal{N} \subseteq [N]\times [M]$ denotes the matrix that equals $H$ at all entries in $\mathcal{N}$ and zero otherwise. The same expansion applies, mutatis mutandis, to $\E \bar{\chi}_{\alpha} f(X)$.
\end{lemma}
In practice, we will set $L$ sufficiently high, so the remainder term can be ignored. For an overview of cumulant expansions in a more general setting, see Proposition 3.2 in~\cite{ERDŐS_KRÜGER_SCHRÖDER_2019}. 

We next define an \emph{underline} operation, which subtracts the corresponding second cumulant contribution.  For continuously differentiable $f:\C^{(P+N)\times (P+N)}$ we define 
\begin{equation}
    \underline{Hf(H)}: = Hf(H) - \tilde{\E}\tilde{H}(\partial_{\tilde{H}}f)(H),
\end{equation}
where $\tilde H$ is an independent copy of $H$,
$\partial_{\tilde H}$ denotes the directional derivative in the direction
$\tilde H$, and $\tilde{\E}$ denotes expectation with respect to $\tilde H$. In terms of the differential operators defined above, the underline can be expressed as
\begin{equation}
\label{eqn:underline_in_coordinates}
    \underline{Hf(H)} = Hf(H) - \frac{1}{N}\sum_{\alpha,\beta\in[P]\times [N]}\big(\kappa(\chi_{\alpha},\bar{\chi}_{\beta})\Delta_{\alpha}\bar\partial_{\beta}f(H)+ \kappa(\bar\chi_{\alpha},{\chi}_{\beta})\Delta_{\alpha}^*\partial_{\beta}f(H)\big)
\end{equation}
For $f(H)=G$, the resolvent differentiation rule gives
\begin{equation}
\label{eqn:underline_single_G_action}
    \underline{HG} = HG + \tilde{\E}[\tilde{H}G\tilde{H} G] = HG +\mathcal{S}_{\Sigma_t}[G]G.
\end{equation}
Similarly, for any deterministic matrix $B$, the product rule gives 
\begin{equation}
    \label{eqn:underline_double_G_action}\underline{HG_1BG_2} = HG_1BG_2 + \mathcal{S}_{\Sigma_t}[G_1]G_1BG_2 + \mathcal{S}_{\Sigma_t}[G_1BG_2]G_2.
\end{equation}
The observations above lead to the following lemma that expresses the errors in the one- and two-resolvent approximations in terms of underlined resolvent chains. Recall that the one- and two-body stability operators are given by 
\begin{equation}
    \mathcal{B}[R] = R- M\mathcal{S}_{\Sigma_t}[R]M,\qquad \mathcal{B}_{12}[R] = R- M_1\mathcal{S}_{\Sigma_t}[R]M_2
\end{equation}
\begin{lemma}
\label{lem:underline_identities}
For arbitrary spectral parameters in $\mathbb{H}^2\cup (\mathbb{H}^*)^2$, the following identities hold in terms of underline. 
\begin{enumerate}[label=\textnormal{(\roman*)}, ref=\roman*]
    \item \textbf{One-resolvent identity.} 
\label{lem:ident:one-resolvent}
    For deterministic $B\in \C^{(P+N)\times (P+N)}$, writing 
\begin{equation}
    B' := M^{-1}\mathcal{B}^{-1}[MBM],
\end{equation}
we have\footnote{We thank Oleksii Kolupaiev for suggesting the following identity.} 
\begin{equation}
\label{eqn:underline_one_hard}
    \langle(G-M)B\rangle = -\langle\underline{HG}B'\rangle +\langle \mathcal S_{\Sigma_t}[G-M](G-M)B'\rangle.
\end{equation}
    \item \textbf{Two-resolvent identity.} For deterministic matrices $B_1,B_2 \in \C^{(P+N)\times (P+N)}$ and spectral parameters $\Lambda_1,\Lambda_2$ set
    \begin{equation}
       B_2' := M^{-1}_2\mathcal{B}^{-1}_{21}[M_2B_2M_1].
    \end{equation}
    Then we have 
    \begin{align}
    \label{eqn:underline_two}
        \langle (G_1B_1G_2 - M_{12}^{B_1})B_2\rangle &= - \langle\underline{HG_1B_1G_2}B_2'\rangle + \langle(G_2-M_2)B_2'B_1\rangle \\
        &+\langle \mathcal{S}_{\Sigma_t}[G_1-M_1]G_1B_1G_2B_2'\rangle + \langle \mathcal{S}_{\Sigma_t}[(G_2-M_2)B_2']G_1B_1G_2\rangle.
        \end{align}
\end{enumerate}
\end{lemma}
\begin{proof}
Combining the resolvent identity $HG = I + \Lambda G$ together with the MDE~\eqref{eqn:MDE_definition} and~\eqref{eqn:underline_single_G_action} gives 
\begin{equation}
 \label{eqn:underline_one_simple}
\langle(G-M)B\rangle = -\langle BM\,\underline{HG}\rangle +\langle M\mathcal S_{\Sigma_t}[G-M]GB\rangle.
\end{equation}
By the definition of $B'$
\begin{equation}
    B'M^{-1}-\mathcal{S}_{\Sigma_t}[MB'] = B,
\end{equation}
hence using~\eqref{eqn:underline_one_simple} with $B'M^{-1}$ in place of $B$ gives
\begin{equation}
    \langle(G-M)B\rangle +\langle(G-M)\mathcal{S}_{\Sigma_t}[MB']\rangle= -\langle \underline{HG}B'\rangle +\langle \mathcal S_{\Sigma_t}[G-M]GB'\rangle,
\end{equation}
which after using the trace-symmetry of $\mathcal{S}_{\Sigma_t}$~\eqref{eqn:trace_symmetry}, implies ~\eqref{eqn:underline_one_hard}. The two-resolvent identity follows analogously from~\eqref{eqn:underline_double_G_action}, the definition of $M_{12}^{B_1}$ and the relation 
\begin{equation}
     B'_2M^{-1}_1-\mathcal{S}_{\Sigma_t}[M_2B'_2] = B_2.
\end{equation}
\end{proof}
We remark that the two-resolvent part of the lemma above is a direct analogy of the identity A.52 in~\cite{Erds2024Eigenstate}. Before we proceed to prove the global laws, we remark that in the setting above 
\begin{equation}
    \langle|B'_2|^2\rangle \lesssim \langle|B_2|^2\rangle, \qquad \langle|B'|^2\rangle \lesssim \langle|B|^2\rangle.
\end{equation}
The first bound follows from the fact that 
\begin{equation}
    B' = M^{-1}M^B(\Lambda,\Lambda),
\end{equation}
and the bulk estimates of Proposition~\ref{prop:bulk}. The bound for $B_{2}'$ is proved similarly.

\subsection{One-resolvent law. Proof of Proposition~\ref{prop:global} part~\eqref{prop:global:one-resolvent}.} 
The core idea is to estimate high even moments of the one-resolvent error $|\langle(G-M)B\rangle|$ using the one-resolvent underline identity and the cumulant expansion. Recall that by the Lemma~\ref{lem:underline_identities} above we have
\begin{equation}
    \langle(G-M)B\rangle = -\langle\underline{HG}B'\rangle +\langle \mathcal S_{\Sigma_t}[G-M](G-M)B'\rangle,
\end{equation}
so for fixed integer $p\geq 1$ we can express
\begin{equation}
\label{eqn:underline_hard_moment}
    |\langle(G-M)B\rangle|^{2p}=(-\langle\underline{HG}B'\rangle +\langle \mathcal S_{\Sigma_t}[G-M](G-M)B'\rangle)g_{B,p}(H).
\end{equation}
where 
\begin{equation}
    g_{B,P}(H): = \langle(G-M)B\rangle^{p-1} \overline{\langle(G-M)B\rangle}^{p}.
\end{equation}
We first estimate the expectation of the first term on the right-hand side in~\eqref{eqn:underline_hard_moment}.
\begin{lemma}
\label{lem:cumulant_one_resolvent}
    In the setting above, for every fixed integer $p\geq 1$
    \begin{equation}
        |\E[\langle\underline{HG}B'\rangle g_{B,p}(H)]|\lesssim_p \sum_{q=1}^{2p}\left(\frac{\langle|B|^2\rangle^{1/2}}{N}\right)^{q}\E|\langle(G-M)B\rangle|^{2p-q}
    \end{equation}
\end{lemma}
\begin{proof}
     For $(i,\mu) \in [P]\times [N]$ write
    \begin{equation}
        F_{i\mu}: = \langle  \Delta_{i\mu} G B'\rangle, \qquad \bar F_{\mu i} = \langle  \Delta_{i\mu}^* GB'\rangle ,
    \end{equation}
    and note that 
    \begin{equation}
        \langle HGB'\rangle = \sum_{i,\mu} \chi_{i\mu} F_{i\mu} + \bar{\chi}_{i\mu} \bar F_{\mu i}.
    \end{equation}
    Applying cumulant expansion~\eqref{lem:cumulant_expansion} and~\eqref{eqn:underline_in_coordinates} together with the Leibniz rule gives 
    \begin{align}
        \E[\langle \underline{HG}B'\rangle g_{B,p}(H)] &= \frac{1}{N}\sum_{\alpha,\beta\in [P]\times[N]}\big(\kappa(\chi_\alpha,\bar{\chi}_\beta)\E[F_{\alpha}\bar\partial_{\beta}g_{B,p}(H)]+\kappa(\bar \chi_\alpha,\chi_\beta)\E[\bar F_{\alpha}\partial_{\beta}g_{B,p}(H)]\big) \\
        &\label{eqn:higher_order_cumulants}+\sum_{k=2}^{L}\sum_{a+b=k}\Bigg(\frac{1}{N^{(k+1)/2}a!b!}\sum_{(i,\mu) \in [P]\times [N]}\big(\kappa^{a+1,b}(\chi_{i\mu})\E[\partial_{i\mu}^{a}\bar{\partial}_{i\mu}^b(F_{i\mu}g_{B,p}(H))] \\&+\kappa^{a,b+1}(\chi_{i\mu})\E[\partial_{i\mu}^{a}\bar{\partial}_{i\mu}^b(\bar F_{i\mu}g_{B,p}(H)]\big)\Bigg) + \Omega_{L+1}.
    \end{align}
    Choosing $L$ sufficiently high (of order $p$), the remainder $\Omega_{L+1}$ can be ignored. Note that the first sum in the above can be rewritten as 
    \begin{equation}
    \E\tilde{\E}\left[\langle\tilde{H} GB'\rangle \partial_{\tilde{H}}g_{B,p}(H)\right],
    \end{equation}
    where, as before, $\tilde{H}$ is an independent copy of $H$ and $\tilde{\E}$ and $\partial_{\tilde{H}}$ denote expectation and directional derivative corresponding to it. It can be easily bounded as
    \begin{align}
        \left|\E\tilde{\E}\left[\langle\tilde{H} GB'\rangle \partial_{\tilde{H}}g_{B,p}(H)\right] \right| &\leq  (p-1)\E \left[\tilde{\E}|\langle\tilde{H} GB'\rangle \langle G\tilde{H}GB\rangle||\langle(G-M)B\rangle|^{2p-2}\right]  \\
        & + p\E \left[\tilde{\E}|\langle\tilde{H} GB'\rangle \langle G^*\tilde{H}G^*B^*\rangle||\langle(G-M)B\rangle|^{2p-2}\right] \\ 
        &\lesssim \frac{ \langle|B|^2\rangle}{N^2} \E|\langle(G-M)B\rangle|^{2p-2},
    \end{align}
    where we used Cauchy-Schwarz and the facts that $\|G\|\lesssim 1$ and   $\langle|B'|^2\rangle^{1/2}\lesssim \langle|B'|^2\rangle^{1/2}$ in the global regime. It now remains to estimate higher-order cumulant contributions in~\eqref{eqn:higher_order_cumulants}. The computation below is rather standard, so we only sketch it. For simplicity, we only write down the unbarred derivative and $F_{i\mu}$ contributions.

    For $k=2$, each term of type $\E[\partial_{i\mu}^2 (F_{i\mu} g_{B,p})]$ splits into products of terms where derivatives act on either $F_{i\mu}$ or $g_{B,p}$. If both derivatives act on $F_{i\mu}$, by~\eqref{eqn:resolvent_differentiation}
            \begin{equation}    \partial_{i\mu}^2F_{i\mu} = 2\langle \Delta_{i\mu }G \Delta_{i\mu} G\Delta_{i\mu} GB'\rangle,
            \end{equation}
            so we can estimate
            \begin{adjustwidth}{\dimexpr\linewidth-\textwidth\relax}{0pt}
            \begin{align}
                \frac{1}{2N^{3/2}}\Bigg|\sum_{i,\mu }\kappa^{3,0}(\chi_{i\mu})\E[\partial_{i\mu}^{2}F_{i\mu}g_{B,p}(H))]\Bigg| &\lesssim \frac{1}{N^{3/2}}\sum_{i,\mu }\E|\langle \Delta_{i\mu }G \Delta_{i\mu} G\Delta_{i\mu} GB'\rangle g_{B,p}(H))| \\
                &=\frac{1}{N^{5/2}}\sum_{i,\mu}\E |((GB')_{21}\Sigma^{1/2})_{\mu i}(G_{21}\Sigma^{1/2})_{\mu i}(G_{21}\Sigma^{1/2})_{\mu i} g_{B,p}| \\
                &\lesssim \frac{1}{N^{5/2}}\sum_{i,\mu}\E |((GB')_{21}\Sigma^{1/2})_{\mu i} g_{B,p}(H)|,
            \end{align}
            \end{adjustwidth}
            which, by Cauchy-Schwarz, is bounded by 
            \begin{align}
                \frac{1}{N}\E |\langle GB'\Sigma B'^* G\rangle^{1/2}  g_{B,p}(H)| \lesssim \frac{\langle |B|^2\rangle}{N}\E|\langle (G-M)B\rangle|^{2p-1}.
            \end{align}
            We now consider cross-terms, for which one derivative acts on $F_{i\mu}$ and another acts on $g_{B,p}$. In this case, a representative contribution is bounded by
            \begin{align}
        &\frac1{N^{7/2}}\sum_{i,\mu}
            \E\left[|((GB')_{21}\Sigma^{1/2})_{\mu i} ((GBG)_{21}\Sigma^{1/2})_{\mu i}|
                |\langle (G-M)B\rangle|^{2p-2}
            \right]\\
            &\qquad\lesssim
            \frac{\langle|B|^2\rangle}
                 {N^{5/2}}
            \mathbb E|\langle (G-M)B\rangle|^{2p-2},
            \end{align}
            where we used Cauchy-Schwarz again. In the case when the derivative hits $g_{B,p}$ twice, the representative contribution is
            \begin{align}
            &\frac1{N^{9/2}}\sum_{i,\mu}
            \E\left[|((GB')_{21}\Sigma^{1/2})_{\mu i} ||((GBG)_{21}\Sigma^{1/2})_{\mu i}|^2
                |\langle (G-M)B\rangle|^{2p-3}
            \right] \\
            &\lesssim \frac{\langle|B|^2\rangle^{3/2}}
                 {N^{3}}
            \mathbb E|\langle (G-M)B\rangle|^{2p-3}.
            \end{align}
            The cases $k\geq 3$ can be treated similarly, and Cauchy-Schwarz-type bounds yield the desired result. For a more detailed calculation for another model, see e.g.~\cite{cipolloni2026rosenzweigportertypemodel}. 
\end{proof}
Now note that the second term in~\eqref{eqn:underline_hard_moment} can be estimated as
\begin{align}
    |\langle \mathcal S_{\Sigma_t}[G-M](G-M)B'\rangle)g_{B,p}(H)| &\leq \frac{1}{2}\sum_{\tau=\pm}|\langle(G-M)\Sigma_{t,\tau}\rangle\langle\Sigma_{t,\tau}(G-M)B'\rangle||\langle(G-M)B\rangle|^{2p-1},
\end{align}
so using the lemma above gives 
\begin{align}
    \E|\langle (G-M)B\rangle|^{2p} &\lesssim \sum_{q=1}^{2p}\left(\frac{\langle|B|^2\rangle^{1/2}}{N}\right)^{q}\E|\langle(G-M)B\rangle|^{2p-q} \\
    &+\sum_{\tau=\pm}\E\left[\langle(G-M)\Sigma_{t,\tau}\rangle\langle\Sigma_{t,\tau}(G-M)B'\rangle||\langle(G-M)B\rangle|^{2p-1}\right].
\end{align}
By Young's inequality, we thus get 
\begin{equation}
    \E|\langle (G-M)B\rangle|^{2p} \lesssim \left(\frac{\langle|B|^2\rangle^{1/2}}{N}\right)^{2p} \\
    +\sum_{\tau=\pm}\E\left[\langle(G-M)\Sigma_{t,\tau}\rangle\langle\Sigma_{t,\tau}(G-M)B'\rangle)|^{2p}\right],
\end{equation}
which, after taking roots and applying H\"older, results in 
\begin{equation}
\label{eqn:Lp_bound}
    \|\langle (G-M)B\rangle\|_{L^{2p}} \lesssim \frac{\langle|B|^2\rangle^{1/2}}{N}+\sum_{\tau=\pm}\E\|\langle(G-M)\Sigma_{t,\tau}\rangle\|_{L^{4p}}\|\langle\Sigma_{t,\tau}(G-M)B'\rangle\|_{L^{4p}}
\end{equation}
Alternatively, write $\Psi: = \sum_{\tau=\pm}|\langle(G-M)\Sigma_{t,\tau}\rangle|$ and note that from the equation above and the global regime bounds imply
\begin{equation}
    \|\langle (G-M)B\rangle\|_{L^{2p}} \lesssim \frac{\langle|B|^2\rangle^{1/2}}{N} + \langle|B|^2\rangle^{1/2}\|\Psi\|_{L^{2p}}.
\end{equation}
Estimating $\|\langle\Sigma_{t,\tau}(G-M)B'\rangle\|_{L^{4p}}$ in~\eqref{eqn:Lp_bound} using the equation above gives 
\begin{equation}
    \|\langle (G-M)B\rangle\|_{L^{2p}} \lesssim \frac{\langle|B|^2\rangle^{1/2}}{N} + \|\Psi\|_{L^{4p}}^2.
\end{equation}
Our next goal is to show that the $\|\Psi\|_{L^{4p}}^2$ term above can be absorbed. Specializing to $B=\Sigma_{t,\pm}$ and summing up gives
\begin{equation}
\label{eqn:quadratic_estimate}
    \|\Psi\|_{L^{2p}}\lesssim \frac{1}{N} + \|\Psi\|_{L^{4p}}^2
\end{equation}
Note that the trivial bounds given by Lemmas ~\ref{lem:M_trivial_bound} and~\ref{lem:trivial_bound} imply a deterministic bound $\Psi\lesssim \frac{1}{\eta(\Lambda)}$. This shows that by choosing $N$-independent constant $C>0$ big enough and restricting to $\eta(\Lambda)\geq C$, we can make $\|\Psi\|_{L^{4p}}^2$ arbitrarily small compared to  $\|\Psi\|_{L^{2p}}$. In this case, the $\|\Psi\|_{L^{4p}}^2$ term above can be absorbed into the left-hand side, giving 
\begin{equation}
    \|\Psi\|_{L^{2p}}\lesssim \frac{1}{N}.
\end{equation}
We next extend the estimate down to  $\eta(\Lambda)>c$. Fix a target parameter $\Lambda \in \mathbb{D}_t$ (without loss of generality assume $\Im \Lambda\geq 0$) and consider a curve 
\begin{equation}
    \Lambda_s = \phi_t(\zeta_0 + is), \qquad s\in [0,S]
\end{equation}
where $\phi_t$ is the endpoint parametrization defined in~\eqref{eqn:endpoint_parametrization}, $\zeta_0$ corresponds to $\phi(\zeta_0)= \Lambda$ and $S>0$ is some fixed endpoint. After enlarging the fixed upper imaginary cutoff in \(\mathbb D_{\mathrm{sc}}\), if necessary, we can choose $S$ such that $\zeta_0+iS\in \mathbb{D}_{\mathrm{sc}}$ and $\eta(\Lambda_S)\geq  C$. 

Write $\Psi_s \equiv \Psi(\Lambda_s)$ and note that by Lemma~\ref{lem:endpoint_parametrization} $\eta(\Lambda_s)$ is strictly increasing in $s$, so the trivial bound gives $\Psi_s \leq K$ for some $K>0$ uniformly in $s$. Additionally, the same lemma shows that the map $s\mapsto \Psi(\Lambda_s)$ is Lipschitz with a constant $L$. Note that both $K$ and $L$ are uniform in $\Lambda$ with $\eta(\Lambda)\geq c$. We thus get that for $0\leq s\leq r\leq S$
\begin{equation}
    \Psi_s^2\leq K\Psi_r + L(r-s)\Psi_t.
\end{equation}
Combining the estimate above with~\eqref{eqn:quadratic_estimate} shows that
\begin{equation}
    \|\Psi_s\|_{L^{2p}} \lesssim \frac{1}{N}+ K\|\Psi_r\|_{L^{2p}} + L(r-s)\|\Psi_s\|_{L^{2p}}
\end{equation}
In the case $r-s<\delta$, where $\delta$ is a small enough $N$-independent constant, the second term on the right-hand side can be absorbed into the right-hand side, giving 
\begin{equation}
    \|\Psi_s\|_{L^{2p}} \lesssim \frac{1}{N}+K\|\Psi_r\|_{L^{2p}}.
\end{equation}
The bound above is uniform in $0\leq s\leq r\leq S$ with $r-s\leq \delta$, therefore, since $\|\Psi_S\|_{L^{2p}}\lesssim N^{-1}$, iterating this estimate over a finite, $N$-independent number of intervals of length at most $\delta$ gives 
\begin{equation}
    \|\Psi_0\|_{L^{2p}} = \|\Psi(\Lambda)\|_{L^{2p}}\lesssim_p\frac{1}{N}.
\end{equation}
Plugging the estimate above back into the~\eqref{eqn:quadratic_estimate}, we conclude that for arbitrary deterministic $B$
\begin{equation}
\label{eqn:one_resolvent_moment}
    \E|\langle(G-M)B\rangle|^{2p}\lesssim_p\left(\frac{\langle|B|^2\rangle^{1/2}}{N}\right)^{2p}
\end{equation}
The desired stochastic domination in Proposition~\ref{prop:global} part~\eqref{prop:global:one-resolvent} follows from Markov’s inequality, since $p$ can be chosen arbitrarily large.
\subsection{Two-resolvent law. Proof of Proposition~\ref{prop:global} part~\eqref{prop:global:two-resolvent}.}
The proof follows the same strategy as in the one-resolvent case. In fact, the two-resolvent estimate is easier to close because the one-resolvent moment estimates proved above are enough to control the remainder terms in the two-resolvent underline identity~\eqref{eqn:underline_two}. Recall that it gives  
\begin{align}
        \langle (G_1B_1G_2 - M_{12}^{B_1})B_2\rangle &= - \langle\underline{HG_1B_1G_2}B_2'\rangle + \langle(G_2-M_2)B_2'B_1\rangle \\
        &+\langle \mathcal{S}_{\Sigma_t}[G_1-M_1]G_1B_1G_2B_2'\rangle + \langle \mathcal{S}_{\Sigma_t}[(G_2-M_2)B_2']G_1B_1G_2\rangle.
\end{align}
As before, consider a (large) integer $p\geq 1$ and note that the one-resolvent moment estimate~\eqref{eqn:one_resolvent_moment} yields 
\begin{equation}
    \|\langle(G_2-M_2)B_2'B_1\rangle\|_{L^{2p}} \lesssim_p \frac{\|B_1\|\langle|B_2|^{2}\rangle^{1/2}}{N},
\end{equation}
together with 
\begin{align}
    \|\langle \mathcal{S}_{\Sigma_t}[G_1-M_1]G_1B_1G_2B_2'\rangle\|_{L^{2p}} &\lesssim\sum_{\tau = \pm }\|\langle (G_1-M_1)\Sigma_{t,\tau}\rangle \langle \Sigma_{t,\tau }G_1B_1G_2B_2'\rangle\|_{L^{2p}} \\
    & \lesssim \|B_1\|\langle|B_2|^2\rangle^{1/2}\sum_{\tau = \pm }\|\langle (G_1-M_1)\Sigma_{t,\tau}\rangle\|_{L^{2p}} \\
    &\lesssim_p \frac{\|B_1\|\langle|B_2|^{2}\rangle^{1/2}}{N}, 
\end{align}
and the same $L^{2p}$ bound for $\langle \mathcal{S}_{\Sigma_t}[(G_2-M_2)B_2']G_1B_1G_2\rangle$. Writing $D :=\langle (G_1B_1G_2 - M_{12}^{B_1})B_2\rangle$, we thus have
\begin{equation}
    D = - \langle\underline{HG_1B_1G_2}B_2'\rangle  + R, \qquad \|R\|_{L^{2p}}\lesssim_p \frac{\|B_1\|\langle|B_2|^{2}\rangle^{1/2}}{N},
\end{equation}
which, by Young and H\"older, gives
\begin{equation}
\label{eqn:moment_two_resolvent}
\E |D|^{2p}
\lesssim_p|\mathbb{E}[
\langle\underline{HG_1B_1G_2}B_2'\rangle
D^{p-1}\overline D^{\,p}
]|
+\left(\frac{\|B_1\|\langle|B_2|^{2}\rangle^{1/2}}{N}\right)^{2p}.
\end{equation}
It thus only remains to estimate the first term above.
\begin{lemma}
    For a fixed integer $p\geq 1$
    \begin{equation}
        |\mathbb{E}[
\langle\underline{HG_1B_1G_2}B_2'\rangle
D^{p-1}\overline D^{\,p}]|\lesssim_p \sum_{q=1}^{2p}\left(\frac{\|B_1\|\langle|B_2|^2\rangle^{1/2}}{N}\right)^{q}\E|D|^{2p-q}
    \end{equation}
\end{lemma}
The proof is analogous to that of Lemma~\ref{lem:cumulant_one_resolvent}, with $GB'$ replaced by $G_1B_1G_2B_2'$ and $g_{B,p}$ by $D^{p-1}\overline D^{\,p}$. Derivatives in the cumulant expansion are now distributed across both resolvents, but all resulting resolvent factors remain uniformly bounded. The same Cauchy–Schwarz estimates apply, with $B_1$ estimated in operator norm and $B_2, B_2'$ in normalized Hilbert–Schmidt norm. We omit the remaining details.

Applying the lemma above to~\eqref{eqn:moment_two_resolvent}, together with Young and H\"older, we conclude 
\begin{equation}
    \E |D|^{2p}\lesssim_p \left(\frac{\|B_1\|\langle|B_2|^{2}\rangle^{1/2}}{N}\right)^{p}.
\end{equation}
Similarly to the one-resolvent case, the Markov inequality proves the stochastic domination in Proposition~\ref{prop:global}, part~\eqref{prop:global:two-resolvent}.
\section{Zig Step}
In this section, we establish the zig step, which propagates the one- and two-resolvent estimates along the matrix flow introduced in Section~\ref{subsec:zigzag-domains}, with spectral parameters following the associated characteristic flow. Since their imaginary parts decrease along the flow, we can transfer the estimates down to $\eta\sim N^{-1+\epsilon}$, for arbitrary $\eps>0$. We formulate the result for an arbitrary starting time $t_0 \in [0,T)$, under the assumption that the required local laws hold at that time.

Throughout this section, $Y_t$ (resp. $H_t$) follows the zig flow, which we recall is given by 
\begin{equation}
    \mathrm{d} Y_t = -\frac{1}{2} Y_t\mathrm{d}t+\frac{1}{\sqrt{N}}\d B_t,\qquad t\in [t_0,T],
    \end{equation}
and we assume that the initial ensemble $Y_{t_0}$ is $t_0$-admissible as given by Definition~\ref{def:t-admissible_ensemble}. All deterministic approximations are taken with respect to $\Sigma_t$, and all spectral parameters evolve along the characteristic flow 
\begin{equation}
    \dot \Lambda_t = -\frac{1}{2}\Lambda_t - \mathcal{S}_{I_P}[M_t(\Lambda_t)],\qquad  \Lambda_{t=t_0}=\Lambda_{t_0}.
\end{equation}
Recall that we denote the corresponding flow map by $\Theta_{s,t}$.
We assume that all initial spectral parameters are in $\mathbb{D}_{t_0}$, so that the evolved parameters belong to $\mathbb{D}_t$. The zig statement then takes the following simple form, analogous to that in~\cite{cipolloni2026rosenzweigportertypemodel}.
\begin{proposition}[Zig Step] 
\label{prop:zig}Fix $0<\gamma_1<\gamma_0<1 $ and assume that $Y_{t_0}$ satisfies the stochastic domination estimates of local laws given by Theorems~\ref{thm:local_laws_general} and~\ref{thm:local_laws_regular}, uniformly in spectral parameters in $\mathbb{D}_{t_0,\gamma_0}$ and deterministic
observables satisfying the assumptions of the respective theorem. Then the same stochastic domination estimates hold for $Y_t$ uniformly in $t\in [t_0,T]$, respective deterministic matrices and spectral parameters in $\Theta_{t_0,t}(\mathbb{D}_{t_0,\gamma_0})\cap\mathbb{D}_{t,\gamma_1}$.
\end{proposition}

We remark that regularity is preserved along the zig flow, as given by Lemma~\ref{lem:regularity_time_independence}. We first propagate the one- and two-resolvent bounds for the observables $I_\pm$, whose one- and two-resolvent errors form a closed system. We then use those estimates to show the propagation for regular observables, potentially paired with $I_{\pm}$. Finally, decomposing arbitrary observables into their regular parts and linear combinations of $I_\pm$ gives Proposition~\ref{prop:zig}. 
 
\subsection{Evolution Equations}
Throughout this subsection, all spectral parameters evolve along the characteristic flow. For deterministic matrices $B,B_1,B_2 \in \C^{(P+N)\times(P+N)}$, we denote the one- and two-resolvent errors at time $t$, by
\begin{align}
     U_t^B(\Lambda_t):= \langle(G_t-M_t)B\rangle, \qquad D_{t}^{B_1,B_2}(\Lambda_{1,t},\Lambda_{2,t}):= \langle(G_{1,t}B_1G_{2,t}-M_{12,t}^{B_1})B_2\rangle.
\end{align}
Here $G_t$ and $M_t$ are evaluated at $\Lambda_t$, and similarly for quantities indexed by 1,2. Whenever the spectral parameters are clear from context, we drop the arguments and write $U_{t}^B$ and $D_{12,t}^{B_1,B_2}$, respectively. Furthermore, we will often have to consider both errors simultaneously, so we write things like $U^{B_1}_{1,t}$ to denote $U^{B_1}_{t}(\Lambda_{1,t})$ and $D_t^{B,B}$ for $D^{B,B}_t(\Lambda_t,\Lambda_t)$

To study the evolution of these errors along the flow, we first derive the corresponding equation for the resolvent. The zig
flow~\eqref{eqn:zig_flow} gives rise to the following flow for the
linearization $H_t$ of $Y_t$:
\begin{equation}
\label{eqn:H_flow}
    \d H_t = -\frac12 H_t\,\d t + \d S_t,
    \qquad
    \d S_t := \frac{1}{\sqrt N}
    \begin{pmatrix}
        0 & \d B_t \\
        \d B_t^* & 0
    \end{pmatrix},
\end{equation}
where $B_t$ is the $P\times N$ iid. complex matrix Brownian motions
from~\eqref{eqn:zig_flow}. 
\begin{lemma}
    Along the flow, $G_t= (H_t-\Lambda_t)^{-1}$ satisfies 
    \begin{equation}
       \d G_t  = \left[\frac{1}{2}G_t +G_t\mathcal{S}_{I_M}[G_t-M_t]G_t\right]\d t -G_t(\d S_t)G_t 
    \end{equation}
\end{lemma}
\begin{proof}
    With $\Lambda_t$ held fixed, by~\eqref{eqn:H_flow} and Ito's formula the change due to $H_t$ is
    \begin{align}
        \d G_t=& - G_t (\d H_t) G_t + G_t (\d S_t)G_t (\d S_t)G_t \\ 
        =& \left[ \frac{1}{2}G_t  H_t G_t + G_t \mathcal{S}_{I_P}[G_t]G_t\right]\d t - G_t (\d S_t) G_t \\
        =& \left[ \frac{1}{2}G_t  + \frac{1}{2}G_t \Lambda G_t+ G_t \mathcal{S}_{I_P}[G_t]G_t\right]\d t - G_t (\d S_t) G_t,
    \end{align}
    where we used $\d S_t G_t \d S_t = \mathcal{S}_{I_P}[G_t]\d t$ in the first line. Keeping $H_t$ fixed and considering the change only due to $\Lambda_t$, by~\eqref{eqn:characteristic_flow}
    \begin{align}
    \d G_t =& G_t\dot \Lambda_t G_t\d t = \left[-\frac{1}{2}G_t \Lambda_t G_t - G_t \mathcal{S}_{I_P}[M_t]G_t\right]\d t
    \end{align}
    Summing the terms gives the result.
\end{proof}
Recall that by Proposition~\ref{prop:MDE_evolution}, the evolution equations for
$M_t$ and $M_{12,t}^{B_1}$ are given by 
\begin{equation}
        \d M_t = \frac{1}{2} M_t\d t,\qquad 
        \d M_{12,t}^{B} =  M_{12,t}^{B}\d t +  M_{12,t}^{\mathcal{S}_{I_P}[M_{12,t}^{B}]}\d t,
\end{equation}
hence applying the chain rule and Ito's formula gives the following
equations for the errors.
\begin{lemma}
\label{lem:error_evolution}
    Along the flow 
    \begin{equation}
        \d U_t^B = \frac{1}{2}U_t^B \d t + \langle G_t \mathcal{S}_{I_P}[G_t-M_t]G_t B\rangle \d t - \langle G_t(\d S_t) G_t B\rangle,
    \end{equation}
    and 
    \begin{align}
        \d D_{12,t}^{B_1,B_2} =& D_{12,t}^{B_1,B_2}\d t + \langle  G_{1,t}\mathcal{S}_{I_P}[G_{1,t}-M_{1,t}]G_{1,t}B_1 G_{2,t} B_2\rangle \d t\\+&\langle G_{1,t}B_1 G_{2,t}\mathcal{S}_{I_P}[G_{2,t}-M_{2,t}]G_{2,t}  B_2\rangle\d t \\
     +&  \langle (G_{1,t}\mathcal{S}_{I_P}[ G_{1,t} B_1 G_{2,t}] G_{2,t}-M_{12,t}^{\mathcal{S}_{I_P}[M_{12,t}^{B_1}]}) B_2\rangle \d t \\ -& \langle G_{1,t}\d S_t G_{1,t} B_1 G_{2,t} B_2\rangle - \langle G_{1,t} B_1 G_{2,t}\d S_t G_{2,t} B_2\rangle 
    \end{align}
\end{lemma}
Similarly to~\cite{cipolloni2022optimal}, for our analysis it will be convenient to split the evolution terms into three types, depending on the role they play. The splitting will depend essentially on the regularity of the matrices we consider, so to simplify notation we write 
\begin{equation}
    \mathbf 1_{\mathrm{reg}}(B) =\begin{cases}
         1& B \text{ is regular}\\
          0 & \text{otherwise}
    \end{cases}
\end{equation}
where regularity (see Definition~\ref{def:regular_observables}) refers to at least one of the two spectral parameters under consideration. We now define the linear, forcing, and martingale terms
as follows.
\begin{definition} 
\label{def:splitting}
In the setting above, define
\begin{enumerate}[label=\textnormal{(\roman*)}, ref=\roman*]
    \item \textbf{One-resolvent splitting.}
    
    Linear term $L_{t}^B \equiv L_{t}^B(\Lambda_t) $: 
    \begin{equation}
      L_{t}^B: = \frac{1}{2}U_t^B + (1-\mathbf{1}_{\mathrm{reg}}(B))\left(\frac{1}{2}  \langle M_{t}^{I_+}B\rangle U_t^{I_+}-\frac{1}{2}  \langle M_{t}^{I_-}B\rangle U_t^{I_-}\right).
    \end{equation}
    Forcing term $F_{t}^B \equiv F_{t}^B(\Lambda_t)$:
    \begin{align}
        F_t^B:&=\mathbf{1}_{\mathrm{reg}}(B)\left(\frac{1}{2}  \langle M_{t}^{I_+}B\rangle U_t^{I_+}-\frac{1}{2}  \langle M_{t}^{I_-}B\rangle U_t^{I_-}\right) \\
        &+\frac{1}{2} D_{t}^{I_+,B} U_t^{I_+}-\frac{1}{2} D_{t}^{I_-,B} U_t^{I_-}.
    \end{align}
    Martingale term $\mathrm{d}\mathcal{M}^B_{t}\equiv \mathrm{d}\mathcal{M}^B_{t}(\Lambda_t)$:
    \begin{align}
     \d \mathcal{M}^B_{t}: =& -\langle G_t \d S G_t B\rangle.
\end{align} 
\item \textbf{Two-resolvent splitting.} 
\label{def:splitting:one-resolvent}

Linear term $L_{12,t}^{B_1,B_2}\equiv L_{t}^{B_1,B_2}(\Lambda_{1,t},\Lambda_{2,t})$: 
\begin{align}
    L_{12,t}^{B_1,B_2}:  =& D_{12,t}^{B_1,B_2}+(1-\mathbf{1}_{\mathrm{reg}}(B_2))\left(\frac{1}{2}\langle M_{12,t}^{I_+}B_2\rangle D_{12,t}^{B_1,I_+}-\frac{1}{2}\langle M_{12,t}^{I_-}B_2\rangle D_{12,t}^{B_1,I_-}\right) \\
    +& (1-\mathbf{1}_{\mathrm{reg}}(B_1))\left(\frac{1}{2}\langle M_{12,t}^{B_1}I_+\rangle D_{12,t}^{I_+,B_2} -\frac{1}{2}\langle M_{12,t}^{B_1}I_-\rangle D_{12,t}^{I_-,B_2}\right).
\end{align}
Forcing term $F_{12,t}^{B_1,B_2}\equiv F_{t}^{B_1,B_2}(\Lambda_{1,t},\Lambda_{2,t})$: 
\begin{align}
    F_{12,t}^{B_1,B_2}:=&\mathbf{1}_{\mathrm{reg}}(B_2)\left(\frac{1}{2}\langle M_{12,t}^{I_+}B_2\rangle D_{12,t}^{B_1,I_+}-\frac{1}{2}\langle M_{12,t}^{I_-}B_2\rangle D_{12,t}^{B_1,I_-}\right) \\
    +& \mathbf{1}_{\mathrm{reg}}(B_1)\left(\frac{1}{2}\langle M_{12,t}^{B_1}I_+\rangle D_{12,t}^{I_+,B_2} -\frac{1}{2}\langle M_{12,t}^{B_1}I_-\rangle D_{12,t}^{I_-,B_2}\right) \\
    +&\frac{1}{2} U_{1,t}^{I_+} \langle  G_{1,t}I_+G_{1,t}B_1 G_{2,t} B_2\rangle-\frac{1}{2} U_{1,t}^{I_-} \langle  G_{1,t}I_-G_{1,t}B_1 G_{2,t} B_2\rangle \\ 
    +& \frac{1}{2} U_{2,t}^{I_+} \langle G_{1,t}B_1 G_{2,t} I_+ G_{2,t}  B_2\rangle-\frac{1}{2} U_{2,t}^{I_-} \langle G_{1,t}B_1 G_{2,t} I_- G_{2,t}  B_2\rangle \\
    +& \frac{1}{2} D_{12,t}^{B_1,I_+}D_{12,t}^{I_+,B_2}-\frac{1}{2} D_{12,t}^{B_1,I_-}D_{12,t}^{I_-,B_2}
\end{align}
Martingale term $\d \mathcal{M}_{12,t}^{B_1,B_2} \equiv\d \mathcal{M}_{t}^{B_1,B_2}(\Lambda_{1,t},\Lambda_{2,t}):$
\begin{equation}
    \d \mathcal{M}_{12,t}^{B_1,B_2}:=-\langle G_{1,t}\d S_t G_{1,t} B_1 G_{2,t} B_2\rangle - \langle G_{1,t} B_1 G_{2,t}\d S_t G_{2,t} B_2\rangle 
\end{equation}
\end{enumerate}
\end{definition}
Using $\mathcal{S}_{\Sigma_t}[R] = \frac{1}{2}\langle\Sigma_{t,+}R\rangle\Sigma_{t,+}-\frac{1}{2}\langle\Sigma_{t,-}R\rangle\Sigma_{t,-}$, and expanding the expressions in Lemma~\ref{lem:error_evolution}, one verifies directly that
    \begin{equation}
        \d U_{t}^B = L_t^B \d t+F_t^B \d t + \d \mathcal{M}_t^B,
    \end{equation}
together with
    \begin{equation}
        \d D_{12,t}^{B_1,B_2} = L_{12,t}^{B_1,B_2} \d t+F_{12,t}^{B_1,B_2} \d t + \d \mathcal{M}_{12,t}^{B_1,B_2}.
    \end{equation}

 We next introduce the propagators associated with the linear
terms above. Although the splitting is defined for arbitrary observables, it suffices to consider observables that are either regular or equal to $I_{\pm}$, since the general case will follow by decomposition.

We begin with $I_\pm$, for which the errors form a closed system. Arrange the one- and two-resolvent errors into a 2-vector and a $2\times 2$ matrix 
\begin{equation}
     \mathbf{U}_{t}:=\begin{pmatrix}
         U_{t}^{I_+} \\
         U_{t}^{I_-}
     \end{pmatrix},\qquad\mathbf{D}_{12,t}: = \begin{pmatrix}
        D_{12,t}^{I_+,I_+} & D_{12,t}^{I_+,I_-} \\
        D_{12,t}^{I_-,I_+} & D_{12,t}^{I_-,I_-}
    \end{pmatrix},
\end{equation}
and similarly denote $\mathbf{L}_t,\mathbf{F}_t,\d\bm{\mathcal{M}}_t$ and $\mathbf{L}_{12,t},\mathbf{F}_{12,t},\d\bm{\mathcal{M}}_{12,t}$ for the linear, forcing and martingale terms of the one- and two-resolvent errors respectively, arranged into the corresponding shape. For $\Lambda_1,\Lambda_2\in\mathbb D_t$, consider the $2\times2$ matrix $p_t(\Lambda_1,\Lambda_2)$ defined by
\begin{equation}
\label{eqn:pt_definition}
    p_{t}(\Lambda_1,\Lambda_2) : = \begin{pmatrix}
        \langle M_{t}^{I_+}(\Lambda_1,\Lambda_2) I_+\rangle & -\langle M_{t}^{I_+}(\Lambda_1,\Lambda_2) I_-\rangle \\
        \langle M_{t}^{I_-}(\Lambda_1,\Lambda_2) I_+\rangle & -\langle M_{t}^{I_-}(\Lambda_1,\Lambda_2) I_-\rangle 
    \end{pmatrix},
\end{equation}
Writing simply $p_t$ and $p_{12,t}$ for the matrix above evaluated at $(\Lambda_t,\Lambda_t)$ and $(\Lambda_{1,t},\Lambda_{2,t})$ respectively, we observe that 
\begin{equation}
\label{eqn:linear_part}
    \mathbf{L}_t = \frac{1}{2}\mathbf{U}_t + \frac{1}{2}p_t \mathbf{U}_t,\qquad \mathbf{L}_{12,t} = \mathbf{D}_{12,t} + \left(\frac{1}{2}p_{12,t} \mathbf{D}_{12,t}+\frac{1}{2} \mathbf{D}_{12,t}p_{12,t}^T\right),
\end{equation}
which leads to the following result.
\begin{lemma}[$I_{\pm}$ propagators]
\label{lem:Ipm_propagators}
In the situation above, we have
\begin{enumerate}[label=\textnormal{(\roman*)}, ref=\roman*]
    \item \textbf{One-resolvent $I_{\pm}$.}
\label{lem:Ipm_propagators:one}
    For $t_0\leq s\leq t  \leq T$, define the one-resolvent propagator $\mathcal{U}_{r,s}:\C^2\to \C^2$ by 
    \begin{equation}
        \mathcal{U}_{s,t}[v]:=e^{-(t-s)/2}p_t p_s^{-1} v,
    \end{equation}
    then 
    \begin{equation}
        \mathbf{U}_t =\mathcal{U}_{s,t}[\mathbf{U}_s] +  \int_s^t \mathcal{U}_{u,t}[\mathbf{F}_u] \d u+ \int_s^t \mathcal{U}_{u,t}[\d\bm{\mathcal{M}}_{u}].
    \end{equation}
    \item \textbf{Two-resolvent $I_{\pm}$.}
    \label{lem:Ipm_propagators:two}
    For $t_0\leq s\leq t  \leq T$, define the two-resolvent propagator $\mathcal{P}_{s,t}:\C^{2\times 2}\to \C^{2\times 2}$ by
    \begin{equation}
        \mathcal{P}_{r,s}[X]:=e^{-(t-s)}p_{12,t}p_{12,s}^{-1} X (p_{12,s}^{-1})^T p_{12,t}^T,
    \end{equation}
    then 
    \begin{equation}
        \mathbf{D}_{12,t} = \mathcal{P}_{s,t}[\mathbf{D}_{12,s}] +  \int_s^t \mathcal{P}_{u,t}[\mathbf{F}_{12,u}] \d u+ \int_s^t \mathcal{P}_{u,t}[\d\bm{\mathcal{M}}_{12,u}] 
    \end{equation}
\end{enumerate}
\end{lemma}
\begin{proof}
 Writing $p_{\tau\tau',t}$, $\tau,\tau'=\pm$ for the entries of $p_{t}$ corresponding to $\tau'\langle M_{t}^{I\tau}I_{\tau'}\rangle$ in~\eqref{eqn:pt_definition}, Proposition~\ref{prop:MDE_evolution} gives 
\begin{equation}
    \dot p_{\tau\tau',t}
    = p_{\tau\tau',t}
    + \frac{1}{2}\left(
        p_{\tau+,t}p_{+\tau',t}
        + p_{\tau-,t}p_{-\tau',t}
    \right),
\end{equation}
hence
\begin{equation}
\dot p_t = p_t + \frac{1}{2}p_t^2,
\end{equation}
with the same equation for $p_{12,t}$. Consequently,
\begin{equation}
    \partial_t (p_tp_s^{-1}) = \left(I + \frac{1}{2}p_t\right)p_t p_s^{-1},
\end{equation}
which shows that 
\begin{align}
    \partial_t \mathcal{U}_{s,t}[\mathbf{U}_s] =\frac{1}{2}\mathcal{U}_{s,t}[\mathbf{U}_s]   + \frac{1}{2}p_t \mathcal{U}_{s,t}[\mathbf{U}_s]. 
\end{align}
Since $\mathcal U_{s,s}=\operatorname{id}$, this, together with~\eqref{eqn:linear_part}, shows that $\mathcal U_{s,t}$ is precisely the propagator of the linear part of the one-resolvent equation, so part~\eqref{lem:Ipm_propagators:one} follows. Part~\eqref{lem:Ipm_propagators:two} is proved similarly. 
\end{proof}
We next consider the case of regular observables. Clearly, when all observables are regular in Definition~\ref{def:splitting}, the linear parts are proportional to the errors, so the propagators are scalars. It remains to consider the mixed two-resolvent case, where one observable is regular, and the other belongs to $\{I_+,I_-\}$. Following the idea above, let $B_1=A$ be regular and arrange 
\begin{equation}
    \mathbf{D}_{12,t}^{A} = \begin{pmatrix}
        D_{12,t}^{A,I_+} \\
        D_{12,t}^{A,I_-}
    \end{pmatrix},
\end{equation}
with $\mathbf{L}^A_{12,t},\mathbf{F}^A_{12,t},\d\bm{\mathcal{M}}^A_{12,t}$ being the corresponding vectors of linear, forcing and martingale terms. By Definition~\ref{def:splitting},
\begin{equation}
    \mathbf L_{12,t}^{A}
    = \mathbf D_{12,t}^{A}
    + \frac12 p_{12,t}\mathbf D_{12,t}^{A},
\end{equation}
which gives the following analogue of Lemma~\ref{lem:Ipm_propagators}.
\begin{lemma}[Regular observables propagators]
\label{lem:reg_propagators}
Below, regularity refers to at least one relevant spectral parameter.
\begin{enumerate}[label=\textnormal{(\roman*)}, ref=\roman*]
    \item \textbf{One-resolvent regular.}
\label{lem:reg_propagators:one}
    For $t_0\leq s\leq t  \leq T$ and regular $A\in \C^{(P+N)\times (P+N)}$ 
    \begin{equation}
        U_{t}^A =e^{(t-s)/2}U_s^A +  \int_s^t e^{(t-s)/2}F_u^A \d u+ \int_s^t e^{(t-s)/2}\d\mathcal{M}_{u}^A.
    \end{equation}
    \item \textbf{Two-resolvent mixed.}
    \label{lem:reg_propagators:mix}
    For $t_0\leq s\leq t  \leq T$, define the mixed propagator $\mathcal{R}_{s,t}:\C^{2}\to \C^{2}$ by
    \begin{equation}
        \mathcal{R}_{r,s}[v]:=p_{12,t}p_{12,s}^{-1} v,
    \end{equation}
    then for regular $A\in \C^{(P+N)\times (P+N)}$   
    \begin{equation}
        \mathbf{D}_{12,t}^A = \mathcal{R}_{s,t}[\mathbf{D}^A_{12,t}] +  \int_s^t \mathcal{R}_{u,t}[\mathbf{F}^A_{12,u}] \d u+ \int_s^t \mathcal{R}_{u,t}[\d\bm{\mathcal{M}}^A_{12,u}] 
    \end{equation}
    \item \textbf{Two-resolvent regular.}
    \label{lem:reg_propagators:two}
    For $t_0\leq s\leq t  \leq T$ and regular $A_1,A_2\in \C^{(P+N)\times (P+N)}$   
    \begin{equation}
    D_{12,t}^{A_1,A_2} =e^{t-s}D_{12,t}^{A_1,A_2} +  \int_s^t e^{t-s}F_{12,u}^{A_1,A_2} \d u+ \int_s^t e^{t-s}\d\mathcal{M}_{12,u}^{A_1,A_2}.
    \end{equation}
\end{enumerate}
\end{lemma}
\begin{proof}
    Parts~\eqref{lem:reg_propagators:one} and~~\eqref{lem:reg_propagators:two} are immediate. Part~\eqref{lem:reg_propagators:mix} follows from the fact $\mathcal{R}_{s,s} = \operatorname{id}$ and 
    \begin{equation}
      \partial_t\mathcal{R}_{s,t}[\mathbf{D}^A_{12,t}]  =  \mathcal{R}_{s,t}[\mathbf{D}^A_{12,t}]
    + \frac12 p_{12,t}\mathcal{R}_{s,t}[\mathbf{D}^A_{12,t}].
    \end{equation}
\end{proof}
Since all nontrivial propagators are expressed in terms of $p_t$, we can bound them together using the following lemma. 
\begin{lemma}
\label{lem:pt_estimate}
    Let $\Lambda_{1,u},\Lambda_{2,u}\in \mathbb{D}_u$ evolve along the characteristic flow for $u\in [0,T]$. Denote $\eta_{i,u}:=\eta(\Lambda_{i,u})$ and $p_u\equiv p_u(\Lambda_{1,u},\Lambda_{2,u})$, then for $0\leq s\leq t \leq T$ we have 
    \begin{equation}
        \|p_{t}p_s^{-1}\|\lesssim \sqrt{\frac{\eta_{1,s}\eta_{2,s}}{\eta_{1,t}\eta_{2,t}}}.
    \end{equation}
\end{lemma}
\begin{proof}
    Recall that
    \begin{equation}
        \partial_t(p_tp_s^{-1}) = \left(I_2 + \frac{1}{2}p_t\right) p_tp_s^{-1},
    \end{equation}
    whose unique solution is
    \begin{equation}
        p_tp_s^{-1} = e^{t-s}I_2 + \frac{e^{t-s}-1}{2}p_t,
    \end{equation}
    from which we deduce
    \begin{equation}
        \|p_tp_s^{-1}\| \lesssim 1 + (t-s)\|p_t\|.
    \end{equation}
    By Proposition~\ref{prop:two_approximation_bound}, we know $\|p_t\|\lesssim \frac{1}{\max (\eta_{1,t},\eta_{2,t})}$, therefore 
    \begin{align}
        \|p_tp_s^{-1}\|&\lesssim 1+\frac{t-s}{\max (\eta_{1,t},\eta_{2,t})} \\
        &\leq \sqrt{\left(1+\frac{t-s}{\eta_{1,t}}\right)\left(1+\frac{t-s}{\eta_{2,t}}\right)} \\
        & \lesssim \sqrt{\frac{\eta_{1,s}\eta_{2,s}}{\eta_{1,t}\eta_{2,t}}},
    \end{align}
    where we used that $ t-s\lesssim \eta_{i,s}-\eta_{i,t}$, which follows from Proposition~\ref{prop:bulk}.
\end{proof}
It now gives us an immediate bound on propagators.
\begin{corollary}
\label{cor:propagator_bounds}
    In the setting above
    \begin{equation}
        \|\mathcal{U}_{s,t}\|\lesssim \frac{\eta_{s}}{\eta_t},\qquad \|\mathcal{P}_{s,t}\|  \lesssim\frac{\eta_{1,s}\eta_{2,s}}{\eta_{1,t}\eta_{2,t}},\qquad  \|\mathcal{R}_{s,t}\|\lesssim\sqrt{\frac{\eta_{1,s}\eta_{2,s}}{\eta_{1,t}\eta_{2,t}}},
    \end{equation}
    where all operator norms are induced by the entrywise maximum norm.
\end{corollary}
\subsection{Estimates of Martingale and Forcing Terms}
\label{subsec:martingale_forcing}
In the previous subsection we decomposed the evolution of one- and two-resolvent errors into linear, forcing and martingale parts (see Definition~\ref{def:splitting}). We further found the propagators for the linear parts and were able to bound them. In this section, we establish bounds on the remaining two parts. We start by recording some basic consequences of the local laws. 

Below, we will say that a certain local law \emph{holds} or \emph{is satisfied} with tolerance $\xi>0$ if the corresponding estimate $X\prec Y$ in its statement holds pointwise in the form $X\leq N^{\xi} Y$. Clearly, the bound depends on the event, so the estimates below will only hold for a (very high probability) set of events for which the bound is satisfied. If we don't specify the exponent, we assume that $0<\xi<\gamma/100$, where $\mathbb{D}_{t,\gamma}$ is the domain on which the local laws are assumed to hold.
\begin{lemma}[Consequences of local laws]
\label{lem:consequences_laws}
Consider $\Lambda_{1,t},\Lambda_{2,t}\in\mathbb D_{t,\gamma}$
and denote $\eta_{i,t}:=\eta(\Lambda_{i,t})$,
$\eta_{\max,t}:=\max(\eta_{1,t},\eta_{2,t})$ and
$G_{i,t}:=G_t(\Lambda_{i,t})$. Below, we take
$\mathcal G_{i,t}\in\{G_{i,t},\Im G_{i,t}\}$.
\begin{enumerate}[label=\textnormal{(\roman*)}, ref=\roman*]
    \item 
    \label{lem:consequences_laws:Ipm}\textbf{$I_{\pm}$ laws consequences.} 
    Assume that the one- and two-resolvent local laws of Theorem~\ref{thm:local_laws_general} hold for the observables
    $I_\pm$ at $\Lambda_{1,t},\Lambda_{2,t}$ and their conjugates.
    Then, for $i=1,2$ and $\tau,\tau'\in\{+,-\}$,
    \begin{equation}
        |\langle \mathcal{G}_{i,t} I_{\tau}\rangle|\lesssim 1, \qquad |\langle \mathcal{G}_{1,t} I_{\tau}\mathcal{G}_{2,t}I_{\tau'}\rangle|\lesssim \frac{1}{\eta_{\max}}
    \end{equation}

\item \textbf{Regular laws consequences.}
\label{lem:consequences_laws:regular} Assume that the regular local laws of Theorem~\ref{thm:local_laws_regular} hold with exponent $\xi\leq \gamma/100$ for
    $I_\pm$ and regular observables $A_1,A_2$ at $\Lambda_{1,t},\Lambda_{2,t}$ and their conjugates.
    Then, for $i,j=1,2$ and $\tau\in\{+,-\}$,
    \begin{equation}
        |\langle \mathcal{G}_{i,t} A_{j}\rangle|\lesssim \langle|A_j|^2\rangle^{1/2},\qquad |\langle \mathcal{G}_{1,t} I_{\tau}\mathcal{G}_{2,t}A_{j}\rangle|\lesssim \frac{N^{\xi}\langle|A_{j}|^2\rangle^{1/2}}{\sqrt{N\eta_{1,t}\eta_{2,t}}},
    \end{equation}
    together with
    \begin{equation}
        |\langle \mathcal{G}_{1,t} A_1\mathcal{G}_{2,t}A_{2}\rangle|\lesssim  \langle|A_1|^2\rangle^{1/2}\langle|A_2|^2\rangle^{1/2}.
    \end{equation}
\end{enumerate} 
\end{lemma}
\begin{proof}
    Parts~\eqref{lem:consequences_laws:Ipm} and~\eqref{lem:consequences_laws:regular} follow directly from the statements of the corresponding local laws, Propositions~\ref{prop:bulk} and~\ref{prop:two_approximation_bound} respectively, and the triangle inequality.
\end{proof}
We now proceed directly to the estimates. Along the proofs, we will use a number of reduction inequalities and an integral bound, full statements and proofs of which are given in Appendix~\ref{appendix:reduction_inequalities}.
\paragraph{Estimates of Martingale Terms.} We start by noting that both the one- and two-resolvent
martingale increments are sums of terms of the form
$\langle R_t\d S_t\rangle$, so we begin with the following
bound on their quadratic covariation:
\begin{lemma}
\label{lem:quadratic_variation_estimate}
    For continuous adapted matrix-valued processes
$R_t,Q_t\in\C^{(P+N)\times(P+N)}$
    \begin{equation}
    \label{eqn:cts_martingale_estimate}
        |[\langle R_t\d S_t\rangle, \langle Q_t\d S_t\rangle]| \lesssim \frac{\langle |R_t|^2\rangle^{1/2}\langle |Q_t|^2\rangle^{1/2}}{N^2} \d t
    \end{equation}
\end{lemma}
\begin{proof}
    Using the definition of $\d S_t$ and dropping the $t$-index in $R_t$ and $Q_t$
    \begin{align}
        [\langle R\d S_t\rangle, \langle Q \d S_t\rangle] =& \frac{1}{N^3}[(R_{12})_{i\mu }(\d B_t^*)_{\mu i}+(R_{21})_{\mu i}(\d B_t)_{i\mu}, (Q_{12})_{j\nu }(\d B_t^*)_{\nu j}+(Q_{21})_{\nu j}(\d B_t)_{j\nu}]\\ 
        =& \frac{1}{N^2}(\langle R_{21}Q_{21}^*\rangle+\langle R_{12}Q_{12}^*\rangle) \d t,
    \end{align}
    where in the above Latin and Greek indices range over $[P]$ and $[N]$ respectively. The bound~\eqref{eqn:cts_martingale_estimate} follows now by Cauchy-Schwarz.
\end{proof}
As usual, we will start with the bounds for observables equal to $I_{\pm}$.
\begin{lemma}
[$I_{\pm}$ martingale estimates] 
\label{lem:martingale_bounds_Ipm}Consider $\Lambda_t,\Lambda_{1,t},\Lambda_{2,t}
\in\mathbb D_{t,\gamma}$, and assume that one- and two-resolvent local laws of Theorem~\ref{thm:local_laws_general} hold at these spectral parameters together with their conjugates for observables $I_{\pm}$. Write $\eta_t:=\eta(\Lambda_t)$ and
$\eta_{i,t}:=\eta(\Lambda_{i,t})$, and set
$\eta_{\min,t}:=\min(\eta_{1,t},\eta_{2,t})$, with
$\eta_{\max,t}$ defined analogously.

\begin{enumerate}[label=\textnormal{(\roman*)}, ref=\roman*]
    \item
    \textbf{One-resolvent $I_{\pm}$.}
\label{lem:martingale_bounds_Ipm:one} For $\tau \in \{+,-\}$
\begin{equation}
    [\d \mathcal{M}_t^{I\tau}, \d \mathcal{M}_{t}^{I\tau}]\lesssim \frac{\d t}{N^2\eta^3_t}.
\end{equation}
\item
    \textbf{Two-resolvent $I_{\pm}$.}
\label{lem:martingale_bounds_Ipm:two} For $\tau,\tau' \in \{+,-\}$
\begin{equation}
    [\d \mathcal{M}_{12,t}^{I\tau,I_{\tau'}}, \d \mathcal{M}_{12,t}^{I\tau,I_{\tau'}}]\lesssim \frac{\d t}{N^2\eta^2_{1,t}\eta^2_{2,t}\eta_{\min,t}}.
\end{equation}
\end{enumerate}
\end{lemma}
\begin{proof}
Starting with part~\eqref{lem:martingale_bounds_Ipm:one}, recall that by Definition~\ref{def:splitting}
\begin{equation}
    \d \mathcal{M}^{I\tau}_{t}: = -\langle G_t \d S G_t I_{\tau}\rangle,
\end{equation}
so by Lemma~\ref{lem:quadratic_variation_estimate} 

\begin{equation}
    [\d \mathcal{M}_t^{I\tau}, \d \mathcal{M}_{t}^{I\tau}]\lesssim \frac{\langle |G_tI_{\tau} G_t|^2\rangle}{N^2}\d t = \frac{\langle G_t^*I_{\tau} G_t^*G_tI_{\tau} G_t\rangle}{N^2}\d t.
\end{equation}
My modified Ward~\eqref{modified_ward}, this is bounded by 
\begin{equation}
    \frac{\langle \Im G_t I_{\tau} \Im G_t I_{\tau}\rangle}{N^2\eta_t^2}\d t\lesssim \frac{\d t}{N^2\eta_t^3},
\end{equation}
where we used the two-resolvent estimate of Lemma~\ref{lem:consequences_laws}. For the proof of part~\eqref{lem:martingale_bounds_Ipm:two}, we recall that
\begin{equation}
    \d \mathcal{M}_{12,t}^{I\tau,I_{\tau'}} = -\langle G_{1,t}\d S_t G_{1,t} I_{\tau} G_{2,t} I_{\tau'} \rangle - \langle G_{1,t} I_{\tau}  G_{2,t}\d S_t G_{2,t} I_{\tau'} \rangle,
\end{equation}
so by Lemma~\ref{lem:consequences_laws}
\begin{align}
    [\d \mathcal{M}_{12,t}^{I\tau,I_{\tau'}},\d \mathcal{M}_{12,t}^{I\tau,I_{\tau'}}] &\lesssim \frac{\langle|G_{1,t} I_{\tau} G_{2,t} I_{\tau'}G_{1,t}+G_{2,t} I_{\tau'}G_{1,t}I_\tau G_{2,t}|^2\rangle}{N^2}\d t \\
    &\lesssim \frac{\langle|G_{1,t} I_{\tau} G_{2,t} I_{\tau'}G_{1,t}|^2\rangle}{N^2}\d t+\frac{\langle|G_{2,t} I_{\tau'}G_{1,t}I_\tau G_{2,t}|^2\rangle}{N^2}\d t.
\end{align}
We focus on the first term; the second can be estimated similarly. By modified Ward 
\begin{align}
    \frac{\langle|G_{1,t} I_{\tau} G_{2,t} I_{\tau'}G_{1,t}|^2\rangle}{N^2} &\leq \frac{\langle \Im G_{1,t} I_{\tau'} G_{2,t}^* I_{\tau}\Im G_{1,t}I_{\tau} G_{2,t} I_{\tau '}\rangle }{N^2\eta^2_{1,t}} \\
    & = \frac{\langle (I_{\tau '}\Im G_{1,t} I_{\tau'})( G_{2,t}^* I_{\tau}\Im G_{1,t}I_{\tau} G_{2,t} )\rangle }{N^2\eta^2_{1,t}}.
\end{align}
Notice that the second bracket in the trace above is positive-semidefinite; therefore, the expression above is bounded by 
\begin{align}
    \frac{\|I_{\tau '}\Im G_{1,t} I_{\tau'}\|\langle  G_{2,t}^* I_{\tau}\Im G_{1,t}I_{\tau} G_{2,t} \rangle }{N^2\eta^2_{1,t}} \leq \frac{\|I_{\tau '}\Im G_{1,t} I_{\tau'}\||\langle  \Im G_{2,t} I_{\tau}\Im G_{1,t}I_{\tau}  \rangle |}{N^2\eta^2_{1,t}\eta_{2,t}},
\end{align}
where we again used modified Ward. Finally, using trivial bound~\eqref{lem:trivial_bound} together with the estimates of Lemma~\ref{lem:consequences_laws}, we get
\begin{equation}
    \frac{\|I_{\tau '}\Im G_{1,t} I_{\tau'}\||\langle  \Im G_{2,t} I_{\tau}\Im G_{1,t}I_{\tau}  \rangle |}{N^2\eta^2_{1,t}\eta_{2,t}} \lesssim \frac{1}{N^2\eta_{1,t}^3\eta_{{2,t}}\eta_{\max,t}}\leq \frac{1}{N^2\eta_{1,t}^2\eta_{{2,t}}^2\eta_{\min,t}}.
\end{equation}
\end{proof}
We next establish the corresponding martingale bounds for regular
observables. In the proof below, we will make use of $|G|$, for which we do not have a priori local laws bounds. Consequently, we will have to bound $|G|$ by an integral of $\Im G$, so we
enlarge the set of spectral parameters on which the local laws
are assumed to hold.
\begin{lemma}
[Regular martingale estimates] 
\label{lem:martingale_bounds_regular}
In the setting of the previous lemma, for $j=1,2$ consider curves 
\begin{equation}
    \Lambda^{u_j}_{j,t}:=\phi_t(\zeta_j +iu_j\operatorname{sgn}(\Im \Lambda_{j,t})) \in \mathbb{D}_t,\qquad u_j\in [0,1],
\end{equation}
where $\phi_t$ is the endpoint parametrization defined in~\eqref{eqn:endpoint_parametrization} and $\zeta_j$ corresponds to $\phi(\zeta_j)= \Lambda_{j,t}$. In addition to the assumptions of Lemma~\ref{lem:martingale_bounds_Ipm},
assume that the local laws of
Theorem~\ref{thm:local_laws_regular} hold at
$\Lambda_t,\Lambda^{u_1}_{1,t},\Lambda^{u_2}_{2,t}$ and their conjugates
for $I_\pm$ and the regular observables under consideration,
including their corresponding re-regularizations\footnote{For a $\Lambda_{i,t}$-regular observable $A$, its
re-regularization at the shifted parameter $\Lambda_{i,t}^{u_i}$
is $(A)^\circ_{\Lambda_{i,t}^{u_i}}$.}, simultaneously for all
$u_1,u_2\in[0,1]$. As usual, regularity is understood with respect to the corresponding spectral parameters.

\begin{enumerate}[label=\textnormal{(\roman*)}, ref=\roman*]
    \item
    \textbf{One-resolvent regular.}
\label{lem:martingale_bounds_regular:one} For regular $A$
\begin{equation}
    [\d \mathcal{M}_t^{A}, \d \mathcal{M}_{t}^{A}]\lesssim \frac{\langle |A|^2\rangle}{N^2\eta_t^2}\d t.
\end{equation}
\item \textbf{Two-resolvent mixed.}
\label{lem:martingale_bounds_regular:mixed} For $\tau \in \{-,+\}$ and regular $A$
\begin{equation}
    [\d \mathcal{M}_{12,t}^{I_{\tau},A}, \d \mathcal{M}_{12,t}^{I_{\tau},A}]\lesssim \frac{\log N\langle |A|^2\rangle}{N\eta_{1,t}\eta_{2,t}\eta_{\min,t}}\d t.
\end{equation}
\item
    \textbf{Two-resolvent regular.}
\label{lem:martingale_bounds_regular:two} For regular $A_1,A_2$
\begin{equation}
    [\d \mathcal{M}_{12,t}^{A_1,A_2},\d \mathcal{M}_{12,t}^{A_1,A_2}]\lesssim \frac{(\log N)^2\langle|A_1|^2\rangle\langle|A_2|^2\rangle}{N\eta_{\min,t}^2} \d t.
\end{equation}
\end{enumerate}
\end{lemma}
\begin{proof}
    Part~\eqref{lem:martingale_bounds_regular:one} is proved analogously to part~\eqref{lem:martingale_bounds_Ipm:one} of Lemma~\eqref{lem:martingale_bounds_Ipm}. For part~\eqref{lem:martingale_bounds_regular:mixed}, repeating the initial covariance estimate from the proof of
part~\eqref{lem:martingale_bounds_Ipm:two} of that lemma gives
\begin{equation}
    [\d \mathcal{M}_{12,t}^{I_{\tau},A},\d \mathcal{M}_{12,t}^{I_{\tau},A}]\lesssim \frac{\langle|G_{1,t} I_{\tau} G_{2,t} AG_{1,t}|^2\rangle}{N^2}\d t+\frac{\langle|G_{2,t} AG_{1,t}I_{\tau} G_{2,t}|^2\rangle}{N^2}\d t,
\end{equation}
Furthermore, the second term above can be estimated similarly as in the proof of Lemma~\eqref{lem:martingale_bounds_Ipm}, so we focus on the first term only. By the Hilbert-Schmidt reduction inequality~\ref{lem:HS_reduction_inequality}
\begin{equation}
    \label{eqn:HS_reduction_inequality}\frac{\langle|G_{1,t} I_{\tau} G_{2,t} AG_{1,t}|^2\rangle}{N^2} \leq \frac{1}{N\eta_{1,t}^2}\langle \Im G_{1,t} I_{\tau} |G_{2,t}^*|I_\tau\rangle\langle\Im G_{1,t} A^*|G_{2,t}| A\rangle.
\end{equation}
The first trace can be estimated by the trivial bound~\ref{lem:trivial_bound} and one-resolvent $I_{\pm}$ estimate of Lemma~\ref{lem:consequences_laws} as
\begin{equation}
    |\langle \Im G_{1,t} I_{\tau} |G_{2,t}^*|I_\tau\rangle| \leq \frac{|\langle \Im G_{1,t}\rangle |}{\eta_{2,t}} \leq \frac{1}{\eta_{2,t}}
\end{equation}
To estimate the second trace, without loss of generality, assume $\Im \Lambda_{2,t}>0$. Writing $\eta_{u_2} = \eta(\Lambda_{1,t}^{u_2})$, by the integral estimate~\ref{integral_estimate} and the fact that $|\partial_{u_2} \Lambda_{1,t}^{u_2}| \lesssim 1$ (Lemma~\ref{lem:endpoint_parametrization})
\begin{equation}
\label{eqn:integral_estimate}
    \langle\Im G_{1,t} A^*|G_{2,t}| A\rangle \lesssim \int_{0}^1\frac{\langle\Im G_{1,t} A^*\Im G_t(\Lambda_{u_2}) A\rangle}{\eta_{u_2}} \d u_2.
\end{equation}
If $A$ is $\Lambda_{1, t}$-regular, the estimate is much simpler, since no re-regularization is needed to estimate the integral above; we therefore only consider the case when $A$ is $\Lambda_{2, t}$-regular. Write $A_{u_2}:=(A)^\circ_{\Lambda_{2,t}^{u_2}}$.
By Lemma~\ref{lem:endpoint_parametrization},
$\|\partial_{u_2}M_t(\Lambda_{2,t}^{u_2})\|\lesssim1$,
which, together with Definition~\ref{def:regular_observables},
Proposition~\ref{prop:bulk} and Cauchy--Schwarz, gives
\begin{equation}
    A-A_{u_2} = O(u_2)\langle|A|^2\rangle ^{1/2}I_{P},
\end{equation}
where $I_{P}$ is embedded into the top right block of $\C^{(P+N)\times(P+N)}$. By triangle inequality, for $u_2\in [0,1]$ we can thus decompose
\begin{align}
    \langle\Im G_{1,t} A^*\Im G_t(\Lambda_{2,t}^{u_2}) A\rangle &\lesssim |\langle\Im G_{1,t} A_{u_2}^*\Im G_t(\Lambda_{2,t}^{u_2}) A_{u_2}\rangle| + u_2\langle|A|^2\rangle ^{1/2}|\langle\Im G_{1,t} I_P \Im G_t(\Lambda_{2,t}^{u_2}) A_{u_2}\rangle| \\
    &+u_2\langle|A|^2\rangle ^{1/2}|\langle\Im G_{1,t} A_{u_2}^*\Im G_t(\Lambda_{2,t}^{u_2}) I_P\rangle| + u^2_2\langle|A|^2\rangle|\langle\Im G_{1,t} I_P \Im G_t(\Lambda_{2,t}^{u_2}) I_P\rangle|.
\end{align}
We now estimate each term in the above separately. Using the two-resolvent regular estimate of Lemma~\ref{lem:consequences_laws}, together with the fact that $\langle|A_{u_2}|^2\rangle^{1/2}\lesssim \langle|A|^2\rangle^{1/2}$ as given by Lemma~\ref{lem:regularization_is_bounded}, we bound the first term by
\begin{equation}
    |\langle\Im G_{1,t} A_{u_2}^*\Im G_t(\Lambda_{2,t}^{u_2}) A_{u_2}\rangle| \lesssim \langle|A|^2\rangle.
\end{equation}
Similarly, using the mixed two-resolvent estimate of Lemma~\ref{lem:consequences_laws} and the fact that $I_p = \frac{1}{2}(I_+ + I_-)$, we bound the cross-terms by
\begin{equation}
    u_2\langle|A|^2\rangle ^{1/2}|\langle\Im G_{1,t} I_P \Im G_t(\Lambda_{2,t}^{u_2}) A_{u_2}\rangle|,u_2\langle|A|^2\rangle ^{1/2}|\langle\Im G_{1,t} A_{u_2}^*\Im G_t(\Lambda_{2,t}^{u_2}) I_P\rangle|\lesssim \frac{u_2N^{\xi}\langle|A|^2\rangle}{\sqrt{N\eta_{1,t}\eta_{u_2}}},
\end{equation}
where
$0<\xi\leq\gamma/100$ is the exponent with which the local laws are assumed to hold. Finally, the last term is bounded by the two-resolvent $I_{\pm}$ estimate of Lemma~\ref{lem:consequences_laws}, giving 
\begin{equation}
    u^2_2\langle|A|^2\rangle|\langle\Im G_{1,t} I_P \Im G_t(\Lambda_{2,t}^{u_2}) I_P\rangle|\lesssim \frac{u_2^2 \langle|A|^2\rangle}{\max(\eta_{1,t},\eta_{u_2})}\leq \frac{u_2^2 \langle|A|^2\rangle}{\eta_{u_2}}.
\end{equation}
Plugging back the estimates into~\eqref{eqn:integral_estimate} gives
\begin{equation}
    \langle\Im G_{1,t} A^*|G_{2,t}| A\rangle\lesssim \langle|A|^2\rangle\int_{0}^1 \left(1+\frac{u_2N^{\xi}}{\sqrt{N\eta_{1,t}\eta_{u_2}}}+\frac{u_2^2}{\eta_{u_2}}\right) \frac{\d u_2}{\eta_{u_2}} \\
    \lesssim \langle|A|^2\rangle\int_{0}^1 \left(1+\frac{u_2^2}{\eta_{u_2}}\right) \frac{\d u_2}{\eta_{u_2}},
\end{equation}
where in the inequality we absorbed the middle term into the other two, using $\sqrt{N\eta_{1,t}}\gg N^{\xi}$. By Lemma~\ref{lem:endpoint_parametrization}
\begin{equation}
    \eta_{u_2}-\eta_{2,t}\geq 0.99 u_2 \implies \eta_{u_2} \gtrsim N^{-1}+u_2
\end{equation}
which allows us to bound
\begin{equation}
    \langle|A|^2\rangle\int_{0}^1 \left(1+\frac{u_2^2}{\eta_{u_2}}\right) \frac{\d u_2}{\eta_{u_2}} \lesssim  \langle|A|^2\rangle\int_{0}^1 \left(1+\frac{u_2^2}{N^{-1}+u_2}\right) \frac{\d u_2}{N^{-1}+u_2}\lesssim \log N\langle|A|^2\rangle.
\end{equation}
Plugging the trace estimates back into~\eqref{eqn:HS_reduction_inequality}, we finally get  
\begin{equation}
    \frac{\langle|G_{1,t} I_{\tau} G_{2,t} AG_{1,t}|^2\rangle}{N^2} \lesssim\frac{\log N\langle |A|^2\rangle}{N\eta_{1,t}^2\eta_{2,t}} \leq \frac{\log N\langle |A|^2\rangle}{N\eta_{1,t}\eta_{2,t}\eta_{\min,t}},
\end{equation}
which finishes the proof of part~\eqref{lem:martingale_bounds_regular:mixed}. Part~\eqref{lem:martingale_bounds_regular:two} is proved similarly, the main difference being that both traces in the analogue of~\ref{eqn:HS_reduction_inequality} are bounded using the integral estimate.
\end{proof}
\paragraph{Estimates of Forcing Terms}  As in the above, we first estimate the terms for the $I_{\pm}$ system.
\begin{lemma}
[$I_{\pm}$ forcing estimates] 
\label{lem:forcing_bounds_Ipm} Under the assumption of Lemma~\ref{lem:martingale_bounds_Ipm}, we have:

\begin{enumerate}[label=\textnormal{(\roman*)}, ref=\roman*]
    \item
    \textbf{One-resolvent $I_{\pm}$.}
\label{lem:forcing_bounds_Ipm:one} For $\tau \in \{+,-\}$
\begin{equation}
    |F_t^{I_{\tau}}|\lesssim \frac{1}{N\eta_t^2}.
\end{equation}
\item
    \textbf{Two-resolvent $I_{\pm}$.}
\label{lem:forcing_bounds_Ipm:two} For $\tau,\tau' \in \{+,-\}$
\begin{equation}
    |F_{12,t}^{I_{\tau},I_{\tau'}}|\lesssim \frac{N^{\xi_1}}{N\eta_{1,t}\eta_{2,t}\eta_{\min ,t}},
\end{equation}
where $0<\xi_1\leq \gamma/100$ is the exponent with which the one-resolvent local law~\eqref{eqn:general_one_local_law} for $I_{\pm}$ is assumed to hold. 
\end{enumerate}
\end{lemma}
\begin{proof}
    For part~\eqref{lem:forcing_bounds_Ipm:one}, recall that by Definition~\ref{def:splitting} 
    \begin{equation}
        F_{t}^{I_\tau} = \frac{1}{2} D_{t}^{I_+,I_{\tau}} U_t^{I_+}-\frac{1}{2} D_{t}^{I_-,I_{\tau}} U_t^{I_-}.
    \end{equation}
    If $0<\xi_2<\gamma/100$ is the exponent with which the two-resolvent local law~\eqref{eqn:general_two_local_law} for $I_{\pm}$ is assumed to hold, then directly from the estimates of local laws  
    \begin{equation}
        |F_{t}^{I_\tau}|\lesssim \frac{N^{\xi_2}}{N\eta_t^2}\cdot\frac{N^{\xi_1}}{N\eta_{t}} \leq \frac{1}{N\eta_t^2}. 
    \end{equation} 
    For part~\eqref{lem:forcing_bounds_Ipm:two}, we similarly recall
    \begin{align}
        \label{eqn:forcing_two_Ipm}F_{12,t}^{I_\tau,I_{\tau'}}=&\frac{1}{2} U_{1,t}^{I_+} \langle  G_{1,t}I_+G_{1,t}I_{\tau} G_{2,t} I_{\tau'}\rangle-\frac{1}{2} U_{1,t}^{I_-} \langle  G_{1,t}I_-G_{1,t}I_{\tau} G_{2,t} I_{\tau'}\rangle \\ 
    +& \frac{1}{2} U_{2,t}^{I_+} \langle G_{1,t}I_{\tau} G_{2,t} I_+ G_{2,t}  I_{\tau'}\rangle-\frac{1}{2} U_{2,t}^{I_-} \langle G_{1,t}I_{\tau} G_{2,t} I_- G_{2,t}  I_{\tau'}\rangle \\
    +& \frac{1}{2} D_{12,t}^{I_{\tau},I_+}D_{12,t}^{I_+,I_{\tau'}}-\frac{1}{2} D_{12,t}^{I_{\tau},I_-}D_{12,t}^{I_-,I_{\tau'}},
    \end{align}
    where, as in the one-resolvent case, the last two terms can be bounded in absolute value directly using the local laws as
    \begin{equation}
        \lesssim \left(\frac{N^{\xi_2}}{N \eta_{1,t}\eta_{2,t}}\right)^2\leq \frac{1}{N\eta_{1,t}\eta_{2,t}\eta_{\min,t}}.
    \end{equation}
For the remaining four terms in~\eqref{eqn:forcing_two_Ipm}, the local laws give
\begin{equation}
    \left|\frac{1}{2} U_{1,t}^{I_+} \langle  G_{1,t}I_+G_{1,t}I_{\tau} G_{2,t} I_{\tau'}\rangle\right|\lesssim \frac{N^{\xi_1}}{N\eta_{1,t}}|\langle  G_{1,t}I_+G_{1,t}I_{\tau} G_{2,t} I_{\tau'}\rangle|,
\end{equation}
with a similar bound for the other three. Using Cauchy-Schwarz, we then estimate
\begin{equation}
    |\langle  G_{1,t}I_+G_{1,t}I_{\tau} G_{2,t} I_{\tau'}\rangle| \leq \langle|G_{1,t}I_+|^2\rangle^{1/2}\langle|G_{1,t}I_{\tau} G_{2,t} I_{\tau'}|^2\rangle^{1/2},
\end{equation}
where by modified Ward~\ref{modified_ward} and Lemma~\ref{lem:consequences_laws} 
\begin{equation}
\langle|G_{1,t}I_+|^2\rangle^{1/2} = \langle G_{1,t}^*G_{1,t}\rangle^{1/2} \lesssim\frac{1}{\sqrt{\eta_{1,t}}},
\end{equation}
together with 
\begin{align}
    \langle|G_{1,t}I_{\tau} G_{2,t} I_{\tau'}|^2\rangle^{1/2}&= \langle G_{2,t}^*I_{\tau} G_{1,t}^*G_{1,t}I_{\tau} G_{2,t}\rangle\\ &\leq \frac{1}{\sqrt{\eta_{1,t}\eta_{2,t}}}|\langle \Im G_{2,t}I_{\tau} \Im G_{1,t}I_{\tau} \rangle|^{1/2} \\ &\lesssim \frac{1}{\sqrt{\eta_{1,t}\eta_{2,t}\eta_{\max,t}}}.
\end{align}
We thus have 
\begin{equation}
    \left|\frac{1}{2} U_{1,t}^{I_+} \langle  G_{1,t}I_+G_{1,t}I_{\tau} G_{2,t} I_{\tau'}\rangle\right| \lesssim \frac{N^{\xi_1}}{N\eta_{1,t}^{2}\eta_{2,t}^{1/2}\eta_{\max,t}^{1/2}}  \leq \frac{N^{\xi_1}}{N\eta_{1,t}\eta_{2,t}\eta_{\min,t}},
\end{equation}
with the same estimate for the remaining three terms, which proves part~\eqref{lem:forcing_bounds_Ipm:two}.
\end{proof}
We next establish the corresponding forcing estimates for regular
observables. 
\begin{lemma}
[Regular forcing estimates] 
\label{lem:forcing_bounds_regular}
Under the assumptions of Lemma~\ref{lem:martingale_bounds_regular}, with $0<\xi,\xi_{\operatorname{mix}}\leq \gamma/100$ being the exponents with which the corresponding estimates of Theorem~\ref{thm:local_laws_general} and~\eqref{eqn:regular_local_law_mixed} in Theorem~\ref{thm:local_laws_regular} respectively are assumed to hold, we have:

\begin{enumerate}[label=\textnormal{(\roman*)}, ref=\roman*]
    \item
    \textbf{One-resolvent regular.}
\label{lem:forcing_bounds_regular:one} For regular $A$
\begin{equation}
    |F_{t}^A|\lesssim \frac{N^{\xi}\langle |A|^2\rangle^{1/2}}{N\eta_t^{3/2}}.
\end{equation}
\item \textbf{Two-resolvent mixed.}
\label{lem:forcing_bounds_regular:mixed} For $\tau \in \{-,+\}$ and regular $A$
\begin{equation}
    |F_{12,t}^{I_{\tau},A}|\lesssim \frac{ \langle |A|^2\rangle^{1/2}}{\sqrt{N\eta_{1,t}\eta_{2,t}}\eta_{\min,t}}.
\end{equation}
\item
    \textbf{Two-resolvent regular.}
\label{lem:forcing_bounds_regular:two} For regular $A_1,A_2$
\begin{equation}
    |F_{12,t}^{A_1,A_2}|\lesssim \frac{N^{\xi_{\operatorname{mix}}}\langle|A_1|^2\rangle^{1/2}\langle|A_2|^2\rangle^{1/2}}{\sqrt{N}\eta_{\min,t}^{3/2}}.
\end{equation}
\end{enumerate}
\end{lemma}
\begin{proof}
    For part~\eqref{lem:forcing_bounds_regular:one}, Definition~\ref{def:splitting} gives
    \begin{align}
        \label{eqn:forcing_regular_one}F_t^A:&=\frac{1}{2}  \langle M_{t}^{I_+}A\rangle U_t^{I_+}-\frac{1}{2}  \langle M_{t}^{I_-}A\rangle U_t^{I_-} \\
        &+\frac{1}{2} D_{t}^{I_+,A} U_t^{I_+}-\frac{1}{2} D_{t}^{I_-,A} U_t^{I_-}.
    \end{align}
By Corollary~\ref{cor:MDE_trace_symmetry} $\langle M_{t}^{I_\pm}A\rangle =\langle M_{t}^{A}I_{\pm}\rangle $, so by  Proposition~\ref{prop:bulk} and the bounds of Theorem~\ref{thm:local_laws_general}, the absolute value of the first two terms on the right-hand side above is bounded by 
\begin{equation}
    \lesssim \frac{N^{\xi}\langle|A|^2\rangle^{1/2}}{N\eta_t}\lesssim \frac{N^{\xi}\langle|A|^2\rangle^{1/2}}{N\eta_t^{3/2}}.
\end{equation}
The last two terms in~\eqref{eqn:forcing_regular_one} are estimated similarly as in the proof of Lemma~\ref{lem:forcing_bounds_Ipm}, part~\eqref{lem:forcing_bounds_Ipm:one}. For part~\eqref{lem:forcing_bounds_regular:mixed}, the forcing term is given by 
\begin{align}
    F_{12,t}^{I_\tau,A}=&\frac{1}{2}\langle M_{12,t}^{I_+}A\rangle D_{12,t}^{I_\tau,I_+}-\frac{1}{2}\langle M_{12,t}^{I_-}A\rangle D_{12,t}^{I_\tau,I_-} \\
    +&\frac{1}{2} U_{1,t}^{I_+} \langle  G_{1,t}I_+G_{1,t}I_\tau G_{2,t} A\rangle-\frac{1}{2} U_{1,t}^{I_-} \langle  G_{1,t}I_-G_{1,t}I_\tau G_{2,t} A\rangle \\
    +& \frac{1}{2} U_{2,t}^{I_+} \langle G_{1,t}I_\tau G_{2,t} I_+ G_{2,t}  A\rangle-\frac{1}{2} U_{2,t}^{I_-} \langle G_{1,t}I_\tau G_{2,t} I_- G_{2,t}  A\rangle \\
    +& \frac{1}{2} D_{12,t}^{I_\tau,I_+}D_{12,t}^{I_+,A}-\frac{1}{2} D_{12,t}^{I_\tau,I_-}D_{12,t}^{I_-,A},
\end{align}
where the first two terms on the right-hand side are estimated similarly as for part~\eqref{lem:forcing_bounds_regular:one} and the last two terms are estimated directly from the local laws, as in the proof of Lemma~\ref{lem:forcing_bounds_Ipm} part~\eqref{lem:forcing_bounds_Ipm:two}. For the remaining terms, by the estimates of local laws
\begin{equation}
    \left|\frac{1}{2} U_{1,t}^{I_+} \langle  G_{1,t}I_+G_{1,t}I_\tau G_{2,t} A\rangle\right| \lesssim \frac{N^{\xi}}{N\eta_{1,t}}|\langle  G_{1,t}I_+G_{1,t}I_\tau G_{2,t} A\rangle|,
\end{equation}
and similarly for the other three terms. Using the trace reduction inequality (Lemma~\ref{trace_reduction_inequality}), we bound 
\begin{equation}
    |\langle  G_{1,t}I_+G_{1,t}I_\tau G_{2,t} A\rangle|\leq \frac{1}{\eta_{1,t}}|\langle \Im  G_{1,t} I_{\tau} |G_{2,t}^*|I_{\tau}\rangle|^{1/2}|\langle \Im G_{1,t}A^*|G_{2,t}|A\rangle|^{1/2},
\end{equation}
where, as we already estimated in the proof of Lemma~\ref{lem:martingale_bounds_regular}
\begin{equation}
    |\langle \Im  G_{1,t} I_{\tau} |G_{2,t}^*|I_{\tau}\rangle|^{1/2}\lesssim \frac{1}{\sqrt{\eta_{2,t}}},\qquad |\langle \Im G_{1,t}A^*|G_{2,t}|A\rangle|^{1/2}\lesssim \sqrt{\log N}\langle|A|^2\rangle^{1/2}.
\end{equation}
We thus have, for $N$ large enough
\begin{equation}
    \left|\frac{1}{2} U_{1,t}^{I_+} \langle  G_{1,t}I_+G_{1,t}I_\tau G_{2,t} A\rangle\right| \lesssim
    \frac{N^\xi\sqrt{\log N}\langle|A|^2\rangle^{1/2}}
    {N\eta_{1,t}^2\sqrt{\eta_{2,t}}}
    \lesssim
    \frac{\langle|A|^2\rangle^{1/2}}
    {\sqrt{N\eta_{1,t}\eta_{2,t}}\eta_{\min,t}},
\end{equation}
with the same bound for the other three similar terms, which finishes the proof of part~\eqref{lem:forcing_bounds_regular:mixed}. Part~\eqref{lem:forcing_bounds_regular:two} follows by the same
argument, now estimating both factors in the trace reduction
inequality by the regular-observable bounds.
\end{proof}
\subsection{Proof of Zig Propagation}
In this subsection, we combine the previously obtained estimates and use them to prove that the stochastic domination estimates from Theorems~\ref{thm:local_laws_general} and~\ref{thm:local_laws_regular} are
preserved along the zig flow. As explained in the introduction to this section, we first prove Proposition~\ref{prop:zig} for observables $I_{\pm}$.
\begin{lemma}[Zig propagation for $I_{\pm}$]
\label{lem:zig_propagation_regular}Fix $0<\gamma_1<\gamma_0 <1$, and tolerance exponents 
\begin{equation}
    0<2\xi_1<\xi_{2}<\gamma_{1}/100.
\end{equation}
Suppose that, with very high probability, the one- and two-resolvent local laws of Theorem~\ref{thm:local_laws_general} hold at time $t_0$ with tolerances $\xi_1/2$ and $\xi_2/2$ respectively, uniformly in observables $I_{\pm}$ and spectral parameters in $\mathbb{D}_{t_0}$. Then, with very high probability, the same local laws hold with tolerances $\xi_1$ and $\xi_2$, respectively, uniformly in observables $I_{\pm}$, times $t\in [t_0,T]$ and spectral parameters in $\Theta_{t_0,t}(\mathbb{D}_{t_0,\gamma_0})\cap\mathbb{D}_{t,\gamma_1}$.
\end{lemma}
\begin{proof}
    Fix a final time $t_1\in [t_0,T]$ and spectral parameters $\Lambda_{1,t_0},\Lambda_{2,t_0} \in \mathbb{D}_t$, whose trajectories along the characteristic flow satisfy $\Lambda_{1,t_1},\Lambda_{2,t_1}\in \mathbb{D}_{t_1,\gamma_1}$. We prove the estimates for this fixed choice, with all probability bounds uniform in time and spectral parameters. Recall that
    \begin{equation}
        \mathbf{U}_{t}(\Lambda)=\begin{pmatrix}
         U_{t}^{I_+}(\Lambda) \\
         U_{t}^{I_-}(\Lambda)
     \end{pmatrix},\qquad\mathbf{D}_{t}(\Lambda_1,\Lambda_2) = \begin{pmatrix}
        D_{t}^{I_+,I_+}(\Lambda_1,\Lambda_2) & D_{t}^{I_+,I_-}(\Lambda_1,\Lambda_2) \\
        D_{t}^{I_-,I_+}(\Lambda_1,\Lambda_2) & D_{t}^{I_-,I_-}(\Lambda_1,\Lambda_2)
    \end{pmatrix},
    \end{equation}
    and denote for $i,j \in \{1,2,1^*,2^*\}$
    \begin{equation}
        \mathbf{U}_{i,t}:=\mathbf{U}_{t}(\Lambda_{i,t}), \qquad \mathbf{D}_{ij,t}:=\mathbf{D}_{t}(\Lambda_{i,t},\Lambda_{j,t}),
    \end{equation}
     where a starred index indicates that the corresponding spectral parameter is replaced by its Hermitian conjugate. Writing $\eta_{i,t}: =\eta(\Lambda_{i,t})$, define now the stopping times 
    \begin{equation}
        \tau_{1}:= \inf \left\{t\in [t_0,t_1]: \max_{i\in \{1,2,1^*,2^*\}} \|\mathbf{U}_{i,t}\|_{\infty}>\frac{N^{\xi_1}}{N\eta_{i,t}}  \right\}\land t_1
    \end{equation}
    and 
    \begin{equation}
        \tau_{2}:= \inf \left\{t\in [t_0,t_1]: \max_{i,j\in \{1,2,1^*,2^*\}} \|\mathbf{D}_{ij,t}\|_{\infty}>\frac{N^{\xi_2}}{N\eta_{i,t}\eta_{j,t}}  \right\}\land t_1,
    \end{equation}
    and set $\tau: = \tau_1\land \tau_2$. Restricting to the very high probability event on which the initial bounds hold with tolerances $\xi_1/2$ and $\xi_2/2$, we have $\tau>t_0$ by continuity. We now show that $\tau=t_1$ with very high probability. By Lemma~\ref{lem:Ipm_propagators} and triangle inequality, for $t\in [t_0,\tau]$ and $i\in\{1,2,1^*,2^*\}$ we can bound
    \begin{equation}
        \left\|\mathbf{U}_{i,t}\right\|_{\infty} \leq \left\|\mathcal{U}_{t_0,t}[\mathbf{U}_{i,t_0}]\right\|_{\infty} +  \left\|\int_{t_0}^t \mathcal{U}_{u,t}[\mathbf{F}_{i,u}] \d u\right\|_{\infty}+ \left\|\int_{t_0}^t \mathcal{U}_{u,t}[\d\bm{\mathcal{M}}_{i,u}]\right\|_{\infty}.
    \end{equation}
    We now estimate each term above separately. By Corollary~\ref{cor:propagator_bounds} and the initial bounds 
    \begin{equation}
        \left\|\mathcal{U}_{t_0,t}[\mathbf{U}_{i,t_0}]\right\|_{\infty}\lesssim \frac{\eta_{i,t_0}}{\eta_{i,t}}\cdot\frac{N^{\xi_1/2}}{N\eta_{i,t_0}}=\frac{N^{\xi_1/2}}{N\eta_{i,t}}.
    \end{equation}
    By the same corollary, initial bounds and Lemma~\ref{lem:forcing_bounds_Ipm} part~\eqref{lem:forcing_bounds_Ipm:one}, we bound the forcing contribution as
    \begin{align}
        \left\|\int_{t_0}^t \mathcal{U}_{u,t}[\mathbf{F}_{i,u}] \d u\right\|_{\infty}&\lesssim \int_{t_0}^t \left\|\mathcal{U}_{u,t}[\mathbf{F}_{i,u}]\right\|_{\infty} \d u \lesssim \int_{t_0}^t\frac{\eta_{i,u}}{\eta_{i,t}}\frac{\d u}{N\eta_{i,u}^2}  \\ &\lesssim \frac{1}{N\eta_{i,t}}\int_{t_0}^t\frac{\d u}{\eta_{i,u}} 
        \lesssim \frac{\log N }{N\eta_{i,t}}\leq \frac{N^{\xi_1/2}}{N\eta_{i,t}},
    \end{align}
    where we used that $(-\dot{\eta}_{i,u})\sim 1$ as given by Proposition~\ref{prop:bulk}. Finally, for the martingale contribution, by the Burkholder-Davis-Gundy (BKG) inequality, we estimate 
    \begin{align}
        \sup_{s\in [t_0,t]}\left\|\int_{t_0}^s \mathcal{U}_{u,t}[\d\bm{\mathcal{M}}_{i,u}]\right\|_{\infty}\lesssim \max_{a=1,2} \left(\int_{t_0}^{t} [(\mathcal{U}_{u,t}[\d\bm{\mathcal{M}}_{i,u}])_a,(\mathcal{U}_{u,t}[\d\bm{\mathcal{M}}_{i,u}])_a] \right)^{1/2}
    \end{align}
    with very high probability. By the Kunita–Watanabe inequality, initial bounds, and the estimates of Corollary~\ref{cor:propagator_bounds} together with Lemma~\ref{lem:martingale_bounds_Ipm} part~\eqref{lem:martingale_bounds_Ipm:one}, we get
    \begin{align}
        \max_{a=1,2}& \left(\int_{t_0}^{t} [(\mathcal{U}_{u,t}[\d\bm{\mathcal{M}}_{i,u}])_a,(\mathcal{U}_{u,t}[\d\bm{\mathcal{M}}_{i,u}])_a] \right)^{1/2} \lesssim \max_{a=1,2}\left(\int_{t_0}^{t} \frac{\eta_{i,u}^2}{\eta_{i,t }^2} [(\d\bm{\mathcal{M}}_{i,u})_a,(\d\bm{\mathcal{M}}_{i,u})_a]\right)^{1/2}\\& \lesssim \left(\int_{t_0}^{t} \frac{\eta_{i,u}^2}{\eta_{i,t }^2} \frac{\d u}{N^2 \eta_{i,u}^3}\right)^{1/2} \lesssim \frac{1}{N\eta_{i,t}}\left(\int_{t_0}^{t} \frac{\d u}{ \eta_{i,u}}\right)^{1/2} \lesssim \frac{\sqrt{\log N}}{N\eta_{i,t}} \leq \frac{N^{\xi_1/2}}{N\eta_{i,t}}.
    \end{align}
    Combining the estimates, we thus conclude that for all $t\in [t_0,\tau]$
    \begin{equation}
        \label{eqn:zig_proof_single}\left\|\mathbf{U}_{i,t}\right\|_{\infty} \lesssim \frac{N^{\xi_1/2}}{N\eta_{i,t}}
    \end{equation}
    with very high probability. 
    
    For the two-resolvent error, Lemma~\ref{lem:Ipm_propagators} similarly gives for $i,j \in\{1,2,1^*,2^*\}$ and $t\in [t_0,\tau]$
    \begin{equation}
        \|\mathbf{D}_{ij,t}\|_{\infty} \leq \|\mathcal{P}_{t_),t}[\mathbf{D}_{ij,t}]\|_{\infty} +  \left\|\int_{t_0}^t \mathcal{P}_{u,t}[\mathbf{F}_{ij,u}] \d u\right\|_{\infty}+ \left\|\int_{t_0}^t \mathcal{P}_{u,t}[\d\bm{\mathcal{M}}_{ij,u}]\right\|_{\infty}.
    \end{equation}
    Using the two-resolvent counterparts of the results used above, we have very high probability bounds 
    \begin{equation}
        \|\mathcal{P}_{t_0,t}[\mathbf{D}_{ij,t}]\|_{\infty} \lesssim \frac{N^{\xi_2/2}}{N\eta_{1,t}},
    \end{equation}
    together with 
    \begin{align}
        \left\|\int_{t_0}^t \mathcal{P}_{u,t}[\mathbf{F}_{ij,u}] \d u\right\|_{\infty} &\lesssim \int_{t_0}^t \frac{\eta_{i,u}\eta_{j,u}}{\eta_{i,t}\eta_{j,t}} \frac{N^{\xi_1}}{N\eta_{i,u}\eta_{j,u}\min(\eta_{i,u},\eta_{j,u})}\d u \\
        &\lesssim \frac{N^{\xi_1}}{N\eta_{i,t}\eta_{j,t}}\int_{t_0}^t  \frac{\d u}{\min(\eta_{i,u},\eta_{j,u})} \\
        & \lesssim \frac{N^{\xi_1}\log N}{N\eta_{i,t}\eta_{j,t}},
    \end{align}
    and 
    \begin{align}
        \left\|\int_{t_0}^t \mathcal{P}_{u,t}[\d\bm{\mathcal{M}}_{ij,u}]\right\|_{\infty}&\lesssim \left(\int_{t_0}^t \frac{\eta_{i,u}^2\eta_{j,u}^2}{\eta_{i,t}^2\eta_{j,t}^2} \frac{\d u}{N^2\eta_{i,u}^2\eta_{j,u}^2\min(\eta_{i,u},\eta_{j,u})}\right)^{1/2} \\
        &\lesssim \frac{1}{N\eta_{i,t}\eta_{j,t}}\left(\int_{t_0}^t  \frac{\d u}{\min(\eta_{i,u},\eta_{j,u})}\right)^{1/2}\lesssim \frac{\sqrt{\log N}}{N\eta_{i,t}\eta_{j,t}}.
    \end{align}
    In the end, we have that with very high probability 
    \begin{equation}
        \|\mathbf{D}_{ij,t}\|_{\infty}\lesssim \frac{N^{\xi_2/2}+N^{\xi_1}\log N}{N\eta_{i,t}\eta_{j,t}} \lesssim \frac{N^{3\xi_2/4}}{N\eta_{i,t}\eta_{j,t}}.
    \end{equation}
    Together with~\eqref{eqn:zig_proof_single}, this bound implies by continuity and the definition of $\tau$ that $\tau=t_1$ with very high probability. The proof is now complete.
\end{proof} 
As usual, we next consider the case of regular observables.
\begin{lemma}[Zig propagation for regular observables]
\label{lem:zig_propagation_Ipm} As in the preceding lemma, fix $t_0\in[0,T)$, $0<\gamma_1<\gamma_0<1$, and tolerance exponents
\begin{equation}
    0<4\xi_1<2\xi_{\mathrm{mix}}<\xi_2<\gamma_1/100.
\end{equation}
Suppose that, with very high probability, the one-resolvent regular, mixed two-resolvent, and fully regular two-resolvent estimates of Theorem~\ref{thm:local_laws_regular} hold at time $t_0$ with tolerance exponents $\xi_1/2$, $\xi_{\mathrm{mix}}/2$, and $\xi_2/2$, respectively, uniformly in the corresponding regular observables, the choices $I_{\pm}$ in the mixed case, and spectral parameters in $\mathbb{D}_{t_0,\gamma_0}$.

Suppose additionally, as follows from the preceding lemma, that the estimates of Theorem~\ref{thm:local_laws_general} hold with very high probability with tolerance $\xi<\xi_1$, uniformly in observables $I_{\pm}$, times $t\in[t_0,T]$, and spectral parameters in
\begin{equation}
    \Theta_{t_0,t}(\mathbb{D}_{t_0,\gamma_0})\cap\mathbb{D}_{t,\gamma_1}.
\end{equation}
Then, with very high probability, the same regular local laws hold with tolerances $\xi_1$, $\xi_{\mathrm{mix}}$, and $\xi_2$, respectively, uniformly in the corresponding observables, times $t\in[t_0,T]$, and spectral parameters in the domains above.
\end{lemma}
The proof of Lemma~\ref{lem:zig_propagation_regular} is almost identical to the proof of Lemma~\ref{lem:zig_propagation_Ipm}. We use the corresponding regular versions of the propagator, forcing, and martingale estimates. Additionally, we include the vertical lifts (as defined in Lemma~\ref{lem:martingale_bounds_regular}) of the spectral parameters in the definition of the stopping times, which we can afford by a standard grid argument and the Lipschitz property of the resolvent. Using the $I_{\pm}$ bounds established above and the separation between the tolerance exponents, we improve the stopping bounds as before, which finishes the proof.

By Lemma~\ref{lem:zig_propagation_Ipm} and~\ref{lem:zig_propagation_regular}, we can propagate the local laws of Theorems~\ref{thm:local_laws_general} and~\ref{thm:local_laws_regular} for $I_{\pm}$ and regular observables. To finish the proof of Proposition~\ref{prop:zig}, we need to show that it implies zig propagation for arbitrary general observables too. This follows immediately the following result.
\begin{lemma}
\label{lem:Ipm_regular_is_enough}
    If the local laws of Theorems~\ref{thm:local_laws_general} and~\ref{thm:local_laws_regular} are satisfied for $I_{\pm}$ and the corresponding regular observables, then they hold for all deterministic observables satisfying the assumptions of the respective theorem. 
\end{lemma}
\begin{proof} The idea is to split general observables in the corresponding local laws into regular and $I_{\pm}$ parts. For example, for the one-resolvent local law~\eqref{eqn:general_one_local_law}, we can decompose the observable $B=B^\circ + B^{\Delta}$, where $B_{\circ}=(B)_{\Lambda}^\circ$ is the $\Lambda$-regularization of $B$ and the remainder is given by
\begin{equation}
    B^\Delta = \frac{1}{2}\left(\frac{\langle\Im \Gamma(\Lambda) B_{11}\rangle}{\langle \Im \Gamma(\Lambda)\rangle}  +\langle B_{22}\rangle\right)I_{+}+\frac{1}{2}\left(\frac{\langle\Im \Gamma(\Lambda) B_{11}\rangle}{\langle \Im \Gamma(\Lambda)\rangle}  -\langle B_{22}\rangle\right)I_{-}.
\end{equation}
    By Lemma~\ref{prop:bulk} and Cauchy-Schwarz, both brackets above stay $O(\langle|B|^2\rangle^{1/2})$, therefore triangle inequality gives 
    \begin{align}
    |\langle (G(\Lambda) - M(\Lambda))B\rangle| &\leq |\langle (G(\Lambda) - M(\Lambda))B^{\circ}\rangle| + O(\langle|B|^2\rangle^{1/2})|\langle (G(\Lambda) - M(\Lambda))I_+\rangle| \\
    &+O(\langle|B|^2\rangle^{1/2})|\langle (G(\Lambda) - M(\Lambda))I_-\rangle|,
    \end{align}
    which, by our assumptions and the fact that $\langle|B^\circ|^2\rangle^{1/2}\lesssim\langle|B|^2\rangle^{1/2}$ (Lemma~\ref{lem:regularization_is_bounded}), implies 
    \begin{equation}
        |\langle (G(\Lambda) - M(\Lambda))B\rangle| \prec \frac{\langle|B|^2\rangle}{N\eta(\Lambda)}.
\end{equation}
The implications for two resolvent general and mixed regular local laws are proved similarly, using bilinearity in resolvent chains and deterministic approximations.
\end{proof}

\section{Proof of Local Laws}
\label{sec:local_laws_ETH_proof}
In this section, we complete the zig-zag strategy and prove the local laws given by Theorems~\ref{thm:local_laws_general} and~\ref{thm:local_laws_regular}. We first state the zag step, which transfers the estimates backwards along the covariance-preserving flow~\eqref{eqn:zag_flow}, with the spectral parameters held fixed. We then match the zig and zag steps and combine them with the global laws to obtain the estimates down to $\eta=N^{-1+\gamma}$ for arbitrary $\gamma>0$.
\subsection{Zag Step}
Fix $t_0\in [0,T]$ and consider a $t_0$-admissible ensemble $\tilde Y$, as given by Definition~\ref{def:t-admissible_ensemble}. Consider the zag flow starting at $\tilde{Y}$
\begin{equation}
    \mathrm dY_s
=-\frac{1}{2} Y_s\mathrm ds
+\frac{1}{\sqrt N}\Sigma_{t_0}^{1/2}\mathrm dB_s,
\quad
 Y_{s=0}=\tilde{Y},\quad s\in [0,S]
\end{equation}
where, as usual, $\d B_s$ is a matrix of iid. complex standard Brownian motions. From Definition~\ref{def:t-admissible_ensemble}, it is clear that $Y_s$ remains $t_0$-admissible with original $\theta$ in $Y$ replaced by $e^{-s}\theta$.
\begin{theorem}[Zag step]
\label{prop:zag}
Fix $0<\gamma<1$ and a tolerance exponent $0<\xi<\gamma/100$ and assume that 
\begin{equation}
    0<S\lesssim 1\land N^{\xi/100}(T-t_0 + N^{-1+\gamma}).
\end{equation}
Assume that $Y_S$ satisfies the local law estimates of Theorems~\ref{thm:local_laws_general} and~\ref{thm:local_laws_regular} with tolerance exponent $\xi$ with very high probability, uniformly in spectral parameters in $\mathbb{D}_{t,\gamma}$ and deterministic observables satisfying the assumptions of the respective theorem. Then for any fixed $\xi'>\xi$, the same bounds hold for $Y_s$ with tolerance $\xi'$, with very high probability, uniformly in $s\in[0,S]$, corresponding deterministic observables and spectral parameters in  $\mathbb{D}_{t,\gamma}.$
\end{theorem}
The proof is quite standard and uses a cumulant expansion along the covariance-preserving flow. We omit it in the current version of the paper and refer to~\cite{Erds2024Eigenstate} for the proof in a similar setting.
\subsection{Completion of the Zig-Zag Strategy. Proof of Theorems~\ref{thm:local_laws_general} and~\ref{thm:local_laws_regular}.}
To combine the two steps, we have to match their endpoint distributions. Our construction is inspired by a similar explicit construction in Lemma 3.4 in~\cite{Erds2025Cusp}. Decreasing $c_{\operatorname{cov}}$ and $T$ if necessary, we assume that
$c_{\operatorname{cov}}\leq 1$ and $T\leq c_{\operatorname{cov}}/4$. Recall that $\mathfrak{F}_{\operatorname{zig}}^t$ and $\mathfrak{F}_{\operatorname{zag}}^s$ denote the time-dependent stochastic semigroups of zig and zag flows respectively, defined in Section~\ref{subsec:zigzag-domains}.

\begin{lemma}[Matching the flows]
\label{lem:flow_matching} Fix $ t\in [0,T]$ and assume that $Y$ is a $t$-admissible ensemble. For every $0\leq h\leq t$, there exists a $(t-h)$-admissible ensemble $\mathfrak{H}_{t,h}[Y]$, such that 
\begin{equation}
    \mathfrak{F}_{\operatorname{zig}}^{h}[\mathfrak{H}_{t,h}[Y]] = \mathfrak{F}_{\operatorname{zag}}^{s(h)}[Y],
\end{equation}
with $s(h)$ defined as 
\begin{equation}
    s(h): = \log c_{\operatorname{cov}} - \log\left(c_{\operatorname{cov}}-2(1-e^{-h})\right).
\end{equation}
Furthermore, $s(h)$ satisfies 
\begin{equation}
\label{eqn:s(h)_bound}
    h\leq s(h) \leq \frac{4h}{c_{\operatorname{cov}}}.
\end{equation}
\end{lemma}
\begin{proof}
The bound~\eqref{eqn:s(h)_bound} follows immediately from $s(0)=0$ and 
\begin{equation}
    1\leq s'(h) = \frac{2e^{-h}}{c_{\operatorname{cov}}-2(1-e^{-h})}\leq \frac{4}{c_{\operatorname{cov}}},
\end{equation}
and 
By definition of $s(h)$ and~\eqref{eqn:zig_ensemble_formula} 
\begin{equation}
    \mathfrak{F}_{\operatorname{zag}}^{s(h)}[Y] \stackrel{\d}{=}
e^{-s(h)/2}Y+\sqrt{1-e^{-s(h)}}\Sigma_t^{1/2}W,
\end{equation}
where $W$ is an independent of $Y$ matrix of iid. complex normals of variance $1/N$. Since $\Sigma_t\geq c_{\operatorname{cov}}I_P/2$, we can write
\begin{equation}
\Sigma_t^{1/2}W
\stackrel{\mathrm{d}}{=}
\widehat W+\sqrt{\frac{c_{\operatorname{cov}}}{2}} W',
\qquad
\widehat W:=
\left(\Sigma_t-\frac{c_{\operatorname{cov}}}{2}I_P\right)^{1/2}W'',
\end{equation}
where $W', W''$ are independent copies of $W$, both independent of $Y$. Therefore,
\begin{equation}
\mathfrak F_{\operatorname{zag}}^{s(h)}[Y]
\stackrel{\mathrm d}{=}
e^{-s(h)/2}Y+\sqrt{1-e^{-s(h)}}\widehat W
+\sqrt{1-e^{-h}}\widetilde W,
\end{equation}
where we used
\begin{equation}
\frac{c_{\operatorname{cov}}}{2}(1-e^{-s(h)})=1-e^{-h}.
\end{equation}
Define 
\begin{equation}
    \mathfrak{H}_{t,h}[Y]: = e^{h/2}\left(e^{-s(h)/2}Y + \sqrt{1-e^{-s(h)}}\widehat W\right),
\end{equation}
and observe that by~\eqref{eqn:zig_ensemble_formula}
\begin{align}
\mathfrak{F}_{\operatorname{zig}}^{h}[\mathfrak{H}_{t,h}[Y]] &\stackrel{\mathrm d}{=} e^{-h/2}\mathfrak{H}_{t,h}[Y] + \sqrt{1-e^{-h}}W \stackrel{\mathrm d}{=} \mathfrak F_{\operatorname{zag}}^{s(h)}[Y].
\end{align}
Moreover, a direct computation shows that $\mathfrak{H}_{t,h}[Y]$ is $(t-h)$-admissible; if $\theta$ is the parameter corresponding to $Y$ (see Definition~\ref{def:t-admissible_ensemble}), then the corresponding parameter for $\mathfrak H_{t,h}[Y]$ is $e^{h-s(h)}\theta$.
\end{proof}
We are now finally ready to prove the local laws. Fix a tolerance exponent $0<\xi<\gamma/200$ and a step size $0<\delta<\xi /100$. Let $K$ be the smallest positive integer such that 
\begin{equation}
    N^{-K\delta}T\leq N^{-1+\gamma},
\end{equation}
and note that $K$ is bounded independently of $N$. Define a sequence of times $\{t_k\}_{k=0}^K$ by 
\begin{equation}
    t_0:=0, \qquad t_k:= T-N^{-k\delta}T, \quad k\in\{1,\dots, K-1\}, \qquad t_K =T,
\end{equation}
and consider the corresponding difference sequence $\{{\scriptstyle\Delta}t_k\}_{k=0}^K$
\begin{equation}
    {\scriptstyle\Delta} t_k: = t_{k}-t_{k-1}, \quad k\in\{1,\dots, K\}.
\end{equation}
Given a $T$-admissible target ensemble $Y$, we construct two sequences of random matrices backward by setting $Y_{K}:=Y$ and, for $k=K,\dots ,1$
\begin{equation}
    Y^k:= \mathfrak F_{\operatorname{zag}}^{s({\scriptstyle\Delta} t_k)}[Y_k], \qquad Y_{k-1}:= \mathfrak{H}_{t_k,{\scriptstyle\Delta} t_k}[Y_k],
\end{equation}
where $s({\scriptstyle\Delta} t_k)$ and $\mathfrak{H}_{t_k,{\scriptstyle\Delta} t_k}$ are as in Lemma~\ref{lem:flow_matching}. The same lemma gives us
\begin{equation}
    \mathfrak F_{\operatorname{zig}}^{{\scriptstyle\Delta} t_k}[Y_{k-1}] = Y^{k}, \quad k\in \{1,\dots K\}.
\end{equation}
\begin{proof}[Proof of Theorems~\ref{thm:local_laws_general} and~\ref{thm:local_laws_regular}.] Since $\eta(\Lambda)\gtrsim T$ on $\mathbb D_0$, the global laws (Proposition~\ref{prop:global}) give the required input estimates on $Y_0$ with tolerance $\xi$. Fix $\nu>0$ such that $2K\nu<\xi$. Applying the zig and zag steps (Propositions~\ref{prop:zig} and~\ref{prop:zag}) in tandem $K$ times, we prove that the local laws hold for $Y_k$ on $\mathbb D_{t_k,\gamma}$ with tolerance $\xi+2k\nu$ for all $k$. The zag time condition in Proposition~\ref{prop:zag} remains satisfied since its input tolerance is at least $\xi$ and $\delta<\xi/100$. Since $Y_K=Y$, $t_K=T$, and the final tolerance $\xi +2K\nu\leq 2\xi$, the fact that $\xi>0$ is arbitrary proves the desired stochastic domination estimates at time $T$. For a $t$-admissible target ensemble, repeat the construction above on $[0,t]$, keeping the original covariance trajectory and domains.
    
\end{proof}
\appendix 
\section{Two-Scalar Resolvent}
\label{appendix:two_scalar_resolvent}
In our analysis, we have to make use of non-scalar spectral parameters of the form
\begin{equation}
    \Lambda = \begin{pmatrix}
        z I_M & 0 \\
        0 & w I_N
    \end{pmatrix}, \qquad z,w\in \mathbb{H}^2\cup (\mathbb{H}^*)^2
\end{equation}
Consequently, many standard properties of resolvents with scalar spectral parameters are no longer satisfied. Fortunately, with slight changes, we can restore many of them, which we do in this section. 
\begin{lemma}[Modified Ward Identity]
\label{modified_ward}
    Assume $H\in \C^{(P+N)\times (P+N)}$ is Hermitian and $G(\Lambda) = (H-\Lambda)^{-1}$ is the (generalized) resolvent for $\Lambda \equiv (z,w) \in \mathbb{H}^2\cup (\mathbb{H}^*)^2$. Write $\eta = \min(|\Im z|,|\Im w|)$, then 
    \[
     |G(\Lambda)|^2,|G(\Lambda)^*|^2 \leq \operatorname{sgn}(\Lambda)\frac{\Im G(\Lambda)}{\eta}
    \]
    in the sense of operators.
\end{lemma}
\begin{proof}
For simplicity, assume $\Im \Lambda >0$; otherwise, it follows by conjugation. The resolvent identity gives 
\[
\Im G = \frac{G-G^*}{2i}= G(\Im \Lambda) G^* \geq \eta GG^*,
\]
ans similarly for $G^*G$, which finishes the proof. 
\end{proof}
A similar thing obviously happens with the trivial bound. 
\begin{lemma}[Trivial bound]
\label{lem:trivial_bound}
In the setting above
\begin{equation}
    \|G(\Lambda)\|\leq \frac{1}{\eta}
\end{equation}
\begin{proof}
For an arbitrary unit vector $u\in \C^{M+N}$
\begin{align}
    |\langle u, (H-\Lambda)u\rangle| \geq |\Im (\langle u, (H-\Lambda)u\rangle)| = | \langle u, \Im(\Lambda) u\rangle|\geq \eta,
\end{align}
where we used that $H-\Re \Lambda$ is Hermitian and that $\Im \Lambda\geq \eta I_{M+N}$ in the operator sense.
\end{proof}
\end{lemma}
\section{Additional Technical Results and Proofs}
\subsection{Reduction Inequalities}
\label{appendix:reduction_inequalities}
In this section, we state and prove the reduction inequalities and the subsequent integral bound on $|G|$ that we use to analyze forcing and martingale terms for regular observables in Section~\ref{subsec:martingale_forcing}. The first inequality controls the Hilbert-Schmidt norm of resolvent chains that appear during the zig flow.
\begin{lemma}[Hilbert-Schmidt reduction inequality]
\label{lem:HS_reduction_inequality}
    Consider $G_{j,t} \equiv G_t(\Lambda_{j,t})$ for $\Lambda_{1,t},\Lambda_{2,t}\in \mathbb{D}_t$ for $t\in [0,T]$. Then for $A,B\in \C^{({P+N)\times(P+N)}}$ 
    \begin{equation}
        \langle|G_{1,t}AG_{2,t}B G_{1,t}|^2\rangle \leq \frac{N}{\eta^2_{1,t}}\langle \Im  G_{1,t} A |G_{2,t}^*|A^*\rangle\langle \Im G_{1,t}B^*|G_{2,t}|B\rangle ,
    \end{equation}
    where $\eta_{1,t}= \eta(\Lambda_{1,t})$.
\end{lemma}
\begin{proof}
    Let's drop $t$ for readability. By modified Ward identity~\ref{modified_ward}, we get 
    \begin{align}
        \langle|G_{1}AG_{2}B G_{1}|^2\rangle =& \langle G_1^* B^* G_2^* A^* G_1^*G_{1} A G_{2} B G_1 \rangle \\
       \label{reduction_ineq_warded} \leq & \frac{1}{\eta^2} \langle \Im G_1 B^* G_2^* A^* \Im G_{1} A G_{2} B \rangle. 
    \end{align}
    Now consider the polar decomposition 
    \begin{equation}
        G_{2} = U|G_2|, \qquad U\in \mathrm{U}(n),
    \end{equation}
    which also satisfies 
    \begin{equation}
        |G_{2}^*| = U|G_2|U^*.
    \end{equation}
    Since $\Im G_1$ and $|G_2|$ are non-negative, we can rewrite \eqref{reduction_ineq_warded} as 
    \begin{equation}
        \frac{1}{\eta^2}\langle|(\Im G_1)^{1/2} AG_2 B (\Im G_1)^{1/2}|^2\rangle = \frac{1}{\eta^2}\Big\langle\Big|\big((\Im G_1)^{1/2} AU|G_2|^{1/2}\big)\big( |G_2|^{1/2}B (\Im G_1)^{1/2}\big)\Big|^2\Big\rangle.
    \end{equation}
    By Cauchy-Schwarz, this is upper bounded by
\begin{align}
    \frac{N}{\eta^2}\langle|(\Im G_1)^{1/2} AU|G_2|^{1/2}|^2\rangle\langle| |G_2|^{1/2}B (\Im G_1)^{1/2}|^2\rangle = \frac{N}{\eta^2}\langle \Im G_{1,t} A |G_{2,t}^*|A^*\rangle\langle \Im G_{1,t}B^*|G_{2,t}|B\rangle.
\end{align}
\end{proof}
The second one controls the absolute value of the trace directly. 
\begin{lemma}[Trace reduction inequality] 
\label{trace_reduction_inequality}
Let $G_{1,t},G_{2,t}$ be as above and let $A,B,E \in C^{(P+N)\times (P+N)}$, then 
\begin{equation}
    |\langle E G_{1,t} AG_{2,t} B G_{1,t}\rangle|\leq  \frac{\|E\|}{\eta_1}|\langle \Im  G_{1,t} A |G_{2,t}^*|A^*\rangle|^{1/2}|\langle \Im G_{1,t}B^*|G_{2,t}|B\rangle|^{1/2}
\end{equation}
\end{lemma}
\begin{proof}
    Without loss of generality, assume $\operatorname{sgn}(\Lambda_{1,t})>0$ and set
    \begin{equation}
        L: = G_{1,t}(\Im G_{1,t})^{-1/2}, \qquad  R: = (\Im G_{1,t})^{-1/2}G_{1,t},
    \end{equation}
    such that 
    \begin{equation}
        G_{1,t} = L(\Im G_{1,t})^{1/2} = (\Im G_{1,t})^{1/2}R.
    \end{equation}
    By definition, 
    \begin{equation}
        |R^*|^2 = (\Im G_{1,t})^{-1/2}|G_{1,t}^*|^2 (\Im G_{1,t})^{-1/2} \leq  \frac{I}{\eta_1} \implies \|R\|\leq \frac{1}{\sqrt{\eta_1}},
    \end{equation}
    and similarly for $L$. We thus know that 
    \begin{align}
        |\langle E G_{1,t} AG_{2,t} B G_{1,t}\rangle| = |\langle RE L(\Im G_{1,t})^{1/2} AG_{2,t} B (\Im G_{1,t})^{1/2}\rangle| \leq \frac{\|E\|}{\eta_1}\langle|(\Im G_{1,t})^{1/2} AG_{2,t} B (\Im G_{1,t})^{1/2}|\rangle.
    \end{align}
    By the polar decomposition $G_{2,t} = U|G_{2,t}|$ and the matrix H\"older inequality, we have 
    \begin{align}
        \langle|(\Im G_{1,t})^{1/2} AG_{2,t} B (\Im G_{1,t})^{1/2}|\rangle =& \langle|\left((\Im G_{1,t})^{1/2} AU|G_{2,t}|^{1/2}\right)\left( |G_{2,t}|^{1/2}B (\Im G_{1,t})^{1/2}\right)|\rangle \\
        \leq& \langle\left|(\Im G_{1,t})^{1/2} AU|G_{2,t}|^{1/2}\right|^2\rangle^{1/2}\langle\left| |G_{2,t}|^{1/2}B (\Im G_{1,t})^{1/2}\right|^2\rangle^{1/2} \\
        =& \langle\Im G_{1,t} A|G_{2,t}^*| A^*\rangle^{1/2}\langle\Im G_{1,t} B^*|G_{2,t}| B\rangle^{1/2},
    \end{align}
    which finishes the proof.
\end{proof}
\subsection{Integral Bound}
\label{appendix:integral_bound}
The inequalities in the paper introduce traces of chains containing absolute values of resolvents. To make use of them, we need to show that they satisfy essentially the same estimates as chains with purely imaginary parts of resolvents. We can do this by considering the following integral estimate, inspired by Appendix A.2 in \cite{cipolloni2023universality}. 
\begin{lemma}[Integral estimate] 
\label{integral_estimate}Consider a curve $(z_u,w_u)\equiv\Lambda_u \in \mathbb{D}_t$ for $u\in [0,1]$ that satisfies $|\partial_uz_u|,|\partial_uw_u|\leq C$ for some (large) constant $C\geq1$. Set $\eta_u = \eta(\Lambda_u)$, then  
\begin{equation}
    |G_t(\Lambda_0)| \lesssim_C  \int_0^1 \frac{\Im G(\Lambda_u)}{\eta_u}\d u,
\end{equation}
in the operator sense, with very high probability, uniformly in all curves that satisfy the condition.
\end{lemma}
The simplest way to prove the proposition above is to make use of the singular value decomposition of $Y$ and the following estimate for $2\times 2$ resolvents.
\begin{lemma}
    Let $(z_u,w_u)$ be a curve as above and for $0\leq s\lesssim 1$ consider 
    \begin{equation}
    G_s(z,w) : = \begin{pmatrix}
        -z & s \\ 
        s & -w
    \end{pmatrix}^{-1}
    \end{equation}
    Then we have 
    \begin{equation}
        |G_s(z_0,w_0)|\lesssim_C \int_0^1 \frac{\Im G_s(z_u,w_u)}{\eta_u }\d u
    \end{equation}
    in the operator sense, uniformly in all curves.
\end{lemma}
\begin{proof}
    By the modified Ward identity~\ref{modified_ward}, we know 
    \begin{equation}
        |G_s(z_u,w_u)|^2\leq  \frac{\Im G_s (z_u,w_u)}{\eta_u},
    \end{equation}
    which gives 
    \begin{equation}
        \int_0^1|G_s(z_u,w_u)|^2\leq \int_0^1 \frac{\Im G_s (z_u,w_u)}{\eta_u} \d u 
    \end{equation}
    Write $K_u:=G_s(z_u,w_u)^{-1}$. By Proposition~\ref{prop:bulk}, we know $|z_u|,|w_u|\lesssim 1$, therefore, since $s\lesssim1$, we have $\|K_u\|\lesssim 1$ and
    \begin{equation}
        |G_u| \gtrsim I \implies I\lesssim \int_0^1 \frac{\Im G_s (z_u,w_u)}{\eta_u} \d u
    \end{equation}
    Now set $L:=\|G_s(z_0,w_0)\|$. If $L\leq 1$, the estimate above gives the result. Suppose now $L>1$, then for $0\leq u\leq 1/(2CL)$, we have 
    \begin{equation}
        \|(K_u-K_0) G_s(z_0,w_0)\|\leq \frac{1}{2}.
    \end{equation}
    Since 
    \begin{equation}
        G_s(z_u,w_u) = G_s(z_0,w_0)(I+(K_u-K_0)G_s(z_0,w_0))^{-1},
    \end{equation}
    it follows that for $0\leq u\leq 1/(2CL)$ we have 
    \begin{equation}
        |G_s(z_u,w_u)|^2\geq \frac{4}{9} |G_s(z_0,w_0)|^2.
    \end{equation}
    Integrating this estimate over $[0,1/(2CL)]$, and combining it with the previous estimate, gives 
    \begin{equation}
        I+\frac{1}{L}|G_s(z_0,w_0)|^2 \lesssim \int_0^1 \frac{\Im G_s (z_u,w_u)}{\eta_u} \d u.
    \end{equation}
    To show that 
    \begin{equation}
        |G_s(z_0,w_0)|\lesssim I + \frac{1}{L}|G(z_0,w_0)|^2
    \end{equation}  
    consider the eigenvalues $\ell\leq L$ of $|G_s(z_0,w_0)|$ with the corresponding eigenvectors $u_\ell,u_L$. We can then represent 
    \begin{equation}
        |G_s(z_0,w_0)| = \ell u_\ell^* u_\ell + L u_L^* u_L, \qquad I + \frac{1}{L}|G(z_0,w_0)|^2 = (1+\ell^2/L) u_{\ell}^*u_\ell + (1+L)u_L^*u_L.
    \end{equation}
    Trivially, 
    \begin{equation}
        Lu_L^*u_L\leq (1+L)u_L^*u_L.
    \end{equation}
    For the second eigendirection, by the same Proposition~\ref{prop:bulk}, we know $|z_0|\gtrsim 1$, therefore 
    \begin{equation}
        \ell = \frac{1}{\|K_0\|}\leq \frac{1}{|z_0|}\lesssim 1,
    \end{equation}
    and thus
    \begin{equation}
        \ell u_{\ell}^*u_{\ell}\lesssim (1+\ell^2/L) u_{\ell}^*u_\ell,
    \end{equation} which finishes the proof.
\end{proof}
Now, using the simple estimate above, we can proceed to prove the integral estimate. 
\begin{proof}[Proof of Lemma~\ref{integral_estimate}] We use the singular values $\sigma_i$ and the orthonormal basis
introduced in Section~2, applied to $Y_t$.
To not overload the notation, assume $P\geq N$, though the proof
is completely analogous in the other case. All matrices below
are written in this basis, so it is simple to check that
\begin{equation}
    H_t-\Lambda_u
    = \left[\bigoplus_{i=1}^{P\land N}
    \begin{pmatrix}
        -z_u & \sigma_i\\
        \sigma_i & -w_u
    \end{pmatrix}\right]
    \oplus (-z_u)_{P\lor N-P\land N}.
\end{equation}
We then get
\begin{equation}
    G_t(\Lambda_u)
    = \left[\bigoplus_{i=1}^{P\land N}
    G_{\sigma_i}(\Lambda_u)\right]
    \oplus (-z_u^{-1})_{P\lor N-P\land N},
\end{equation}
together with
\begin{equation}
    |G_t(\Lambda_u)|
    = \left[\bigoplus_{i=1}^{P\land N}
    |G_{\sigma_i}(\Lambda_u)|\right]
    \oplus (|z_u|^{-1})_{P\lor N-P\land N},
\end{equation}
and
\begin{equation}
    \Im G_t(\Lambda_u)
    = \left[\bigoplus_{i=1}^{P\land N}
    \Im G_{\sigma_i}(\Lambda_u)\right]
    \oplus (|z_u|^{-2}\Im z_u)_{P\lor N-P\land N}.
\end{equation}
It is well-known that $\sigma_1\lesssim1$ with very high probability, in which case by the lemma above
we already know that for $1\leq i\leq P\land N$
\begin{equation}
    |G_{\sigma_i}(\Lambda_0)|
    \lesssim \int_0^1
    \frac{\Im G_{\sigma_i}(\Lambda_u)}{\eta_u}\d u.
\end{equation}
Also, trivially
\begin{equation}
    |z_0|^{-1}
    \lesssim \int_0^1\frac{\d u}{|z_u|^2}
    \leq \int_0^1
    \frac{\Im z_u}{\eta_u|z_u|^2}\d u,
\end{equation}
because $|z_u|\sim1$ uniformly in the bulk. We thus get
\begin{equation}
    |G_t(\Lambda_0)|
    \lesssim \int_0^1
    \frac{\Im G_t(\Lambda_u)}{\eta_u}\d u,
\end{equation}
which gives the estimate we want.
\end{proof}
\bibliographystyle{plainurl}
\bibliography{References}
\end{document}